\documentclass[12pt, twoside]{article}
\usepackage{amsmath,amsthm,amssymb}
\usepackage{times}
\usepackage{enumerate}
\usepackage{needspace}
\usepackage{graphicx}
\usepackage[font=small,labelfont=bf,labelsep=period]{caption}

\RequirePackage[numbers]{natbib}
\RequirePackage[hidelinks]{hyperref}

\def\titlerunning#1{\gdef\titrun{#1}}
\makeatletter
\def\author#1{\gdef\autrun{\def\and{\unskip, }#1}\gdef\@author{#1}}
\def\address#1{{\def\and{\\\hspace*{18pt}}\renewcommand{\thefootnote}{}%
\footnote {#1}}%
\markboth{\autrun}{\titrun}}
\makeatother
\def\email#1{e-mail: #1}
\def\subjclass#1{{\renewcommand{\thefootnote}{}%
\footnote{\emph{Mathematics Subject Classification (2020):} #1}}}
\def\keywords#1{\par\medskip
\noindent\textbf{Keywords.} #1}

\newtheorem{thm}{Theorem}[section]
\newtheorem{cor}[thm]{Corollary}
\newtheorem{lem}[thm]{Lemma}

\newtheorem{prp}[thm]{Proposition}

\DeclareMathOperator*{\esssup}{ess\,sup}
\DeclareMathOperator*{\essinf}{ess\,inf}
\DeclareMathOperator{\supp}{supp}

\DeclareMathOperator{\spann}{span}

\DeclareMathOperator{\pr}{pr}
\DeclareMathOperator{\leb}{Leb}
\DeclareMathOperator{\diag}{diag}

\DeclareMathOperator{\divv}{\mathrm{div}}

\theoremstyle{definition}

\newtheorem{assumption}{Assumption}
\newtheorem{rem}[thm]{Remark}
\newtheorem{exa}[thm]{Example}

\newtheorem*{xrem}{Remark}

\numberwithin{equation}{section}

\begin{document}

\newcommand{\Q}{\mathbb{Q}}
\newcommand{\R}{\mathbb{R}}
\newcommand{\Rr}{\overline{\mathbb{R}}}
\newcommand{\I}{\mathbb{I}}
\newcommand{\Z}{\mathbb{Z}}
\newcommand{\N}{\mathbb{N}}
\newcommand{\F}{\mathcal{F}}
\newcommand{\p}{\mathbb{P}}
\newcommand{\B}{\mathcal{B}}
\newcommand{\M}{\mathcal{M}}
\newcommand{\A}{\mathcal{A}}
\newcommand{\Af}{\mathfrak{A}}
\newcommand{\Pp}{\mathcal{P}}
\newcommand{\Proj}{\mathrm{P}}
\newcommand{\pp}{\mathfrak{P}}
\newcommand{\s}{\mathcal{S}}
\newcommand{\G}{\mathcal{G}}
\newcommand{\RR}{\mathcal{R}}
\newcommand{\E}{\mathbb{E}}
\newcommand{\h}{\mathcal{H}}
\newcommand{\En}{\mathrm{E}^n}
\newcommand{\eps}{\varepsilon}
\newcommand{\Ss}{\mathfrak{S}}
\newcommand{\St}{\mathcal{S}^{\uparrow}}
\newcommand{\Int}{\mathrm{Int\,}}
\newcommand{\Var}{\mathrm{Var\,}}
\newcommand{\Li}{L_2^{\uparrow}}
\newcommand{\Cfb}{C^{\infty}_b}
\newcommand{\Cf}{C^{\infty}}
\newcommand{\Cft}{C^2}
\newcommand{\Cfbt}{C^2_b}
\newcommand{\Cfo}{C^{\infty}_0}
\newcommand{\FC}{\mathcal{FC}}
\newcommand{\LL}{L_2(\Li(\xi),\Xi)}
\newcommand{\Ll}{L_2(\Xi)}
\newcommand{\LO}{L_2(\Li(\xi),\Xi^W)}
\newcommand{\LOO}{L_1(\Li(\xi),\Xi^W)}
\newcommand{\Lo}{L_2(\Xi^W)}
\newcommand{\D}{\mathrm{D}}
\newcommand{\e}{\mathcal{E}}
\newcommand{\Dom}{\mathbb{D}}
\newcommand{\FCC}{\mathcal{FC}_0}
\newcommand{\dm}{\mathrm{d}}
\newcommand{\Dr}{D^{\uparrow}}

\baselineskip=17pt

\titlerunning{Functional inequalities for colloidal OU dynamics}

\title{Equilibrium and functional inequalities for\\
colloidal Ornstein--Uhlenbeck dynamics\\
with pair interactions}

\author{Marie Bormann \and Vitalii Konarovskyi \and Max-K. von Renesse}

\date{December 22, 2026}

\maketitle

\address{M. Bormann: Hausdorff Center for Mathematics, Universit\"{a}t Bonn, Endenicher Allee 60, 53115 Bonn, Germany; \email{mbormann@uni-bonn.de} \and V. Konarovskyi: Universit\"{a}t Hamburg, Fakultät für Mathematik, Informatik und Naturwissenschaften, Bundesstraße 55, 20146 Hamburg, Germany; \email{vitalii.konarovskyi@uni-hamburg.de} \and M.-K. von Renesse: Universit\"{a}t Leipzig, Fakult\"{a}t f\"{u}r Mathematik und Informatik, Augustusplatz 10, 04109 Leipzig, Germany; \email{renesse@uni-leipzig.de}}
\subjclass{Primary 60E15; Secondary 47D07, 60J46, 60J60, 60K35}

\setcounter{footnote}{0}
\begingroup
\setlength{\leftmargini}{1em}
\begin{abstract}
We study functional inequalities for a coalescing--fragmentating
Ornstein--Uhlenbeck process modelling colloidal dynamics on the real
line. Particles coalesce upon meeting and split according to a bounded,
nondecreasing fragmentation profile. Clusters undergo size-dependent
diffusion with McKean--Vlasov interactions induced by a convex pair
potential. We construct the process via Dirichlet forms and identify
it as a Wasserstein diffusion.

For a constant external field, we show that the spectral gap equals
the strength of the quadratic confinement. If the pair potential is
uniformly convex, we also estimate the spectral gap for the relative
dynamics and for confinement acting only on the center of mass.
The proofs combine a Brascamp--Lieb argument with a representation
of the zero-field invariant measure for finite-step profiles as the
projection of a log-concave measure.

For arbitrary square-integrable external fields, we establish a
logarithmic Sobolev inequality for finite-step profiles, whereas even a
defective logarithmic Sobolev inequality fails for nonconstant Lipschitz
profiles. For two particles in a constant field, we obtain sharper
bounds on the relative spectral gap for a quadratic pair potential and
on the logarithmic Sobolev constant in the absence of pair interaction.

\raggedright
\keywords{coalescing-fragmentating Wasserstein diffusion,
Ornstein--Uhlenbeck process, McKean--Vlasov interaction,
Poincar\'e inequality, spectral gap,
logarithmic Sobolev inequality, Dirichlet form}
\end{abstract}
\endgroup

\clearpage
\begingroup
\small
\setlength{\baselineskip}{13pt}
\tableofcontents
\endgroup
\clearpage

\section{Introduction and main results}

In~\cite{KR2024}, Konarovskyi and von Renesse constructed a reversible
diffusion on the space of probability measures on the real line.
The motivation was to extend Brownian motion of a single particle
to the case where a unit mass is distributed over the real line.
For a Brownian particle the transition density from $x$ to $y$ in
time $t$ contains the factor $\exp\{-|x-y|^2/(2t)\}$. For the
diffusion constructed in~\cite[Theorem~1.1(iv)]{KR2024}, the square
of the Wasserstein distance plays the role of $|x-y|^2$ in the
short-time asymptotics of transitions between sets of measures.

The corresponding particle system can be described as follows.
Particles move on the real line preserving their order. When they
meet, they form a cluster and are subject to the same random
perturbation. The diffusion rate of a cluster of mass $m$ equals
$1/m$. This agrees with the fact that the displacement of mass $m$
by a distance $r$ contributes $mr^2$ to the quadratic transport cost.
Particles occupying the same position may also split. The mechanism
responsible for their separation is described by a nondecreasing
function $\xi$ of the particle labels, called the \emph{fragmentation
profile}.

In the present paper we place the particles in a quadratic potential
and assume that they attract each other. A cluster of mass $m$ at $y$
acts on a particle at $x$ with force $-m\mathsf J'(x-y)$, where
$\mathsf J$ is an even convex function. Since $\mathsf J'$ is odd,
the interaction does not affect the motion of the centre of mass.
Under the restoring force $-ax$, $a>0$, the motion of the centre of
mass is described by an Ornstein--Uhlenbeck process with spectral gap $a$.

Our main result states that for a constant external field the
spectral gap of the whole system also equals $a$, independently
of $\xi$. In particular, this gives the same estimate for the rate
of convergence to equilibrium in $L_2$ for functions of the masses
of the clusters as for functions of their centre of mass. The
situation is quite different for the logarithmic Sobolev inequality.
It holds if $\xi$ takes finitely many values and fails for every
nonconstant Lipschitz continuous $\xi$.

\subsection{The model}

Let $g(u)$ denote the position of the particle with label $u\in(0,1)$.
Since the particles preserve their order, we can describe a configuration
of the system by a nondecreasing function $g\in L_2=L_2(0,1)$. The
mass distribution is then given by $\rho_g=g_\#\leb$, where $\leb$
denotes Lebesgue measure on $(0,1)$. In particular, the mass of the
cluster occupying a point $x$ equals the length of the interval
$\{u:g(u)=x\}$.

Unless stated otherwise, $\xi$ is bounded and nondecreasing. We take its
right-continuous version on $(0,1)$ and extend it to the endpoints by
one-sided limits. We call $\xi$ a finite-step profile if it takes
finitely many values. We denote by $\Li(\xi)$ the cone of nondecreasing
$\xi$-measurable functions in $L_2$. Thus particles whose labels
belong to the same interval of constancy of $\xi$ stay together.
For $g\in\Li(\xi)$, let $\pr_g$ be the orthogonal projection in $L_2$
onto the subspace of $g$-measurable functions. In particular, on
each cluster of positive mass, $\pr_g f$ equals the average of $f$
over the cluster.

Let $h\in L_2$ be the external field and assume that the pair potential
satisfies
\begin{equation}\label{f_pair_assumptions}
 \mathsf J\in C^2(\R),\quad \mathsf J(z)=\mathsf J(-z),\quad
 \mathsf J(0)=0,\quad 0\leq\mathsf J''(z)\leq L<\infty .
\end{equation}
We denote the interaction energy and its $L_2$-gradient by
\begin{equation}\label{f_intro_pair_energy}
 H(g)=\frac12\iint\mathsf J(x-y)\,\rho_g(dx)\rho_g(dy),
 \qquad F_g(u)=(\mathsf J'*\rho_g)(g(u)).
\end{equation}
Let $\Xi=\Xi^\xi$ be the reference measure constructed in~\cite{KR2024}.
It is concentrated on configurations consisting of finitely many
clusters. We recall its definition in Section~\ref{section_notation}.
For $a>0$ we consider the probability measure $\mu$ and the form
$\e^{OU}$ given by
\begin{align}
 \mu(dg)=\Xi^{OU}(dg)
 &=Z^{-1}e^{\langle h,g\rangle-a\|g\|_2^2-2H(g)}\,\Xi(dg),
 \qquad 0<Z<\infty,\label{f_intro_invariant}\\
 \e^{OU}(U,U)&=\frac12\int\|\D U\|_2^2\,d\mu,
 \qquad \D U(g)=\pr_g\nabla^{L_2}U(g).\label{f_intro_energy}
\end{align}
Here $\langle\cdot,\cdot\rangle$ and $\|\cdot\|_2$ denote the inner
product and the norm in $L_2$, respectively. For a smooth cylinder
function $U$, the derivative $\D U$ takes into account only
displacements which move all particles in each cluster together.
In Section~\ref{section_e_W} we prove that the form defined on
bounded smooth cylinder functions is closable in $L_2(\mu)$ and
that its closure $(\e^{OU},\Dom^{OU})$ is irreducible. We denote
the associated semigroup by $(P_t)_{t\geq0}$ and its generator by
$L^{OU}$.

We call the corresponding reversible diffusion $X$ the \emph{colloidal
Ornstein--Uhlenbeck (OU) process}. For quasi-every initial configuration,
possibly on an enlarged probability space, it satisfies the equation
\begin{equation}\label{f_intro_dynamics}
 dX_t=\pr_{X_t}\,dB_t+
 \left[\frac12(\xi-\pr_{X_t}\xi)+\frac12\pr_{X_t}h-aX_t-F_{X_t}\right]dt
\end{equation}
with a cylindrical Wiener process $B$ in $L_2$ (see
Subsection~\ref{section_process}). To interpret the terms of this
equation, let $I$ be a cluster of positive mass. On $I$ the projected
noise is constant and has quadratic variation rate
$\|\I_I/|I|\|_2^2=1/|I|$. The interaction force and the drift due
to the external field and the quadratic potential are also constant
on $I$. The remaining drift at label $u\in I$ equals
\[
 \frac12\left(\xi(u)-\frac1{|I|}\int_I\xi(v)\,dv\right).
\]
Thus particles with larger values of $\xi$ tend to move to the
right relative to those with smaller values.

Since $\pr_g F_g=F_g$, the term $-2H$ in the exponent
in~\eqref{f_intro_invariant} gives the drift $-F_{X_t}$ with the
normalization~\eqref{f_intro_energy}. This force is of McKean--Vlasov type
\cite{CarrilloMcCannVillani2006,Malrieu2003}. We stress that the
measure $\rho_{X_t}$ is random. Indeed, let $A$ be uniformly distributed
on $(0,1)$ and independent of $X$. Then $\rho_{X_t}$ is the conditional
law of $X_t(A)$ given $X_t$. For example, if $\mathsf J(z)=\lambda z^2/2$,
the force at $x$ equals $-\lambda(x-m(X_t))$, where
$m(g)=\langle g,\mathbf1\rangle$ and $\mathbf1=\I_{[0,1]}$.
Replacing $\rho_{X_t}$ by the law of $X_t(A)$ would replace $m(X_t)$
by $\E m(X_t)$. Even in equilibrium $m(X_t)$ has variance $1/(2a)$.

\begin{figure}[htbp]
 \centering
 \includegraphics[width=\linewidth]{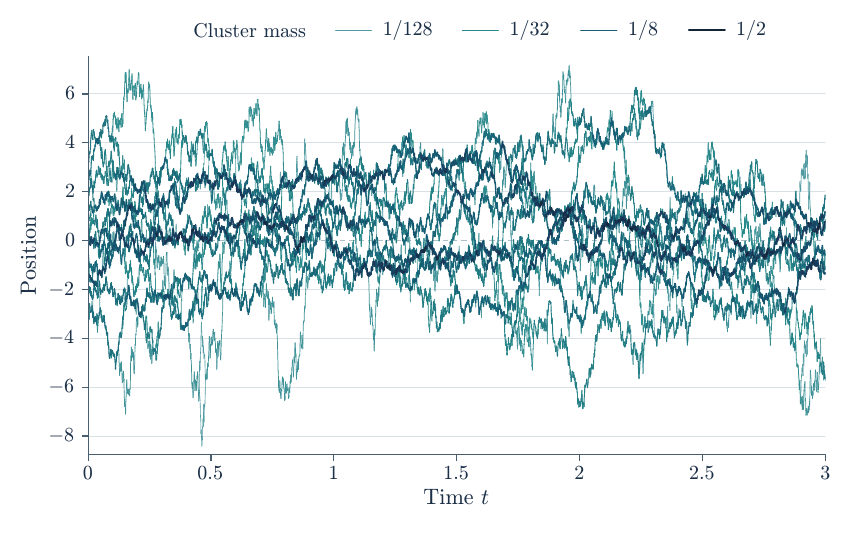}
 \caption{A lattice approximation of~\eqref{f_intro_dynamics} with
 128 particles of mass $1/128$, initially at the midpoints of the
 128 equal subintervals of $[-3,3]$. The step function $\xi$ has jumps
 of size $3$ at $i/128$, $1\leq i<128$. Thicker lines
 correspond to larger clusters.}
 \label{fig_colloidal_ou_paths}
\end{figure}

The larger fluctuations of the smaller clusters can be seen in
Figure~\ref{fig_colloidal_ou_paths}. In both simulations we take
$a=1$, $h=0$ and $\mathsf J(z)=z^2/2$. Thus the drift of a cluster
at $x$ due to confinement and interaction is $b=m(X_t)-2x$.\footnote{In
Figures~\ref{fig_colloidal_ou_paths} and~\ref{fig_three_particle_paths}
we use a lattice of mesh $\delta=1/256$. A cluster of mass $M$ at $x$
jumps to $x\pm\delta$ at rates $(M^{-1}\pm b\delta)/(2\delta^2)$,
respectively. These rates were nonnegative throughout both simulations.
Clusters merge when they meet. At each jump of $\xi$ of size $\Delta$
inside a cluster, the cluster splits at rate $\Delta/(2\delta)$.
We move one of the two parts one step away from the other, choosing
it with probability equal to the mass of the other part divided by $M$.}

\subsection{Main results}

The motion of the centre of mass gives an upper bound on the
spectral gap of the particle system. Our first result shows that
this bound is attained whenever the external field is constant.

In this subsection we assume that $a>0$ and that $\mathsf J$ satisfies
\eqref{f_pair_assumptions}. We write $\mu(U)=\int U\,d\mu$ and
$\operatorname{Var}_\mu(U)=\mu(U^2)-\mu(U)^2$.

\begin{thm}\label{theorem_intro_sharp_poincare}\label{theorem_sharp_poincare}
For every bounded nondecreasing $\xi$ and $h=c\mathbf1$, $c\in\R$,
\begin{equation}\label{f_intro_poincare}
 \operatorname{Var}_\mu(U)\leq\frac1a\e^{OU}(U,U)
 =\frac1{2a}\int\|\D U\|_2^2\,d\mu,\qquad U\in\Dom^{OU}.
\end{equation}
The constant $1/a$ is optimal and the spectral gap of $-L^{OU}$ is $a$.
\end{thm}

Equivalently, for every $U\in L_2(\mu)$ and $t\geq0$ we have
\begin{equation}\label{f_intro_relaxation}
 \|P_tU-\mu(U)\|_{L_2(\mu)}
 \leq e^{-at}\|U-\mu(U)\|_{L_2(\mu)} .
\end{equation}
Equality holds in both estimates for $U(g)=m(g)$. Indeed, under
$\mu$ the mean position has distribution $\mathcal N(c/(2a),1/(2a))$
and $m-c/(2a)$ is an eigenfunction of $L^{OU}$ corresponding to
the eigenvalue $-a$ (see Proposition~\ref{proposition_ou_mean_position}).
We prove Theorem~\ref{theorem_intro_sharp_poincare} in
Subsection~\ref{sssec_poincare_completion}.

Let us consider, for instance, $\xi(u)=u$. By~\eqref{f_reference_stratum_integral},
for every $n\geq1$ the probability of having exactly $n$ clusters
in equilibrium is positive. Moreover, the number of clusters has
moments of all orders by Proposition~\ref{proposition_quadratic_equilibrium}.
Thus we can take the number of clusters itself for $U$
in~\eqref{f_intro_relaxation}, although it is discontinuous at collisions.

The interaction can improve the estimate if we consider the
positions of the particles relative to the centre of mass. For
example, if $\mathsf J(z)=\lambda z^2/2$, then
\[
 a\|g\|_2^2+2H(g)=a\,m(g)^2+(a+\lambda)\|g-m(g)\mathbf1\|_2^2.
\]
The following result also applies to nonquadratic pair potentials.

\Needspace{11\baselineskip}
\begin{cor}[Uniformly convex pair potentials]\label{cor_intro_relative_poincare}
Under the assumptions of Theorem~\ref{theorem_intro_sharp_poincare},
suppose that $\mathsf J''\geq\lambda>0$ and put $Cg=g-m(g)\mathbf1$.
\begin{enumerate}[(i)]
\item Under $\mu$, $m(g)$ and $Cg$ are independent. If $U\in\Dom^{OU}$
depends only on $Cg$, then
\[
 \operatorname{Var}_\mu(U)\leq\frac1{a+\lambda}\e^{OU}(U,U).
\]
\item Replacing $a\|g\|_2^2$ by $a\,m(g)^2$ in~\eqref{f_intro_invariant}
still gives a normalizable measure. The corresponding spectral gap
is at least $\min\{a,\lambda\}$ and equals $a$ if $a\leq\lambda$.
\end{enumerate}
Both bounds are sharp for $\mathsf J(z)=\lambda z^2/2$ and $\xi(u)=u$.
\end{cor}

In Subsection~\ref{subsection_relative_positions} we give the
\hyperlink{proof_intro_relative_poincare}{proof} for a more general
quadratic potential which acts with different strengths on $m(g)$
and $Cg$.

We next consider the logarithmic Sobolev inequality. For an
integrable function $F\geq0$ we set
$\operatorname{Ent}_\mu(F)=\mu(F\log F)-\mu(F)\log\mu(F)$,
with $0\log0=0$. Assume first that $\xi$ takes finitely many values.
Two configurations belong to the same \emph{collision face} if
they have the same partition of the labels into clusters. We denote
by $p_*$ the smallest of the probabilities of these faces under $\mu$.
By Proposition~\ref{proposition_collision_face_measures}, $p_*>0$.

\begin{thm}\label{theorem_intro_finite_step_lsi}
For every finite-step nondecreasing $\xi$ and $h\in L_2$ there is
a finite $C_{\mathrm{LS}}>0$ such that
\begin{equation}\label{f_intro_lsi}
 \operatorname{Ent}_\mu(U^2)\leq C_{\mathrm{LS}}\e^{OU}(U,U),
 \qquad U\in\Dom^{OU}.
\end{equation}
If $h=c\mathbf1$, one may take $C_{\mathrm{LS}}=(4+\log(1/p_*))/a$,
independently of $c$.
\end{thm}

The dependence of the constant on $\xi$ can already be seen in
the case of two particles of masses $q$ and $1-q$, $0<q<1$.
Let $\xi$ take the values $\xi_-<\xi_+$ on $(0,q)$ and $[q,1)$,
respectively, and assume that $h=c\mathbf1$ and $\mathsf J=0$.
We set $\kappa=(\xi_+-\xi_-)\sqrt{q(1-q)}$ and denote by $p$ the
equilibrium probability that the particles occupy different positions.
For fixed $a$ the optimal constant in~\eqref{f_intro_lsi} satisfies
\begin{equation}\label{f_intro_two_level_asymptotic}
 \lim_{\kappa\downarrow0}\frac{aC_{\mathrm{LS}}^*(a,\kappa)}{\log(1/p)}=1,
 \qquad p=\frac{\kappa\sqrt\pi}{2\sqrt a+\kappa\sqrt\pi}.
\end{equation}
Thus, as the probability of separation tends to zero, the logarithmic
Sobolev constant tends to infinity, whereas the Poincar\'e constant
remains equal to $1/a$. We prove Theorem~\ref{theorem_intro_finite_step_lsi}
in Subsection~\ref{subsection_main_finite_step} and give two-sided
estimates for $C_{\mathrm{LS}}^*$ in Subsection~\ref{subsection_main_two_levels}.

For Lipschitz continuous $\xi$ we obtain the following result.

\begin{thm}\label{theorem_intro_no_defective_lsi}\label{theorem_no_LSI_diffuse_xi}
Let $\xi$ be nondecreasing and Lipschitz with $\xi(1)>\xi(0)$.
For every $h\in L_2$ there are no finite $C,B\geq0$ such that
\begin{equation}\label{f_intro_defective_lsi}
 \operatorname{Ent}_\mu(U^2)\leq C\e^{OU}(U,U)+B\mu(U^2),
 \qquad U\in\Dom^{OU}.
\end{equation}
\end{thm}

The proof is given in Subsection~\ref{subsection_failure_lsi}.
In particular, for $\xi(u)=u$ and $h=0$ the spectral gap equals $a$
and even the defective logarithmic Sobolev inequality fails. We
leave open the question of the logarithmic Sobolev inequality for
singular continuous profiles and for step functions with infinitely
many steps.

\subsection{Main ideas of the proofs}

We first explain the main difficulty in the proof of
Theorem~\ref{theorem_intro_sharp_poincare}. Let $\xi$ take the
values $r_1<\cdots<r_d$ on successive intervals of lengths
$p_1,\ldots,p_d$. Then $\Li(\xi)$ can be identified with the cone
$K=\{x\in\R^d:x_1\leq\cdots\leq x_d\}$ equipped with the inner product
$\langle x,y\rangle_p=\sum_i p_ix_iy_i$. Each face of $K$ has
positive $\mu$-measure. For a smooth function $U$, $\D U$ on the
relative interior of a face is the gradient of the restriction of $U$
to this face. Applying the Poincar\'e inequality
on each face separately, we can estimate the conditional variances
of $U$. It remains to estimate the variance of the conditional means
without increasing the constant.

In order to estimate both terms simultaneously, we represent $\mu$
as the image of a probability measure $\nu$ on $\R^d$ under the
metric projection $\Proj$ onto $K$. By a translation we may assume
that $h=0$. For $r=(r_1,\ldots,r_d)$ we set
\begin{equation}\label{f_intro_lift}
 V(y)=a\|\Proj y\|_{2,p}^2+\langle r,\Proj y-y\rangle_p+2H(\Proj y),
 \qquad \nu(dy)\propto e^{-V(y)}d\mathrm{vol}_p(y),
\end{equation}
where $\mathrm{vol}_p$ is the volume measure for $\langle\cdot,\cdot\rangle_p$.
Integrating over the normal cone to each face, we obtain precisely
the weight of this face in $\mu$. The choice of $V$ also allows us
to estimate its Hessian. Namely, in Section~\ref{section_projection_geometry}
we show that $D^2V\geq 2aQ\,d\mathrm{vol}_p$, where
$Q(y)=D\Proj(y)$ a.e. For almost every $y$, $Q(y)$ is the orthogonal
projection onto the tangent space of the face containing $\Proj y$
in its relative interior. The inequality means that for every
$v\in\R^d$ the distributional derivative $\partial_v^2 V$ dominates
the measure $2a\|Q(y)v\|_{2,p}^2\,d\mathrm{vol}_p(y)$. The point is
that the gradient of $U\circ\Proj$ is tangent to this same face.
Indeed, taking gradients with respect to $\langle\cdot,\cdot\rangle_p$,
we get
\[
 \nabla(U\circ\Proj)(y)=Q(y)\nabla U(\Proj y)=\D U(\Proj y)
 \qquad\text{a.e.}
\]
This is the reason why the Brascamp--Lieb inequality, applied after
regularization, gives the constant $1/a$ in~\eqref{f_intro_poincare}.

To pass to an arbitrary profile we approximate $\xi$ by step
functions. The difficulty here is that $g\mapsto\pr_g$ is
discontinuous when two clusters merge. We therefore first integrate
over the positions of the clusters. After multiplication by the
product of the cluster masses coming from $\Xi^\xi$, these integrals
depend continuously on the labels separating the clusters and vanish
when two such labels coincide (see Lemma~\ref{lemma_poincare_partition_kernels}).

For a finite-step profile we condition on the collision face. On
each face the quadratic potential and the convexity of $\mathsf J$
give the same logarithmic Sobolev inequality. It remains to estimate
the entropy of the conditional means of $U^2$. Bounding this entropy
by $\log(1/p_*)\mu(U^2)$ gives a defective logarithmic Sobolev
inequality. We then use the irreducibility of the form to remove
the additional term.

To see why the inequality fails for nonconstant Lipschitz continuous
$\xi$, we first choose a set $E\subseteq[\delta,1-\delta]$ of positive
Lebesgue measure on which $\xi'$ is bounded away from zero, for some
$\delta>0$. For a measurable subset $A$ of $E$ we consider a function
$U_A$ which depends on the sizes of the jumps of $g$ in $A$.
Moving a cluster changes the sizes of the neighbouring jumps and
leaves their labels fixed. This allows us to bound the energy of
$U_A$ by $C|A|$. Considering only configurations with two clusters,
we get $\mu(U_A^2)\geq c|A|$ for some $c>0$. On the other hand,
the probability of a jump in $A$ is at most $C|A|$. Applying
Jensen's inequality conditionally on $\{U_A\ne0\}$, we thus obtain
the lower bound $c|A|\log(1/(C|A|))$ for the entropy of $U_A^2$
when $|A|$ is small. The main difficulty is to show that $U_A$
belongs to the domain of the form and to compute its derivative
(see Lemma~\ref{lemma_jump_test_closed_domain}).

In Section~\ref{section_e_W} we construct the diffusion for a more
general class of potentials and describe the evolution of its mass
distribution. For the functional inequalities we will mainly use the
description of the form domain, irreducibility and the equation for
the mean position. We derive the variance and entropy estimates in
Sections~\ref{section_variance_estimates} and~\ref{section_entropy_estimates},
respectively, and prove the main results in
Section~\ref{section_functional_inequalities}.

\subsection{Related work}

The interaction in~\eqref{f_intro_dynamics} also appears in the
granular media equation. For two solutions obtained by a common
approximation preserving zero centre of mass, Carrillo, McCann and
Villani~\cite[Theorem~5]{CarrilloMcCannVillani2006} estimate the
quadratic Wasserstein distance between the solutions. The lower
convexity bounds $a$ for the confinement and $\lambda>0$ for the
interaction give a contraction factor $e^{-(a+\lambda)t}$ for almost
every $t>0$. In Corollary~\ref{cor_intro_relative_poincare}(i) the
same sum $a+\lambda$ is a lower bound for the spectral gap for the
relative positions. For a particle approximation of the granular
media equation with uniformly convex interaction, Malrieu
\cite[Proposition~4.3]{Malrieu2003} proves a logarithmic Sobolev
inequality for the centred particles with a constant independent
of their number. In our model both the number of clusters and their
masses fluctuate. For instance, for $\xi(u)=u$, $h=0$ and
$\mathsf J(z)=\lambda z^2/2$, $\lambda>0$, the relative spectral gap
equals $a+\lambda$ and~\eqref{f_intro_defective_lsi} fails for the
full equilibrium measure.

For ordered Gibbs measures with convex interactions and a quadratic
potential, Chafa\"i and Lehec~\cite{ChafaiLehec2020} use the Gaussian
distribution of the mean to identify the optimal constants in the
Poincar\'e and logarithmic Sobolev inequalities. In our case the
equilibrium measure also charges the boundary of the ordered cone.
For diffusions with sticky boundary behaviour, Konarovskyi, Marx
and von Renesse~\cite{KMR2026} estimate the spectral gap, whereas
Bormann, von Renesse and Wang~\cite{BvRW2026} and
Bormann~\cite{Bormann2026} study the logarithmic Sobolev inequality.
These methods treat the interaction between two components of
different dimensions, the interior and the boundary. In our case
we have to take into account all collision faces and obtain a
Poincar\'e constant independent of their number.

Suzuki~\cite[Theorems~I and~II, Section~1.3]{SuzukiGinibre2026}
recently determined the spectral gap for the unlabelled Ginibre
interacting Brownian motion in the plane. It equals $1$ for every
finite number of particles and $2$ for infinitely many particles.
A coordinate of the centre of mass attains the gap in the finite
system and has no counterpart in the form domain of the infinite
system. In our case the total mass is one and, for constant $h$,
the mean position attains the gap $a$ for every profile $\xi$
(see Theorem~\ref{theorem_intro_sharp_poincare}).

For the representation~\eqref{f_intro_lift} we use the decomposition
of a polyhedral cone and its normal cones described
in~\cite[Fact~7.1]{McCoyTropp2014}. A similar integration over the
preimage of a face was used in~\cite[Lemma~2.3]{EverinkDongAndersen2023}
for projected Gaussian measures. The projection onto the cone of
nondecreasing functions was also used by Natile and
Savar\'e~\cite{NatileSavare2009} to describe the trajectories of
deterministic sticky particles. We remark that this projection can
change the mass distribution. For example, for two particles of
equal masses it maps $(1,0)$ to $(1/2,1/2)$. The rearrangement used
by Delarue and Hammersley~\cite{DelarueHammersley2025} in their
construction of a stochastic heat equation on a cone of quantile
functions preserves the distribution.

Several other diffusions on the Wasserstein space have been studied.
For the diffusion associated with the entropic measure introduced
by von Renesse and Sturm~\cite{RenesseSturm2009}, D\"oring and
Stannat~\cite{DoringStannat2009} proved both the Poincar\'e and the
logarithmic Sobolev inequalities. The spatial Dirichlet--Ferguson
diffusion of Dello Schiavo~\cite{DelloSchiavo2022} preserves the masses
of the atoms. Ren and Wang~\cite{RenWang2024} construct
Ornstein--Uhlenbeck type forms using a Gaussian measure on a Hilbert
space. In infinite dimension the covariance $(2a)^{-1}I$ is excluded
by the trace class assumption. In~\eqref{f_intro_dynamics} the
instantaneous covariance of the noise is $\pr_{X_t}$.

For a two-level profile, $\mathsf J=0$ and constant $h$, the mean
and the distance between the particles describe a diffusion on a
half-plane. After translation, scaling and adjustment of the factor
$1/2$ in the form, the logarithmic Sobolev inequality in this case
also follows from Wang's Gaussian example~\cite[Example~1(b)]{WangSticky2026}.
For one-dimensional sticky reflecting Ornstein--Uhlenbeck processes
we refer to~\cite{NieLinetsky2020}. Examples where the logarithmic
Sobolev constant diverges logarithmically and the Poincar\'e constant
stays bounded are known for mixtures~\cite{ChafaiMalrieu2010} and
Laguerre forms~\cite{Miclo2002}. We use the entropy decomposition
for mixtures~\cite{ChafaiMalrieu2010,Schlichting:2019} and the sharp
two-point inequality~\cite[Theorem~A.2]{DiaconisSaloffCoste1996}
to identify the coefficient $1/a$ in~\eqref{f_intro_two_level_asymptotic}.

The idea of restricting a label to a set of small measure is related
to the arguments for Fleming--Viot operators in~\cite{Stannat2000},
for composition gradients in~\cite{DoringStannat2009} and for particle
reaction forms in~\cite{RocknerWang2006}. In our case, when two
clusters merge, the jump at the corresponding label disappears.
For this reason we choose the function of the jump size to vanish
in a neighbourhood of zero (see Section~\ref{section_entropy_estimates}).

\Needspace{6\baselineskip}
\section{The state space and equilibrium measures}\label{section_notation}

In order to describe the equilibrium measure~\eqref{f_intro_invariant},
we first recall the construction of the reference measure $\Xi^\xi$
from~\cite{KR2024}. The main point is that both the positions of
the clusters and their masses enter into the definition of $\Xi^\xi$.
We will see how the fragmentation profile determines the possible
partitions of the mass and, in the case of a finite-step profile,
compute the probability of each partition in equilibrium.

For a metric space $S$ we denote by $\B(S)$ the Borel $\sigma$-algebra
on $S$. We write $L_p=L_p((0,1),\leb)$ for $1\leq p\leq\infty$
and denote the constant function equal to one by $\mathbf1$ or simply $1$.

\subsection{Monotone configurations and cluster averaging}
\label{subsection_cluster_averaging}

A configuration of the system can be described either by the function
$g$ giving the position of each particle or by the mass distribution
$\rho_g$. Since the particles preserve their order, we can recover
$g$ from $\rho_g$ by taking its quantile function. We first specify
which representative of $g$ we use.

Let $\Dr$ be the set of nondecreasing right-continuous functions on
$(0,1)$ and $\Li$ the set of all $g\in L_2$ having a representative
in $\Dr$. By~\cite[Proposition~A.1]{Konarovskyi:2017:EJP}, $\Li$ is
a closed convex cone in $L_2$. Whenever we consider $g\in\Li$ as a
function, we take its unique representative in $\Dr$. We denote the
number of distinct values of $g$ by $\sharp g$ and set
$\St=\{g\in\Li:\sharp g<\infty\}$.

Let $\sigma^\star(g)$ be the $\sigma$-algebra generated by $g$ and
all Lebesgue null sets. We denote the closed subspace of
$\sigma^\star(g)$-measurable functions in $L_2$ by $L_2(g)$ and the
orthogonal projection onto $L_2(g)$ by $\pr_g$. For a fixed bounded
$\xi\in\Dr$ we set $\Li(\xi)=\Li\cap L_2(\xi)$. Note that
$L_2(g)\subseteq L_2(\xi)$ for every $g\in\Li(\xi)$.
The following lemma explains the role of $\pr_g$ in
\eqref{f_intro_dynamics}. In particular, its squared Hilbert--Schmidt
norm counts the number of distinct positions occupied by the particles.

\Needspace{5\baselineskip}
\begin{lem}\label{lemma_cluster_averaging}
Let $g\in\Li$.
\begin{enumerate}
\item[(i)] $\pr_g f=\E_{\leb}[f\mid\sigma^\star(g)]$ for $f\in L_2$.
In particular $\pr_g$ fixes $1$ and $g$ and is contractive in $L_p$
on $L_2\cap L_p$.
\item[(ii)] If $g\in\St$ has maximal plateaux $I_i$ of masses
$m_i=|I_i|$, then
\[
 L_2(g)=\spann\{\I_{I_i}:1\leq i\leq\sharp g\},\qquad
 \pr_g f=\sum_i\frac{\I_{I_i}}{m_i}\int_{I_i}f(u)\,du.
\]
\item[(iii)] In the extended sense,
\begin{equation}\label{f_HS_pr_is_sharp}
 \operatorname{rank}\pr_g=\|\pr_g\|_{\mathrm{HS}}^2=\sharp g.
\end{equation}
\end{enumerate}
\end{lem}
\begin{proof}
The first assertion follows from the definition of conditional
expectation and Jensen's inequality. If $g\in\St$, the functions
$m_i^{-1/2}\I_{I_i}$ form an orthonormal basis of $L_2(g)$. This
gives (ii) and (iii) in this case. For arbitrary $g\in\Li$ the
second equality in~\eqref{f_HS_pr_is_sharp} was proved
in~\cite[Lemma~A.6]{Konarovskyi_CS:2017}. The first one holds for
every orthogonal projection.
\end{proof}

We also note that the map $g\mapsto\pr_g f$ from $\Li$ to $L_2$ is
Borel measurable for every $f\in L_2$. Indeed, the conditional
expectation of $f$ given $2^{-k}\lfloor 2^kg\rfloor$ is obtained by
averaging $f$ over the preimages under $g$ of the dyadic intervals
of length $2^{-k}$. For each such interval $I$ the map
$g\mapsto\I_I(g)$ is Borel measurable in $L_2$, as one sees by
approximating $\I_I$ pointwise by continuous functions with values
in $[0,1]$. Thus the average
$\langle f,\I_I(g)\rangle/\|\I_I(g)\|_2^2$, with $0/0=0$, is
measurable in $g$, and so is the conditional expectation.
The corresponding $\sigma$-algebras increase to $\sigma(g)$, so the
conditional expectations converge to $\pr_g f$ in $L_2$. Applying
\eqref{f_HS_pr_is_sharp} to an orthonormal basis of $L_2$, we see
that $g\mapsto\sharp g$ is also Borel measurable.

Let $\Pp_2=\Pp_2(\R)$ denote the set of probability measures on $\R$
with finite second moment equipped with the quadratic Wasserstein
distance $d_{\mathcal W}$. We will use the bijective isometry
$\iota:\Li\to\Pp_2$ given by $\iota g=g_\#\leb$. Indeed, denoting
the set of all couplings of $\rho,\eta\in\Pp_2$ by $\chi(\rho,\eta)$,
we have
\[
 d_{\mathcal W}(\rho,\eta)^2
 =\inf_{\pi\in\chi(\rho,\eta)}\int|x-y|^2\,\pi(dx,dy)
 =\|g_\rho-g_\eta\|_2^2,
\]
where $g_\rho(u)=\inf\{x:\rho((-\infty,x])>u\}$ is the right-continuous
quantile of $\rho$~\cite[Section~2.1]{Brenier:2013}.

\Needspace{6\baselineskip}
\subsection{The reference measure}
\label{subsection_reference_measure}

Let us first consider a configuration consisting of two clusters
at $x_1<x_2$. If the first cluster has mass $q$, then $g$ jumps
from $x_1$ to $x_2$ at the label $q$. In the construction of
$\Xi^\xi$ in~\cite[Section~4.2]{KR2024}, the positions are integrated
with respect to Lebesgue measure and the label $q$ with respect to
$q(1-q)\,d\xi(q)$.

Similarly, for $g\in\St$ with $\sharp g=n$ we denote its values
by $x_1<\cdots<x_n$ and its jump points, called \emph{cut labels},
by $q_1<\cdots<q_{n-1}$. Here and below $d\xi$
denotes the Stieltjes measure of $\xi$ on $(0,1)$, extended by zero to the
endpoints. Its total mass is $M=\xi(1)-\xi(0)$. For $n\geq1$ we
write $[n]=\{1,\ldots,n\}$ and set
\[
 E^n=\{x\in\R^n:x_1\leq\cdots\leq x_n\},\qquad
 Q^n=\{q\in(0,1)^{n-1}:q_1<\cdots<q_{n-1}\}.
\]
For $q\in Q^n$ we put $q_0=0$, $q_n=1$, $m_i=q_i-q_{i-1}$ and
$\chi_n(x,q)=\sum_{i=1}^n x_i\I_{[q_{i-1},q_i)}$. We denote Lebesgue
measure on $E^n$ by $\lambda_n$ and define the measure $\mu_\xi^n$
on $Q^n$ by $\mu_\xi^n(dq)=(\prod_i m_i)(d\xi)^{\otimes(n-1)}(dq)$.
For $n=1$ we take $Q^1$ to be a singleton of unit mass and set
$\chi_1(x)=x\mathbf1$. The reference measure is defined by
\[
 \Xi=\Xi^\xi=\sum_{n\geq1}\Xi_n^\xi,\qquad
 \Xi_n=\Xi_n^\xi=(\chi_n)_\#(\lambda_n\otimes\mu_\xi^n).
\]
Thus for nonnegative Borel $F$,
\begin{equation}\label{f_reference_stratum_integral}
 \int F\,d\Xi^\xi=\sum_{n\geq1}\int_{Q^n}\int_{E^n}
 F(\chi_n(x,q))\prod_{i=1}^n m_i\,dx\,(d\xi)^{\otimes(n-1)}(dq).
\end{equation}
The first term in the sum equals $\int_\R F(x\mathbf1)\,dx$.
For $\lambda_n$-a.e. $x$ the coordinates are distinct, so that
$\sharp\chi_n(x,q)=n$ and the mass at $x_i$ equals $m_i$.

\begin{prp}\label{proposition_properties_of_Xi}
Let $B_R^p=\{g\in\Li:\|g\|_p\leq R\}$.
\begin{enumerate}
\item[(i)] Each $\Xi_n^\xi$ is $\sigma$-finite and, for $R,t>0$
and Borel $A\subseteq\Li$,
\begin{align}
 \Xi_n^\xi(B_R^2)&\leq
 \frac{2\pi^{n/2}R^nM^{n-1}}{n!\Gamma(n/2)},\qquad M^0=1,
 \label{f_reference_ball_bound}\\
 \Xi_n^\xi(tA)&=t^n\Xi_n^\xi(A).\label{f_reference_radial_scaling}
\end{align}
\item[(ii)] $\Xi_n^\xi$ is concentrated on $\{\sharp g=n\}$.
\item[(iii)] $\Xi^\xi$ is concentrated on $\St$, finite on bounded
sets and $\sigma$-finite. For all $R>0$ and $s\geq0$,
\begin{equation}\label{f_reference_local_cluster_moments}
 \int_{B_R^2}(\sharp g)^s\,\Xi^\xi(dg)<\infty.
\end{equation}
\item[(iv)] In the $L_2$ topology $\supp\Xi^\xi=\Li(\xi)$.
\item[(v)] For $n\leq\sharp\xi$,
$\supp\Xi_n^\xi=\Li(\xi)\cap\{\sharp g\leq n\}$.
For $n>\sharp\xi$, $\Xi_n^\xi=0$.
\end{enumerate}
\end{prp}
\begin{proof}
Estimate~\eqref{f_reference_ball_bound} and assertion~(ii) follow
from~\cite[Lemma~4.2(ii),(iii)]{KR2024}. Changing variables $x=ty$
in~\eqref{f_reference_stratum_integral} gives~\eqref{f_reference_radial_scaling}.
By (ii) the integral in~\eqref{f_reference_local_cluster_moments} equals
$\sum_n n^s\Xi_n^\xi(B_R^2)$. For $M>0$ we apply the ratio test to
the majorant given by (i), separately for the even and odd terms.
If $M=0$, only the first term remains. This proves~(iii) (see also
\cite[Remark~4.4 and Corollary~4.12]{KR2024}). Assertions~(iv) and~(v)
were proved in~\cite[Proposition~4.7 and Corollary~4.11]{KR2024}.
\end{proof}

\begin{rem}
For $1\leq p<\infty$, substituting $z_i=m_i^{1/p}x_i$ leaves the
factor $\prod_i m_i^{1-1/p}\leq1$. The $(n-1)!$ strict orderings of the cuts
are disjoint and have equal product measure. Thus $Q^n$ has mass
at most $M^{n-1}/(n-1)!$ under $(d\xi)^{\otimes(n-1)}$. Using the
volume of the $\ell_p$ ball gives
\[
 \Xi_n^\xi(B_R^p)\leq
 \frac{2^n\Gamma(1+1/p)^nR^nM^{n-1}}{(n-1)!\Gamma(1+n/p)}.
\]
\end{rem}

Note that $\Xi_n^\xi$ is concentrated on configurations with exactly
$n$ clusters, although for $2\leq n\leq\sharp\xi$ its support also
contains configurations with fewer clusters. In particular, if
$\xi(u)=u$, then $\supp\Xi^\xi=\Li$ and $\Xi^\xi$-a.e. configuration
has finitely many clusters.

\subsection{Quadratic potential and pair energy}
\label{subsection_quadratic_confinement}

Identifying $x\mathbf1$ with $x$, we see that the restriction of
$\Xi^\xi$ to the constant configurations is the Lebesgue measure
on $\R$. Thus $\Xi^\xi$ is infinite. We first give a sufficient
condition on $W$ under which $e^W\Xi^\xi$ is finite. We will also
use this estimate in Section~\ref{section_e_W}.

\begin{lem}\label{lemma_prop_of_Xi_OU}
Let $W:\Li\to\R$ be Borel with $W(g)\leq C-b\|g\|_2^\beta$
$\Xi^\xi$-a.e., where $C\in\R$, $b>0$ and $\beta\geq1$.
For $s\geq0$ and $\theta<b$,
\[
 \int(\sharp g)^s e^{\theta\|g\|_2^\beta+W(g)}\,\Xi^\xi(dg)<\infty.
\]
Thus $e^W\Xi^\xi$ has finite positive mass and integrates
$\sharp g+\|g\|_2^2$.
\end{lem}
\begin{proof}
Let $A_n=\Xi_n^\xi(B_1^2)$ and $c=b-\theta$. Since
$\Xi_n^\xi(B_R^2)=A_nR^n$ by~\eqref{f_reference_radial_scaling},
we have
\[
 \int e^{-c\|g\|_2^\beta}\,\Xi_n^\xi(dg)
 =nA_n\int_0^\infty R^{n-1}e^{-cR^\beta}\,dR
 =A_n\Gamma(1+n/\beta)c^{-n/\beta}.
\]
By the log-convexity of $\Gamma$ and $\beta\geq1$ we have
$\Gamma(1+n/\beta)\leq n!$. Hence, by~\eqref{f_reference_ball_bound},
the integral in the statement of the lemma is bounded by
\[
 e^C\sum_{n\geq1}\frac{2\pi^{n/2}n^s M^{n-1}}
                         {\Gamma(n/2)c^{n/\beta}}<\infty.
\]
The second assertion follows by taking $s=1$, $\theta=0$ and then
$s=0$, $0<\theta<b$.
\end{proof}

We next collect some properties of the interaction energy
\eqref{f_intro_pair_energy}. We consider $H$ and $F_g$ for arbitrary
$g\in L_2$ and recall that $m(g)=\langle g,1\rangle$.

\begin{lem}\label{lemma_pair_energy_gradient}
Under~\eqref{f_pair_assumptions}, $H$ is convex, translation invariant
and continuously Fr\'echet differentiable on $L_2$, with gradient $F_g$.
We have
\[
 0\leq H(g)\leq\tfrac L2\|g-m(g)\|_2^2,\qquad
 \|F_g-F_k\|_2\leq L\|g-k\|_2.
\]
Moreover $F_g$ is a nondecreasing function of $g$,
$\langle F_g,1\rangle=0$ and $\langle F_g,g\rangle\geq0$.
\end{lem}
\begin{proof}
For $u,v\in(0,1)$ we set $\delta g=g(u)-g(v)$. The convexity and
translation invariance of $H$ follow from the representation
$2H(g)=\iint_{(0,1)^2}\mathsf J(\delta g)\,du\,dv$.
Since $\mathsf J'$ is odd, interchanging $u$ and $v$ gives
$2\langle F_g,w\rangle=\iint \mathsf J'(\delta g)\delta w\,du\,dv$.
Hence Taylor's inequality gives
\[
 0\leq H(g+w)-H(g)-\langle F_g,w\rangle
 \leq\tfrac L4\iint|\delta w|^2\,du\,dv
 =\tfrac L2\|w-m(w)\|_2^2.
\]
This proves the differentiability of $H$ and, taking $g=0$, the
estimate for $H(w)$. By the Cauchy--Schwarz inequality,
\[
 |\langle F_g-F_k,w\rangle|
 \leq\tfrac L2\iint |\delta(g-k)|\,|\delta w|\,du\,dv
 \leq L\|g-k\|_2\|w\|_2.
\]
The integral for $\langle F_g,w\rangle$ vanishes for $w=1$ and is
nonnegative for $w=g$ since $z\mathsf J'(z)\geq0$. Finally
$F_g=(\mathsf J'*\rho_g)\circ g$ with $\mathsf J'*\rho_g$ nondecreasing.
\end{proof}

\begin{prp}\label{proposition_quadratic_equilibrium}
For $a>0$ and $h\in L_2$ the probability measure
\begin{equation}\label{f_quadratic_equilibrium_density}
 \Lambda_{a,h}^\xi(dg)=\frac{1}{Z_{a,h}^\xi}
 e^{\langle h,g\rangle-a\|g\|_2^2-2H(g)}\,\Xi^\xi(dg),
 \qquad 0<Z_{a,h}^\xi<\infty,
\end{equation}
also denoted by $\Xi^{OU}$, is equivalent to $\Xi^\xi$, has support
$\Li(\xi)$ and is concentrated on $\St$. For $s\geq0$, $0\leq\alpha<a$,
\begin{equation}\label{f_quadratic_equilibrium_moments}
 \int(\sharp g)^s e^{\alpha\|g\|_2^2}\,\Lambda_{a,h}^\xi(dg)<\infty.
\end{equation}
\end{prp}
\begin{proof}
Since $H\geq0$, for $\alpha<b<a$ the exponent in~\eqref{f_quadratic_equilibrium_density}
is bounded from above by $\|h\|_2^2/(4(a-b))-b\|g\|_2^2$.
Thus~\eqref{f_quadratic_equilibrium_moments} and the finiteness of
$Z_{a,h}^\xi$ follow from Lemma~\ref{lemma_prop_of_Xi_OU}.
The constant configurations
contribute $\sqrt{\pi/a}\exp\{m(h)^2/(4a)\}$ to $Z_{a,h}^\xi$.
The remaining assertions follow from positivity of the density and
Proposition~\ref{proposition_properties_of_Xi}.
\end{proof}

For a constant external field we can reduce the study of
$\Lambda_{a,h}^\xi$ to the case $h=0$ by shifting all particles
by the same distance.

\begin{lem}\label{lemma_reference_translation}
For $T_bg=g+b\mathbf1$, $b\in\R$, we have $(T_b)_\#\Xi^\xi=\Xi^\xi$
and $\pr_{T_bg}=\pr_g$. For $c\in\R$,
\[
 Z_{a,c\mathbf1}^\xi=e^{c^2/(4a)}Z_{a,0}^\xi,\qquad
 \Lambda_{a,c\mathbf1}^\xi=(T_{c/(2a)})_\#\Lambda_{a,0}^\xi.
\]
\end{lem}
\begin{proof}
A common shift of the $x_i$ preserves $E^n$ and $dx$
in~\eqref{f_reference_stratum_integral}, as well as $\sigma^\star(g)$
and $H(g)$. Since
\[
 c\,m(g)-a\|g\|_2^2=-a\|g-(c/(2a))\mathbf1\|_2^2+c^2/(4a),
\]
the change of variables $g=T_{c/(2a)}f$ in the equilibrium integrals
gives both identities.
\end{proof}

\subsection{Finite-step profiles and collision faces}
\label{subsection_collision_faces}

If $\xi$ takes finitely many values, the measure $d\xi$ is concentrated
on the jump points of $\xi$. Thus in~\eqref{f_reference_stratum_integral}
the integration over the cut labels reduces to a finite sum.
Each choice of cut labels determines which particles form a
cluster and, consequently, on which face of the cone of ordered
positions the configuration lies.

Suppose that $\xi$ takes the values $r_1<\cdots<r_d$ on successive intervals
$[t_{i-1},t_i)$ of lengths $p_i>0$, with $t_0=0$, $t_d=1$.
We set $r=(r_i)$ and $\Delta_j=r_{j+1}-r_j$, $1\leq j<d$. Identifying
$y\in\R^d$ with $\sum_i y_i\I_{[t_{i-1},t_i)}$ gives an isometry onto
$L_2(\xi)$ for the inner product $\langle y,z\rangle_p=\sum_i p_i y_i z_i$
and norm $\|y\|_{2,p}$. The state space becomes $K=E^d$.

Let $\mathcal J$ be the family of all subsets of $\{1,\ldots,d-1\}$.
For $J\in\mathcal J$ we denote by $K_J$ the set of $y\in K$ such
that $y_j<y_{j+1}$ if and only if $j\in J$. Cutting $[d]$ after
each $j\in J$ gives a partition $\Pi_J$ into consecutive blocks.
Each block $\pi\in\Pi_J$ corresponds to a cluster with position
$x_\pi$, label interval $I_\pi=\bigcup_{i\in\pi}[t_{i-1},t_i)$
and mass $m_\pi=\sum_{i\in\pi}p_i$. Thus
$\chi_J(x)=\sum_\pi x_\pi\I_{I_\pi}$ maps the open chamber $E_J$
of strictly increasing block positions onto $K_J$, the relative interior
of a face of dimension $|J|+1$. We will call $K_J$ itself a
collision face.

\begin{figure}[htbp]
 \centering
 \includegraphics[width=\linewidth]{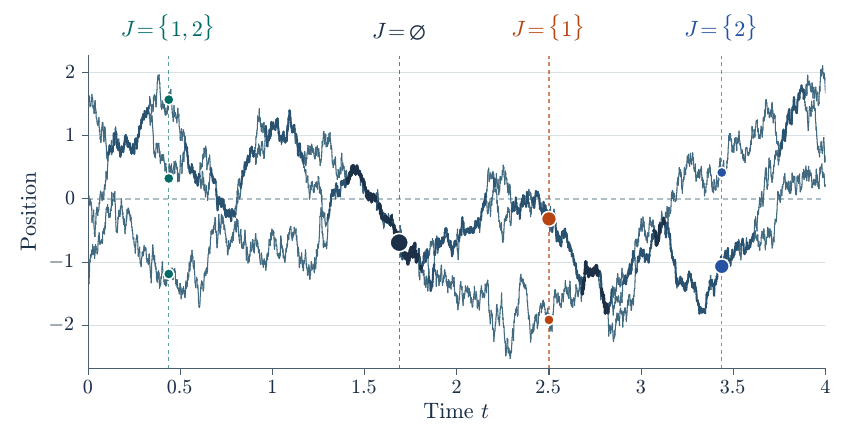}
 \caption{A sample path of the lattice approximation for three
 particles of equal mass. We take $r=(-4,0,4)$ and start the
 particles at $-3/2$, $0$ and $3/2$.
 The other parameters and the mesh are as in
 Figure~\ref{fig_colloidal_ou_paths}. At each marked time the area
 of a disc is proportional to the cluster mass. The colours
 correspond to the four regions in Figure~\ref{fig_projection_faces}.}
 \label{fig_three_particle_paths}
\end{figure}

The four times marked in Figure~\ref{fig_three_particle_paths}
correspond to the four possible choices of $J$ for $d=3$. For
instance, at time $t=5/2$ the second and third particles form a
cluster and $x_1<x_2=x_3$. Hence $J=\{1\}$ and
$\Pi_J=\{\{1\},\{2,3\}\}$.

For each $J\in\mathcal J$ we set
\begin{equation}\label{f_collision_face_weights}
 b_J=\prod_{\pi\in\Pi_J}m_\pi\prod_{j\in J}\Delta_j,\qquad
 h_\pi=\int_{I_\pi}h(u)\,du,
\end{equation}
with empty products equal to one. In these coordinates the exponent is
\[
 W_J(x)=\sum_\pi(h_\pi x_\pi-a m_\pi x_\pi^2)
 -\sum_{\pi,\pi'}m_\pi m_{\pi'}\mathsf J(x_\pi-x_{\pi'}).
\]

\begin{prp}\label{proposition_collision_face_measures}
For $a>0$, $h\in L_2$, and $dx=\prod_\pi dx_\pi$ on $E_J$,
\begin{align}
 \Xi^\xi\big|_{K_J}&=b_J\,dx,\label{f_projection_reference_face}\\
 \Lambda_{a,h}^\xi\big|_{K_J}&=(Z_{a,h}^\xi)^{-1}b_J e^{W_J(x)}\,dx.
 \label{f_equilibrium_collision_face}
\end{align}
With $Z_J=\int_{E_J}e^{W_J(x)}\,dx\in(0,\infty)$ we have
\begin{equation}\label{f_collision_face_masses}
 Z_{a,h}^\xi=\sum_{J\in\mathcal J}b_JZ_J,\qquad
 p_J:=\Lambda_{a,h}^\xi(K_J)=b_J Z_J/Z_{a,h}^\xi>0.
\end{equation}
Thus $\Lambda_{a,h}^\xi=\sum_J p_J\nu_J$ with $\min_J p_J>0$ and
$\nu_J=(\chi_J)_\#(Z_J^{-1}e^{W_J}dx)$.
\end{prp}
\begin{proof}
Since $d\xi=\sum_j\Delta_j\delta_{t_j}$, each choice of cuts $J$
occurs exactly once in~\eqref{f_reference_stratum_integral}, with
weight $b_J$. Ties of positions have zero Lebesgue measure. Weighting
by~\eqref{f_quadratic_equilibrium_density} gives the second identity.
Each chamber is open and nonempty. Dropping the interaction and
integrating over all positions gives
\[
 0< Z_J\leq(\pi/a)^{(|J|+1)/2}
 \prod_{\pi\in\Pi_J}\left(m_\pi^{-1/2}\exp\{h_\pi^2/(4am_\pi)\}\right).
\]
Summing over the finite partition gives~\eqref{f_collision_face_masses}.
\end{proof}

\begin{rem}
The coefficients $b_J$ are the weights $c_\theta$ of the finite
particle system in~\cite[Proposition~3.4, (3.2) and Remark~4.1]{KR2024}
with masses $p_i$, parameters $r_i$ and partition $\theta=\Pi_J$.
Its invariant measure pushes forward to $\Xi^\xi$. In particular
$b_\varnothing=1$ for the single cluster.
\end{rem}

\section{Projection representation and equilibrium geometry}
\label{section_projection_geometry}

Throughout this section we assume that $\xi$ is a finite-step
profile, $a>0$ and $h=0$. We identify $\Li(\xi)$ with the cone $K$
as in Subsection~\ref{subsection_collision_faces}. We have seen that
the equilibrium measure assigns positive mass to each face of $K$.
In order to estimate the variance on all these faces simultaneously,
we represent $\Lambda_{a,0}^\xi$ as the image of a log-concave
probability measure on $\R^d$ under the metric projection $\Proj$
onto $K$.

We take all gradients, Hessians and orthogonal projections with respect
to the scalar product $\langle\cdot,\cdot\rangle_p$. The corresponding
volume $d\mathrm{vol}_p(y)=(\prod_i p_i)^{1/2}dy$ is Lebesgue measure
in the orthonormal coordinates $(\sqrt{p_i}y_i)_i$. We set
\begin{equation}\label{f_projection_potential}
 V(y)=a\|\Proj y\|_{2,p}^2+2H(\Proj y)+\langle r,\Proj y-y\rangle_p.
\end{equation}
On the preimage of $x\in K$ the first two terms are constant.
We will see that integration of
$\exp\{\langle r,y-x\rangle_p\}$ over $y\in\Proj^{-1}(x)$ for $x\in K_J$,
together with the Jacobian of the change of coordinates, gives the
weight $b_J$ up to a factor independent of $J$.

\Needspace{6\baselineskip}
\subsection{A two-level example}
\label{subsection_projection_example}

Let us first explain why the projected measure gives positive mass
to configurations in which two particles occupy the same position.
For $y=(y_1,y_2)\in\R^2$ the projection preserves the centre of
mass and replaces $y_2-y_1$ by its positive part. Thus the whole
half-plane $\{y_2<y_1\}$ is mapped onto the diagonal.

\begin{exa}\label{exa_projection_two_particles}
Let $d=2$, $p=(q,1-q)$, $s=\sqrt{q(1-q)}$ and $\kappa=s\Delta_1$.
The vectors $\mathbf1=(1,1)$ and $e=(-(1-q),q)/s$ form an orthonormal
basis. For $x=m\mathbf1+\rho e\in K$ the coordinates are the mean
$m=qx_1+(1-q)x_2$ and the normalized gap $\rho=s(x_2-x_1)\geq0$.
Since $dm\,d\rho=s\,dx_1dx_2$,
\eqref{f_projection_reference_face} gives
\begin{equation}\label{f_projection_two_particle_reference}
 \Xi^\xi(dm,d\rho)=dm\big(\delta_0(d\rho)
       +\kappa\I_{(0,\infty)}(\rho)\,d\rho\big).
\end{equation}
For $y=m\mathbf1+ze$ we have $\Proj y=m\mathbf1+z_+e$ and
$\langle r,e\rangle_p=\kappa$. Thus all points with $z<0$ project
onto the collision face and
\[
 \int_{-\infty}^0e^{-V(m\mathbf1+ze)}dz
 =e^{-am^2}\int_{-\infty}^0e^{\kappa z}dz=\kappa^{-1}e^{-am^2}.
\]
For $z>0$, $\Proj y=y$ and $H(y)=s^2\mathsf J(z/s)$. Consequently,
\[
 \Proj_\#(e^{-V}dm\,dz)=
 \kappa^{-1}e^{-a(m^2+\rho^2)-2s^2\mathsf J(\rho/s)}\Xi^\xi(dm,d\rho).
\]
The interaction leaves the atom at $\rho=0$ unchanged before
normalization. A quadratic pair potential $\mathsf J(z)=\lambda z^2/2$,
$\lambda\geq0$, changes the factor $e^{-a\rho^2}$ for separated
particles to $e^{-(a+\lambda)\rho^2}$.
\end{exa}

\subsection{Preimages of faces and volume}
\label{subsection_projection_fibres}

In Example~\ref{exa_projection_two_particles} the preimage of a
point on the collision face is a half-line. In the general case
there is one normal direction for each equality $x_j=x_{j+1}$.
We describe these directions explicitly in order to integrate
over the preimage of each face.

For $J\in\mathcal J$ let $H_J=\spann K_J$ be the space of vectors
constant on each block of $\Pi_J$. Denoting the standard basis vectors
of $\R^d$ by $e_j^{\rm std}$, we set
$v_j=e_j^{\rm std}/p_j-e_{j+1}^{\rm std}/p_{j+1}$, $1\leq j<d$.
The following lemma gives the normal coordinates in the face
decomposition of~\cite[Fact~7.1]{McCoyTropp2014} for the cone $K$.

\begin{lem}\label{lem_face_normal_cone}
Let $J\in\mathcal J$ and $x\in K_J$.
\begin{enumerate}
\item[(i)] The outward normal cone of $K$ at $x$ is
$N_K(x)=N_J:=\{\sum_{j\notin J}S_jv_j:S_j\geq0\}\subset H_J^\perp$,
and $\Proj^{-1}(K_J)=K_J+N_J$.
\item[(ii)] Each $\eta\in N_J$ has a unique representation
\begin{equation}\label{f_projection_normal_coordinates}
 \eta=\sum_{j\notin J}S_jv_j,\qquad
 S_j=\sum_{i=\ell}^j p_i\eta_i\geq0
 \quad(\ell\leq j<k,\ \{\ell,\ldots,k\}\in\Pi_J).
\end{equation}
\item[(iii)] In the block positions $x_\pi$ and normal coordinates $S_j$,
\begin{equation}\label{f_projection_potential_on_cell}
 V(x+\eta)=a\sum_\pi m_\pi x_\pi^2+2H(x)+\sum_{j\notin J}\Delta_j S_j.
\end{equation}
\end{enumerate}
\end{lem}
\begin{proof}
For $x\in K_J$ the projection criterion reads
\begin{equation}\label{f_projection_normal_characterization}
 \Proj(x+\eta)=x\iff\eta\in N_K(x)\iff
 \langle\eta,z-x\rangle_p\leq0\quad\text{for all }z\in K.
\end{equation}
Since adjacent blocks are strictly separated, we may shift all the
positions in $\{\ell,\ldots,k\}\in\Pi_J$ slightly in either direction
or decrease the positions in $\{\ell,\ldots,j\}$ for $j<k$. Hence
\begin{equation}\label{f_projection_normal_prefix}
 \sum_{i=\ell}^k p_i\eta_i=0,\qquad
 S_j=\sum_{i=\ell}^j p_i\eta_i\geq0\quad(\ell\leq j<k).
\end{equation}
Setting $S_{\ell-1}=S_k=0$, we get $p_i\eta_i=S_i-S_{i-1}$ on
each block. This proves~\eqref{f_projection_normal_coordinates}
and the uniqueness of the coefficients. Conversely, for $j\notin J$
we have $v_j\perp H_J$ and $\langle v_j,z-x\rangle_p=z_j-z_{j+1}
\leq0$ for every $z\in K$. Hence $N_K(x)=N_J$ and (i) follows
from~\eqref{f_projection_normal_characterization}. To obtain (iii),
we use $\Proj(x+\eta)=x$ and $\langle r,v_j\rangle_p=-\Delta_j$
in~\eqref{f_projection_potential}.
\end{proof}

\begin{figure}[htbp]
 \centering
 \includegraphics[width=.80\linewidth]{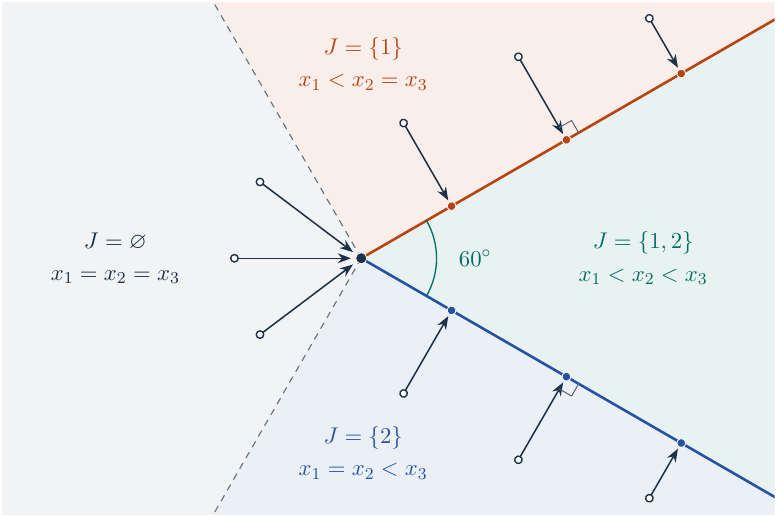}
 \caption{The preimages of the four collision faces in the plane
 $y_1+y_2+y_3=0$. The arrows join $y$ (open circle) to $x=\Proj y$
 (filled circle). The points of the $60^\circ$ sector on the right
 remain fixed. The whole region on the left projects onto the origin.}
 \label{fig_projection_faces}
\end{figure}

Let us return to the three particles of equal mass in
Figure~\ref{fig_three_particle_paths}. Since $K+c\mathbf1=K$ for
every $c\in\R$, the projection commutes with translations by
$c\mathbf1$ and $y-\Proj y$ is orthogonal to $\mathbf1$. Thus it
suffices to consider the plane $y_1+y_2+y_3=0$. The intersection of $K$
with this plane is the sector bounded by the rays
through $(-2,1,1)$ and $(-1,-1,2)$, as shown in
Figure~\ref{fig_projection_faces}.
For instance, in the region marked $J=\{1\}$ we have
$\Proj y=(y_1,z,z)$, where $z=(y_2+y_3)/2$.

\begin{lem}\label{lem_face_jacobian}
Let $y=x+\eta$, where $x\in K_J$ and $\eta\in N_J$.
In the coordinates $(x_\pi,S_j)$ we have
\begin{equation}\label{f_projection_cell_jacobian}
 d\mathrm{vol}_p(y)=\frac{\prod_\pi m_\pi}{\sqrt{\prod_i p_i}}
                     \prod_\pi dx_\pi\prod_{j\notin J}dS_j.
\end{equation}
\end{lem}
\begin{proof}
The block indicators are orthogonal with squared norms $m_\pi$.
For $\pi=\{\ell,\ldots,k\}$ let $B$ have columns
$e_j^{\rm std}-e_{j+1}^{\rm std}$, $\ell\leq j<k$, restricted to $\pi$.
The Gram matrix of the $v_j$ on this block is
$B^\top\diag(p_i^{-1}:i\in\pi)B$. Deleting any row of $B$ gives two
triangular blocks with diagonal entries $\pm1$. Hence, by the
Cauchy--Binet formula, the determinant of the Gram matrix equals
\begin{equation}\label{f_projection_normal_determinant}
 D_{\ell,k}=\sum_{i\in\pi}\prod_{j\in\pi\setminus\{i\}}p_j^{-1}
 =\frac{m_\pi}{\prod_{i\in\pi}p_i}.
\end{equation}
For a singleton the determinant equals one. The normal vectors on distinct blocks are
orthogonal and lie in $H_J^\perp$. Hence each block contributes
$\sqrt{m_\pi D_{\ell,k}}=m_\pi/\sqrt{\prod_{i\in\pi}p_i}$ to the
Jacobian.
\end{proof}

\subsection{The equilibrium measure as a projection}
\label{sec_projection_representation}

On the interior of $K$ the projection is the identity and
$V(x)=a\|x\|_{2,p}^2+2H(x)$. Comparing $d\mathrm{vol}_p$ with
\eqref{f_projection_reference_face} on this set determines the
factor by which we have to multiply the projected measure. We
will show that the same factor gives the required density on
every collision face. We set
$C_\xi=(\prod_i p_i)^{1/2}\prod_{j<d}\Delta_j$ and
$Z_V=\int_{\R^d}e^{-V}\,d\mathrm{vol}_p$.

\begin{prp}\label{prop_projection_lift}
We have
\begin{equation}\label{f_projection_pushforward_exact}
 C_\xi\Proj_\#(e^{-V}d\mathrm{vol}_p)
 =e^{-a\|x\|_{2,p}^2-2H(x)}\Xi^\xi(dx).
\end{equation}
In particular $C_\xi Z_V=Z_{a,0}^\xi\in(0,\infty)$ and
\begin{equation}\label{f_projection_lifted_probability}
 \Proj_\#\nu=\Lambda_{a,0}^\xi,\qquad
 \nu(dy)=Z_V^{-1}e^{-V(y)}d\mathrm{vol}_p(y).
\end{equation}
\end{prp}
\begin{proof}
By Lemma~\ref{lem_face_normal_cone}, $\Proj^{-1}(K_J)=K_J+N_J$.
Integrating the density over the normal coordinates and using
\eqref{f_projection_potential_on_cell}, \eqref{f_projection_cell_jacobian}
and $\int_0^\infty e^{-\Delta_j S_j}\,dS_j=\Delta_j^{-1}$, we get
\begin{equation}\label{f_projection_projected_face}
 \left.\Proj_\#(e^{-V}d\mathrm{vol}_p)\right|_{K_J}
 =e^{-a\|x\|_{2,p}^2-2H(x)}
 \frac{\prod_\pi m_\pi}{\sqrt{\prod_i p_i}}
 \prod_{j\notin J}\Delta_j^{-1}\prod_\pi dx_\pi.
\end{equation}
Multiplying by $C_\xi$, we cancel the factors $\Delta_j^{-1}$,
$j\notin J$, and obtain the coefficient $b_J$ in
\eqref{f_projection_reference_face}. This proves
\eqref{f_projection_pushforward_exact}, since the sets $K_J$ partition
$K$. In particular $C_\xi Z_V=Z_{a,0}^\xi$, which yields
\eqref{f_projection_lifted_probability}.
\end{proof}

\begin{figure}[htbp]
 \centering
 \includegraphics[width=.93\linewidth]{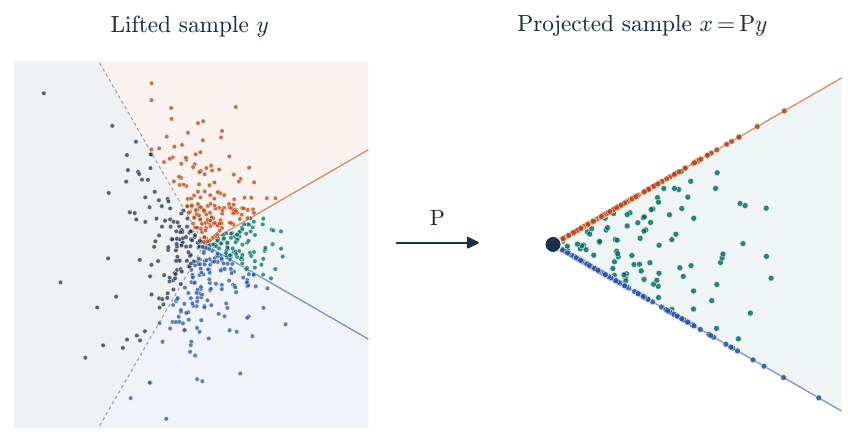}
 \caption{The left panel shows 512 independent samples from the law of
 $Y-m(Y)\mathbf1$. The right panel shows their projections onto $K$
 on a larger scale. The parameters are as in
 Figure~\ref{fig_three_particle_paths}.}
 \label{fig_projected_equilibrium}
\end{figure}

Let $Y$ have distribution $\nu$. Since $\Proj$ preserves the mean
and commutes with translations by $c\mathbf1$, we have
$\Proj(Y-m(Y)\mathbf1)=\Proj Y-m(\Proj Y)\mathbf1$.
Hence, by~\eqref{f_projection_lifted_probability}, the projection
of $Y-m(Y)\mathbf1$ has the equilibrium distribution of the relative
positions. Figure~\ref{fig_projected_equilibrium} illustrates this
for three particles. The atom at the origin corresponds to the
event that all three particles form one cluster.

\begin{xrem}
For $d=1$, $\Proj$ is the identity, $C_\xi=1$ and $\nu$ has Gaussian
density proportional to $e^{-ay^2}$. For Gaussians projected onto
polyhedra in the inverse-covariance metric, Everink, Dong and Andersen
\cite[Lemma~2.3]{EverinkDongAndersen2023} likewise integrate over
normal preimages to obtain face densities.
\end{xrem}

\subsection{Projection derivatives and tangential curvature}
\label{sec_projection_convexity}

We next show that the derivative of $\Proj$ at almost every $y$
coincides with the operator of averaging over the clusters of $\Proj y$.
This will allow us to estimate the curvature of $V$ in the directions
tangent to the collision faces.

\noindent\textbf{Definition.}
We call the set $K_J+\operatorname{relint}N_J$ the
\emph{projection cell} of $K_J$, where the interior of $N_J$ is taken
in $H_J^\perp$. For $y$ in this cell we set $Q(y)=\Proj_{H_J}$, the
orthogonal projection onto $H_J$, and put $Q(y)=0$ outside all cells.

\begin{lem}\label{lemma_projection_cells}
The cells are disjoint, open and cover $\R^d$ up to a
$\mathrm{vol}_p$-null set. On the cell of $K_J$,
\begin{equation}\label{f_projection_derivative}
 \Proj y=\Proj_{H_J}y,\qquad
 D\Proj(y)=Q(y)=\Proj_{H_J}=\pr_{\Proj y}\big|_{L_2(\xi)}.
\end{equation}
Thus $Q$ is measurable, $Q^*=Q=Q^2$ and $0\leq Q\leq I$.
\end{lem}
\begin{proof}
By Lemma~\ref{lem_face_normal_cone}, the sets $K_J+N_J$ partition
$\R^d$ and $\Proj(x+\eta)=x=\Proj_{H_J}(x+\eta)$ for $x\in K_J$,
$\eta\in N_J$. In the coordinates of Lemma~\ref{lem_face_jacobian}
the cell is given by the strict inequalities $S_j>0$, $j\notin J$,
and $(x_\pi)_{\pi\in\Pi_J}\in E_J$. It is therefore open, and the
complement of the union of the cells lies in finitely many hyperplanes.
On each cell $\Proj$ agrees with the linear map $\Proj_{H_J}$.
For $i\in\pi\in\Pi_J$ we have
$(\Proj_{H_J}y)_i=m_\pi^{-1}\sum_{k\in\pi}p_ky_k$, which
proves~\eqref{f_projection_derivative} by Lemma~\ref{lemma_cluster_averaging}(ii).
\end{proof}

We treat the three terms of~\eqref{f_projection_potential} separately.
The first identity is Moreau's formula for the convex indicator
of $K$~\cite[Section~4.b and Propositions~5.b, 7.b and 7.d]{Moreau1965}.

\begin{lem}\label{lem_projection_norm}
The convex function
\begin{equation}\label{f_projection_supremum}
 \Phi(y)=\tfrac12\|\Proj y\|_{2,p}^2
 =\sup_{z\in K}\{\langle y,z\rangle_p-\tfrac12\|z\|_{2,p}^2\}
\end{equation}
is continuously differentiable with Lipschitz gradient $\Proj y$.
\end{lem}
\begin{proof}
Completing the square gives the maximizer $\Proj y$, orthogonal to
$y-\Proj y$ since $K$ is a cone. Using the maximizers at $y$ and
$y+w$ in turn gives
\[
 0\leq\Phi(y+w)-\Phi(y)-\langle\Proj y,w\rangle_p
 \leq\langle\Proj(y+w)-\Proj y,w\rangle_p\leq\|w\|_{2,p}^2.
\]
Here we used the nonexpansiveness of the metric projection.
\end{proof}

\begin{lem}\label{lemma_pair_projection_convexity}
$H\circ\Proj$ is convex and continuously differentiable with Lipschitz
gradient $F_{\Proj y}$. Its Hessian on the cells equals
$R(y)=Q(y)D^2H(\Proj y)Q(y)\geq0$, and its distributional Hessian
is $R\,d\mathrm{vol}_p$.
\end{lem}
\begin{proof}
In the weighted coordinates
\[
 H(x)=\tfrac12\sum_{i,j}p_ip_j\mathsf J(x_i-x_j),\qquad
 (F_x)_i=\sum_jp_j\mathsf J'(x_i-x_j).
\]
Let $x=\Proj y\in K_J$. Since $\mathsf J'$ is nondecreasing, so are
the coordinates of $F_x$. Moreover, $(F_x)_i=(F_x)_j$ whenever
$x_i=x_j$. Thus $F_x\in K\cap H_J$. Since $y-x\in H_J^\perp$ and
$z-\Proj z$ belongs to the polar cone of $K$, we have
$\langle F_x,y-x\rangle_p=0$ and $\langle F_x,z-\Proj z\rangle_p\leq0$.
By the convexity of $H$,
\[
 H(\Proj z)-H(x)\geq\langle F_x,\Proj z-x\rangle_p
 \geq\langle F_x,z-y\rangle_p.
\]
This proves the convexity of $H\circ\Proj$. Interchanging $y$ and
$z$ and using Lemma~\ref{lemma_pair_energy_gradient}, we get
\[
 0\leq H(\Proj z)-H(x)-\langle F_x,z-y\rangle_p
 \leq\langle F_{\Proj z}-F_x,z-y\rangle_p
 \leq L\|z-y\|_{2,p}^2.
\]
Hence the gradient equals $F_{\Proj y}$ and is $L$-Lipschitz.
On each cell the chain rule gives the Hessian $R$ by
\eqref{f_projection_derivative}, with
\[
 \langle D^2H(x)w,w\rangle_p
 =\tfrac12\sum_{i,j}p_ip_j\mathsf J''(x_i-x_j)(w_i-w_j)^2
 \in[0,L\|w\|_{2,p}^2].
\]
The weak derivative of the Lipschitz gradient agrees almost
everywhere with its classical derivative. Since the cells have full
measure, the distributional Hessian is $R\,d\mathrm{vol}_p$.
\end{proof}

To prove convexity of the last term in~\eqref{f_projection_potential},
we compare the partial sums $s_j(y)=\sum_{i=1}^j p_i y_i$ with
$C_j(y)=s_j(\Proj y)$, $0\leq j\leq d$.

\begin{lem}\label{lem_cumulative_minorant}
The polygonal interpolation $C_y$ of $(t_j,C_j(y))$ is the greatest
convex minorant of $(t_j,s_j(y))$. In particular
\begin{equation}\label{f_projection_minorant_formula}
 C_j(y)=\min\left\{\sum_{i=0}^d\alpha_i s_i(y):
 \alpha_i\geq0,\ \sum_i\alpha_i=1,\ \sum_i\alpha_i t_i=t_j\right\}
\end{equation}
is concave in $y$ for fixed $j$.
\end{lem}
\begin{proof}
The first assertion is the projection formula of Natile and
Savar\'e~\cite[Theorem~3.1]{NatileSavare2009} applied to step
functions. We give a direct proof in our coordinates.
Let $\Proj y\in K_J$ and let
$S_j$, $j\notin J$, be the normal coordinates of $y-\Proj y$.
Setting $S_0=S_d=0$ and $S_j=0$ for $j\in J$, we get
from~\eqref{f_projection_normal_prefix}
\begin{equation}\label{f_projection_cumulative_conditions}
 s_j(y)-C_j(y)=S_j\geq0,\qquad C_d(y)=s_d(y).
\end{equation}
The slopes $(\Proj y)_i$ of $C_y$ are nondecreasing. Hence $C_y$
is a convex minorant, with $C_y(t_j)=s_j(y)$ at both endpoints and
at each change of slope. Between two successive such points every
convex minorant lies below the chord joining them and thus below $C_y$.

For $t\in[0,1]$ let $G(t)$ be the minimum
in~\eqref{f_projection_minorant_formula} with $t_j$ replaced by $t$.
For any admissible weights $\alpha_i$, Jensen's inequality gives
\[
 C_y(t)\leq\sum_i\alpha_i C_y(t_i)\leq\sum_i\alpha_i s_i(y).
\]
Now take two successive contact points $t_k,t_\ell$ with
$t_k\leq t\leq t_\ell$. Expressing $t$ as a convex combination of
$t_k$ and $t_\ell$ gives equality in both inequalities, since $C_y$
is affine on this interval. Thus $G=C_y$. Taking $t=t_j$ proves
\eqref{f_projection_minorant_formula}. In particular, $C_j$ is
concave as the minimum of linear functions of $y$.
\end{proof}

Write $\Psi_r(y)=\langle r,\Proj y-y\rangle_p$. We order Hessians
as measures by testing against each $u\in\R^d$ and nonnegative
$\varphi\in C_c^\infty(\R^d)$. Thus $D^2V\geq 2aQ\,d\mathrm{vol}_p$
means that
\[
 \langle (D^2V)[\varphi]u,u\rangle_p
 =\int V\,\partial_u^2\varphi\,d\mathrm{vol}_p
 \geq 2a\int \varphi\langle Q u,u\rangle_p\,d\mathrm{vol}_p.
\]

\begin{prp}\label{prop_projection_curvature}
The potential $V$ is convex and $V(y)\geq a\|\Proj y\|_{2,p}^2$.
The function $\Psi_r$ is convex and piecewise linear, with nonnegative
matrix-valued Hessian supported on cell boundaries. On $\R^d$,
\begin{equation}\label{f_projection_curvature}
 D^2V=(2aQ+2R)\,d\mathrm{vol}_p+D^2\Psi_r
      \geq2aQ\,d\mathrm{vol}_p.
\end{equation}
The classical Hessian equals $2aQ+2R$ everywhere on the open cells
and hence almost surely at $Y$ with law $\nu$.
\end{prp}
\begin{proof}
Since $s_d=C_d$, summation by parts gives
\[
 \Psi_r(y)=\sum_{j=1}^{d-1}\Delta_j\big(s_j(y)-C_j(y)\big).
\]
Thus $\Psi_r$ is convex and nonnegative by Lemma~\ref{lem_cumulative_minorant}.
Its directional second derivatives are nonnegative measures vanishing
inside the cells, where $\Psi_r$ is linear. Polarization gives the
assertion about $D^2\Psi_r$.

By Lemmas~\ref{lemma_projection_cells} and~\ref{lem_projection_norm},
the Lipschitz gradient of $\Phi$ has weak derivative $Q$.
Using $V=2a\Phi+2H\circ\Proj+\Psi_r$ and
Lemma~\ref{lemma_pair_projection_convexity}, we obtain the convexity
of $V$, the lower bound and~\eqref{f_projection_curvature}.
The open cells have full $\nu$-measure since $\nu\ll\mathrm{vol}_p$.
\end{proof}

\section{The Dirichlet form and the colloidal OU dynamics}
\label{section_e_W}

We now construct a diffusion which is reversible with respect to the
equilibrium measure~\eqref{f_intro_invariant} for an arbitrary bounded
nondecreasing function $\xi$. For this purpose we start with the
Dirichlet form constructed in~\cite{KR2024} and replace its reference
measure $\Xi=\Xi^\xi$ by $e^W\Xi$. We describe the domain of
the new form and the additional drift due to $W$. We then apply
the results to $W(g)=\langle h,g\rangle-a\|g\|_2^2-2H(g)$ with
$a>0$, $h\in L_2$ and $\mathsf J$ as in~\eqref{f_pair_assumptions}.

\Needspace{6\baselineskip}
\subsection{The projected derivative and the reference form}
\label{subsection_unweighted_form}

Suppose first that $g$ consists of finitely many clusters. Varying
their positions while keeping their masses fixed, we obtain precisely
the directions in $L_2(g)$ by Lemma~\ref{lemma_cluster_averaging}(ii).
This suggests the following definition of the derivative for an
arbitrary configuration. For a smooth function $U$ on $L_2$ we set
$\D U(g)=\pr_g\nabla^{L_2}U(g)$, $g\in\Li(\xi)$.
Since a bounded cylinder function need not be integrable with
respect to $\Xi$, we first introduce the linear space $\FC_0$
generated by the functions
\begin{equation}\label{f_form_of_U}
 U(g)=u(\langle g,\vec h\rangle)\varphi(\|g\|_2^2),\qquad
 \langle g,\vec h\rangle=(\langle g,h_j\rangle)_{j=1}^m,
\end{equation}
where $h_j\in L_2$, $u\in\Cfb(\R^m)$ is bounded and smooth with
bounded derivatives of all orders, and $\varphi\in\Cfo(\R)$ is
smooth with compact support. We consider the restrictions of these
functions to $\Li(\xi)$. Omitting the arguments of $u$ and $\varphi$,
we get
\begin{equation}\label{f_derivativ_D}
 \D U(g)=\varphi\sum_j\partial_j u\,\pr_g h_j+2u\varphi'g.
\end{equation}
For $g\in\St\cap\Li(\xi)$ we denote by $L_0U(g)$ the trace of
the Hessian of $U$ on $L_2(g)$. Since $\pr_g g=g$, we have
\begin{align*}
 L_0U(g)&=\varphi\sum_{i,j}\partial_i\partial_ju\,
                 \langle\pr_g h_i,\pr_g h_j\rangle
            +4\varphi'\sum_j\partial_ju\,\langle h_j,g\rangle\\
 &\quad+u(4\varphi''\|g\|_2^2+2\varphi'\sharp g).
\end{align*}
The mixed term is twice the inner product of the projected
derivatives of the two factors in~\eqref{f_form_of_U}, which gives
the coefficient $4$. We use the integration-by-parts formula
of~\cite[Theorem~5.6]{KR2024} in the following form.

\begin{thm}
For $U,V\in\FC_0$,
\begin{equation}\label{f_int_by_parts_for_Xi}
 \int\langle\D U,\D V\rangle\,d\Xi
 =-\int V\bigl(L_0U+\langle\nabla^{L_2}U,\xi-\pr_g\xi\rangle\bigr)\,d\Xi.
\end{equation}
\end{thm}

To see how~\eqref{f_int_by_parts_for_Xi} follows from
\cite[Theorem~5.6]{KR2024}, we first replace each $h_j$ by
$\pr_\xi h_j\in L_2(\xi)$. This leaves both sides unchanged, since
$g\in L_2(\xi)$, $L_2(g)\subseteq L_2(\xi)$ and
$\xi-\pr_g\xi\in L_2(\xi)$. Write $U=AB$, where $A$ and $B$ are
the two factors in~\eqref{f_form_of_U}. We apply the cited formula
to $A$ and $B$ separately, with test functions $BV$ and $AV$,
respectively. For $A$ we use an additional radial cutoff equal to
one on a neighbourhood of the support of $V$. Adding the two
identities and using the product rule gives~\eqref{f_int_by_parts_for_Xi}
with the mixed term $2\langle\D A,\D B\rangle$ in $L_0U$.

By~\cite[Proposition~5.2]{KR2024}, $\FC_0$ is dense in $\LL$.
The function multiplying $V$ in~\eqref{f_int_by_parts_for_Xi} is
bounded by $C(1+\sharp g)$ on a ball and vanishes outside this ball.
Hence it belongs to $\LL$ by~\eqref{f_reference_local_cluster_moments}.
Consequently, by~\cite[Proposition~I.3.3]{Ma:1992}, the form
\[
 \e(U,V)=\frac12\int\langle\D U,\D V\rangle\,d\Xi,\qquad U,V\in\FC_0,
\]
is closable. We denote the closure by $(\e,\Dom)$ and write
$\e(U)=\e(U,U)$ and $\e_1(U)=\e(U)+\|U\|_{\LL}^2$.
By continuity, $\D$ extends to a map from $(\Dom,\e_1^{1/2})$
into $L_2(\Xi;L_2)$ and~\eqref{f_int_by_parts_for_Xi} holds for
every $V\in\Dom$. The form has the Markov property
by~\cite[Proposition~5.11(iii)]{KR2024}.

We will use the following functions to obtain a compact nest
for the weighted form.

\begin{lem}[{\cite[Lemma~6.1]{KR2024}}]\label{lemma_functions_with_compact_support}
For $2\leq p\leq5/2$, $g_0\in\Li(\xi)$ and $\varphi\in\Cfo(\R)$,
we have $\varphi(\|\cdot-g_0\|_p^p)\in\Dom$, where $\varphi(+\infty)=0$.
\end{lem}

The sets
\begin{equation}\label{f_K_n}
 K_n=\{g\in\Li(\xi):\|g\|_{2+1/n}\leq n\},\qquad n\geq1,
\end{equation}
are compact by~\cite[Lemma~5.1]{Konarovskyi:2017:EJP}. The preceding
lemma with $p=2+1/n$, $n\geq2$, is used in~\cite[Propositions~6.4
and~6.5]{KR2024} to show that $(K_n)$ is an $\e$-nest. We recall
also~\cite[Proposition~6.6 and Theorem~7.6]{KR2024}.

\begin{thm}
The form $(\e,\Dom)$ is a quasi-regular local symmetric Dirichlet
form on $\LL$ with nest $(K_n)$ and intrinsic metric given by
the $L_2$-distance.
\end{thm}

\subsection{The weighted form and its domain}
\label{subsection_weighted_form}
\label{section_ou}

In order to apply the integration by parts formula to the weighted
measure we need to define $\D W$. Even for $W(g)=-a\|g\|_2^2$,
$a>0$, we have $W\notin L_2(\Xi)$, as one sees by considering
constant configurations. Since each test function in $\FC_0$
vanishes outside a ball, it suffices to define the derivative of
$W$ locally.

For $r>0$ let $B_r=\{g\in\Li(\xi):\|g\|_2<r\}$. We say that
a measurable function $U$ belongs to $\Dom_{loc}$ if for each
$n\geq1$ there exists $U_n\in\Dom$ such that $U=U_n$ $\Xi$-a.e.
on $B_n$. We set $\D U=\D U_n$ on $B_n$. Indeed, if $V\in\Dom$
vanishes on $B_n$, then $\D V$ vanishes there $\Xi$-a.e., as
one sees by multiplying $V$ by radial cutoffs supported in $B_n$
and using~\cite[Proposition~5.11(v)]{KR2024}.
Approximating $U_n$ in the form norm by functions from $\FC_0$
and using~\eqref{f_derivativ_D}, we get
\begin{equation}\label{f_D_is_tangential}
 \pr_g\D U(g)=\D U(g)\qquad\text{for }\Xi\text{-a.e. }g.
\end{equation}

\begin{lem}\label{lemma_D_loc}
We have $U\in\Dom_{loc}$ if and only if
$U\varphi(\|\cdot\|_2^2)\in\Dom$ for every $\varphi\in\Cfo(\R)$.
\end{lem}

\begin{proof}
Let $U\in\Dom_{loc}$. For $n$ sufficiently large,
$U\varphi(\|\cdot\|_2^2)=U_n\varphi(\|\cdot\|_2^2)$ belongs to
$\Dom$ by~\cite[Proposition~5.11(v)]{KR2024}, since the cutoff
and its derivative are bounded. The converse follows by taking
$\varphi=1$ on $[0,n^2]$ for each $n$.
\end{proof}

We first assume that $W\in\Dom_{loc}$ is essentially bounded
above. Then the measure $\tilde\Xi^W(dg)=e^{W(g)}\Xi(dg)$ is
equivalent to $\Xi$ and finite on balls. To obtain an
integration-by-parts formula for $\tilde\Xi^W$ we need the
following lemma.

\begin{lem}\label{lemma_e_W}
We have $e^W\in\Dom_{loc}$ with $\D e^W=e^W\D W$. For $V\in\FC_0$,
$Ve^W\in\Dom$ and $\D(Ve^W)=e^W(\D V+V\D W)$.
\end{lem}

\begin{proof}
Let $\supp V\subset B_n$ and let $W_n\in\Dom$ coincide with $W$
on $B_n$ $\Xi$-a.e. We take $f,k\in\Cfb(\R)$ such that $f(x)=e^x$
for $x\leq\esssup W$ and $k(y)=y$ for $|y|\leq1+\|V\|_\infty$.
Since $F(x,y)=f(x)k(y)$ vanishes at $(0,0)$, we can apply the
chain rule~\cite[Proposition~5.11(ii)]{KR2024} to $F(W_n,V)=Ve^W$.
This gives the assertion for $Ve^W$. Taking for $V$ a cutoff
equal to one on $B_{n-1}$, we obtain the first assertion as well.
\end{proof}

\begin{thm}\label{theorem_int_by_parts_for_Xi_W}
For $U,V\in\FC_0$,
\[
 \int\langle\D U,\D V\rangle\,d\tilde\Xi^W
 =-\int V\bigl(L_0U+\langle\nabla^{L_2}U,\xi-\pr_g\xi+\D W\rangle\bigr)
 \,d\tilde\Xi^W.
\]
\end{thm}

\begin{proof}
By Lemma~\ref{lemma_e_W} we can replace $V$ by $Ve^W$ in
\eqref{f_int_by_parts_for_Xi}. The assertion follows from the
product rule and the equality
$\langle\D U,\D W\rangle=\langle\nabla^{L_2}U,\D W\rangle$
due to~\eqref{f_D_is_tangential}.
\end{proof}

For instance, $W(g)=\int_0^1\eta(g(s))ds$ with $\eta\in\Cfb(\R)$
gives $\D W(g)=\eta'(g)$ by~\cite[Proposition~8.4]{KR2024}.
From now on until the end of Subsection~\ref{subsection_empirical_mass}
we impose the following conditions on $W$.

\begin{assumption}\label{assumption_weighted_form}
The potential $W\in\Dom_{loc}$ is essentially bounded above on
$\Li(\xi)$ and essentially bounded below on each $B_n$ with respect
to $\Xi$. Moreover,
\begin{equation}\label{f_estim_assumpt_for_W}
 \int\bigl(\sharp g+\|g\|_2^2+\|\D W(g)\|_2^2\bigr)
 \,\tilde\Xi^W(dg)<\infty.
\end{equation}
\end{assumption}

Since $\sharp g\geq1$, we have $0<Z_W=\tilde\Xi^W(\Li(\xi))<\infty$.
We set $\Xi^W=Z_W^{-1}\tilde\Xi^W$ and $C_W=Z_W^{-1}e^{\esssup W}$.

Assumption~\ref{assumption_weighted_form} gives the integrability
of $\sharp g$. Since $\sharp g$ occurs in $L_0U$ whenever we use
a radial cutoff, we will also need its square integrability.

\begin{lem}\label{lemma_sharp_square_integrable}
The function $g\mapsto\sharp g$ belongs to $\LO$.
\end{lem}

\begin{proof}
On $\{\sharp g\leq\|g\|_2\}$ we estimate $(\sharp g)^2$ by
$\|g\|_2^2$. Decomposing the complement according to the number
of clusters and using $\Xi^W\leq C_W\Xi$, we get
\[
 \int(\sharp g)^2d\Xi^W
 \leq\int\|g\|_2^2d\Xi^W+C_W\sum_{n\geq1}n^2\Xi_n^\xi(B_n^2).
\]
The integral on the right-hand side is finite by~\eqref{f_estim_assumpt_for_W}.
By~\eqref{f_reference_ball_bound} and Stirling's formula, the $n$th
root of the summand is $O(n^{-1/2})$.
\end{proof}

Since $\Xi^W$ is a probability measure, we can now consider
bounded cylinder functions without cutoffs. We denote by $\FC_b$
the set of functions $U(g)=u(\langle g,\vec h\rangle)$ with
$u,\vec h$ as in~\eqref{f_form_of_U}.

\begin{rem}\label{lemma_derivatives}
For $U\in\FC_b$, the three expressions
\[
 \nabla^{L_2}U=\sum_j\partial_ju\,h_j,\quad
 \D U=\sum_j\partial_ju\,\pr_g h_j,\quad
 L_0U=\sum_{i,j}\partial_i\partial_ju\,\langle\pr_g h_i,\pr_g h_j\rangle
\]
are bounded in their respective norms.
\end{rem}

\begin{prp}\label{proposition_int_by_parts_for_OU}
For $U,V\in\FC_b\cup\FC_0$,
\begin{equation}\label{f_int_by_parts_for_Xi_OU}
 \int\langle\D U,\D V\rangle\,d\Xi^W
 =-\int V\bigl(L_0U+\langle\nabla^{L_2}U,\xi-\pr_g\xi+\D W\rangle\bigr)\,d\Xi^W.
\end{equation}
\end{prp}

\begin{proof}
We fix $\chi\in\Cfo(\R)$ such that $0\leq\chi\leq1$ and $\chi=1$
in a neighbourhood of $[0,1]$. For $\zeta_n(g)=\chi(\|g\|_2^2/n^2)$
we have $\|\nabla^{L_2}\zeta_n\|_2\leq C/n$ and
$|L_0\zeta_n|\leq C(1+\sharp g)/n^2$. Applying
Theorem~\ref{theorem_int_by_parts_for_Xi_W} to $U\zeta_n,V\zeta_n$
and dividing by $Z_W$, we obtain~\eqref{f_int_by_parts_for_Xi_OU}
in the limit as $n\to\infty$. Indeed, the integrands are bounded by
$C(1+\sharp g+\|\D W(g)\|_2)$, which is integrable by~\eqref{f_estim_assumpt_for_W}.
\end{proof}

We define the symmetric bilinear form
\[
 \e^W(U,V)=\frac12\int\langle\D U,\D V\rangle\,d\Xi^W,
 \qquad U,V\in\FC_b,
\]
on $\LO$. Since the algebra $\FC_b$ generates the Borel
$\sigma$-algebra, it is dense in $\LO$. By~\eqref{f_int_by_parts_for_Xi_OU},
we have $\e^W(U,V)=-\langle L^WU,V\rangle_{\LO}$, where
\begin{equation}\label{f_L_OU}
 L^WU(g)=\tfrac12\bigl[L_0U(g)+\langle\nabla^{L_2}U(g),
                  \xi-\pr_g\xi+\D W(g)\rangle\bigr].
\end{equation}
Note that the scalar product of $\xi-\pr_g\xi$ with $\D U$
would vanish, since $\D U(g)\in L_2(g)$. By~\eqref{f_estim_assumpt_for_W},
$L^WU\in\LO$ for every $U\in\FC_b$. Thus $(\e^W,\FC_b)$ is
closable by~\cite[Proposition~I.3.3]{Ma:1992}. We denote its
closure by $(\e^W,\Dom^W)$ and its generator also by $L^W$.
As for the reference form, we set $\e^W(U)=\e^W(U,U)$,
$\e_1^W(U)=\e^W(U)+\|U\|_{\LO}^2$
and extend $\D$ by continuity to $\Dom^W$. The Markov property
follows by approximating normal contractions by smooth contractions
and using the chain rule on $\FC_b$.

We next show that the derivative obtained by closing the weighted
form agrees locally with the derivative defined by means of the
reference form. In particular, we will be able to use $\FC_0$ as
a core for both forms.

\begin{lem}\label{lemma_connection_with_e_Dom}
The following assertions hold.
\begin{enumerate}[(i)]
\item $\Dom\subset\Dom^W$ and $\e^W(U,U)\leq C_W\e(U)$ for $U\in\Dom$.
\item Every subset of $\Dom$ dense in the norm $\e_1^{1/2}$ is
dense in $\Dom^W$ in the norm $(\e_1^W)^{1/2}$.
\item For $U\in\Dom^W$ and $r>0$ there is $U_r\in\Dom$ such that
$U=U_r$ and $\D U=\D U_r$ $\Xi^W$-a.e. on $B_r$.
\end{enumerate}
\end{lem}

\begin{proof}
(i) We first show that $\FC_0\subset\Dom^W$. Let $\Proj_n$ denote
the orthogonal projection onto functions constant on dyadic intervals
of length $2^{-n}$. Replacing $\|g\|_2^2$ by $\|\Proj_n g\|_2^2$ in
\eqref{f_form_of_U}, we obtain $U_n\in\FC_b$. Then $U_n(g)\to U(g)$
and
\[
 \D U_n(g)=\varphi(\|\Proj_n g\|_2^2)\sum_j\partial_j u\,\pr_g h_j
       +2u\varphi'(\|\Proj_n g\|_2^2)\pr_g\Proj_n g
 \longrightarrow\D U(g)
\]
in $L_2$ for every $g$. Since $\|\pr_g\Proj_n g\|_2\leq\|\Proj_n g\|_2$
and $\varphi'$ has compact support, $U_n$ and $\|\D U_n\|_2$
are uniformly bounded. Thus $\FC_0\subset\Dom^W$ with the same
derivative by dominated convergence. The estimates
$\e^W(U,U)\leq C_W\e(U)$ and $\e_1^W(U)\leq C_W\e_1(U)$ now follow
on $\FC_0$ from $\Xi^W\leq C_W\Xi$, and on $\Dom$ by approximation.

(ii) For $U\in\FC_b$ we have $\zeta_n U\in\FC_0$. Since
$\|\D\zeta_n\|_2\leq C/n$, the product rule implies that $\zeta_n U$
converges to $U$ in the norm $(\e_1^W)^{1/2}$. Hence $\Dom$ is
dense in $\Dom^W$ in this norm, and (ii) follows from (i).

(iii) Fix $n>r$. Since $W$ is essentially bounded below on the
support of $\zeta_n$, we have $\Xi\leq c_n\Xi^W$ there. Thus
$\e_1(\zeta_n V)\leq c'_n\e^W_1(V)$ for $V\in\FC_b$ by the
product rule. Approximating $U$ in $\Dom^W$ by such functions $V$,
we obtain $U_r=\zeta_n U\in\Dom$. Since $\zeta_n=1$ and
$\D\zeta_n=0$ on $B_r$, the product rule gives $\D U_r=\D U$
there.
\end{proof}

\begin{lem}\label{lemma_dom_OU}
We have
\[
 \Dom^W=\{U\in\Dom_{loc}:U,\|\D U\|_2\in\LO\},\qquad
 \e^W(U,V)=\tfrac12\int\langle\D U,\D V\rangle\,d\Xi^W
\]
for $U,V\in\Dom^W$, with the local derivatives.
\end{lem}

\begin{proof}
The inclusion of $\Dom^W$ in the set on the right and the formula
for $\e^W$ follow from Lemma~\ref{lemma_connection_with_e_Dom}(iii).
Conversely, let $U\in\Dom_{loc}$ with $U,\|\D U\|_2\in\LO$.
Then $\zeta_n U\in\Dom\subset\Dom^W$ by Lemma~\ref{lemma_D_loc}.
By dominated convergence $\zeta_n U\to U$ in $\LO$. Moreover,
$\D(\zeta_n U)=\zeta_n\D U+U\D\zeta_n\to\D U$ in $L_2(\Xi^W;L_2)$,
since the last term has norm at most $C\|U\|_{\LO}/n$.
\end{proof}

\begin{prp}[{\cite[Proposition~7.1]{KR2024}}]\label{prop_lipschitz_continuity}
Let $B\subseteq\Li(\xi)$ be convex and relatively open. If $U\in\Dom$
and $\|\D U\|_2\leq1$ $\Xi$-a.e. on $B$, then $U$ has a
$1$-Lipschitz modification on $B$.
\end{prp}

\begin{cor}\label{corollary_lipschitz_local}
Proposition~\ref{prop_lipschitz_continuity} holds for $U\in\Dom_{loc}$.
\end{cor}

\begin{proof}
Applying Proposition~\ref{prop_lipschitz_continuity} to $U_n$ on
$B\cap B_n$, we obtain a $1$-Lipschitz modification of $U$ there.
Since $\Xi$ has full support, the modifications agree on the
intersections and define a $1$-Lipschitz function on $B$.
\end{proof}

\begin{thm}\label{theorem_dirichlet_form}
The form $(\e^W,\Dom^W)$ is a symmetric, strictly quasi-regular,
local, conservative Dirichlet form on $\LO$ with intrinsic metric
given by the $L_2$-distance.
\end{thm}

\begin{proof}
By Lemma~\ref{lemma_connection_with_e_Dom}(ii), the sets $K_n$
defined by~\eqref{f_K_n} also form an $\e^W$-nest. Since $\FC_b$
consists of continuous functions and contains a countable family
separating the points of $\Li(\xi)$, the form is quasi-regular
as in~\cite[Proposition~6.5]{KR2024}. It is local by
Lemma~\ref{lemma_dom_OU} and conservative since $1\in\FC_b$ and
$\e^W(1,1)=0$. Hence it is strictly quasi-regular
by~\cite[Proposition~V.2.15]{Ma:1992}.

Since $\Xi^W$ is finite and $1\in\Dom^W$, the constant sequence
of sets $\Li(\xi)$ is a nest in the sense of~\cite[Section~2]{Ariyoshi:2005}.
For bounded $U,V\in\Dom^W$ the local chain rule and
Lemma~\ref{lemma_dom_OU} give
\[
 2\e^W(UV,U)-\e^W(U^2,V)=\int V\|\D U\|_2^2\,d\Xi^W .
\]
Consequently, as in~\cite[Lemma~7.5]{KR2024}, the intrinsic distance
between $g_0$ and $g_1$ is the supremum of $U(g_1)-U(g_0)$ over
bounded $U\in\Dom^W$ with $\|\D U\|_2\leq1$ a.e. Here we take the
$1$-Lipschitz modification of $U$ given by
Corollary~\ref{corollary_lipschitz_local}. Thus this distance does
not exceed $\|g_1-g_0\|_2$. For the reverse inequality we take
$U(g)=\psi(\langle g,f\rangle)$, where $\|f\|_2\leq1$ and
$\psi\in\Cfb(\R)$ is a contraction equal to the identity between
$\langle g_0,f\rangle$ and $\langle g_1,f\rangle$. Then
$\|\D U\|_2\leq1$ and $U(g_1)-U(g_0)=\langle g_1-g_0,f\rangle$.
Taking the supremum over $f$ proves the assertion.
\end{proof}

\begin{prp}\label{proposition_irredusibility}
The form $(\e^W,\Dom^W)$ is recurrent and irreducible.
\end{prp}

\begin{proof}
Since $1\in\Dom^W$ and $\e^W(1,1)=0$, the form is recurrent
by~\cite[Theorem~2.1.8]{MR2849840}. By~\cite[Theorem~2.1.11]{MR2849840}
it suffices to show that each $U\in\Dom^W$ of zero energy is constant
$\Xi^W$-a.e. In this case $\D U=0$ a.e. Applying
Corollary~\ref{corollary_lipschitz_local} to $U/\eps$, we obtain
an $\eps$-Lipschitz modification of $U$ for each $\eps>0$.
These modifications coincide by full support and hence are constant.
\end{proof}

\begin{lem}\label{remark_W_is_norm}
For $a>0$, $h\in L_2$ and $\mathsf J$ as in~\eqref{f_pair_assumptions},
$W(g)=\langle h,g\rangle-a\|g\|_2^2-2H(g)$ satisfies
Assumption~\ref{assumption_weighted_form} with
$\D W(g)=\pr_g h-2ag-2F_g$.
\end{lem}

\begin{proof}
Let $\varphi(\|g\|_2^2)$ be a cutoff supported in $B_R$.
Its product with $\langle h,g\rangle-a\|g\|_2^2$ belongs to
$\FC_0$, since $\langle h,g\rangle$ is bounded on $B_R$.
For the pair energy we use the projections $\Proj_n$ from the
proof of Lemma~\ref{lemma_connection_with_e_Dom}. By
Lemma~\ref{lemma_pair_energy_gradient},
\[
 H(\Proj_n g)\to H(g),\qquad \nabla^{L_2}[H(\Proj_n g)]
       =\Proj_n F_{\Proj_n g}\to F_g
\]
for every $g$, and both sequences are uniformly bounded on $B_R$.
On the ball of radius $R$ in the range of $\Proj_n$ we can
approximate $H$ in $C^1$ by smooth functions of compact support.
After composition with $\Proj_n$ and multiplication by the cutoff,
they belong to $\FC_0$. Since $\Xi(B_R)<\infty$, dominated convergence
and Lemma~\ref{lemma_D_loc} give $H\in\Dom_{loc}$ and
$\D H(g)=\pr_g F_g=F_g$.

The bound $0\leq2H(g)\leq L\|g\|_2^2$ implies
$W\leq\|h\|_2^2/(4a)$ and gives a lower bound for $W$ on each ball.
Moreover, $\|\D W(g)\|_2\leq\|h\|_2+2(a+L)\|g\|_2$. Hence
\eqref{f_estim_assumpt_for_W} follows from
Proposition~\ref{proposition_quadratic_equilibrium}.
\end{proof}

For this weight $\Xi^W=\Lambda_{a,h}^\xi=\Xi^{OU}$, and we write
$\e^{OU}$, $\Dom^{OU}$ and $L^{OU}$ for the form, domain and generator.

\subsection{The reversible diffusion and its martingales}
\label{section_process}

We next derive the equation for the motion of the particles from
the Dirichlet form. We first identify the drift and the quadratic
variation of the martingale part of $\langle X_t,f\rangle$ for
$f\in L_2$. For the colloidal OU process this will allow us to
write~\eqref{f_intro_dynamics} as an equation in $L_2$.

By Theorem~\ref{theorem_dirichlet_form} and
\cite[Theorem~V.1.5 and Corollary~V.2.27]{Ma:1992}, there exists
a strictly $\Xi^W$-tight continuous Hunt process
\[
 X=(\Omega,\F,(\F_t)_{t\geq0},(X_t)_{t\geq0},(P_g)_{g\in\Li(\xi)})
\]
in $\Li(\xi)$ which is strictly properly associated with
$(\e^W,\Dom^W)$. The process is conservative and reversible with
respect to $\Xi^W$. We denote its transition semigroup by $(P_t)$ and
the expectation under $P_g$ by $\E_g$. We say that a property holds
for $\e^W$-quasi-every ($\e^W$-q.e.) $g$ if it holds outside an
$\e^W$-exceptional set.

We will use the following estimate for the time integrals appearing
in the martingale problem. Let $R_1$ be the $1$-resolvent of the form.
For each nonnegative $G\in\LO$ and $\e^W$-q.e. $g$, we have
\[
 \E_g\int_0^T G(X_s)ds\leq e^T\E_g\int_0^\infty e^{-s}G(X_s)ds
 =e^TR_1G(g)<\infty.
\]
Here we take the quasi-continuous version of $R_1G$. Indeed, the
equality holds for $G\wedge n$ by proper association. Since
$R_1(G\wedge n)\to R_1G$ in the form norm and hence q.e. along
a subsequence, the equality follows by monotone convergence.
In particular, for each $\Xi^W$-null set the occupation time is
zero $P_g$-a.s. for $\e^W$-q.e. $g$.

\begin{prp}\label{proposition_mart_prob_for_M}
The following assertions hold under $P_g$ for $\e^W$-q.e. $g$.
\begin{enumerate}[(i)]
\item For fixed $f\in L_2$,
\[
 M_f(t)=\langle X_t,f\rangle-\frac12\int_0^t
 \langle\xi-\pr_{X_s}\xi+\D W(X_s),f\rangle ds
\]
is a continuous square-integrable $(\F_t)$-martingale with quadratic variation
\begin{equation}\label{f_quadratic_variation_of_M_f}
 [M_f]_t=\int_0^t\|\pr_{X_s}f\|_2^2ds.
\end{equation}
The exceptional set may depend on $f$. For any countable family
of functions $f$ one can take a common exceptional set.
\item The process
\[
 M_{sq}(t)=\|X_t\|_2^2-\int_0^t
      \bigl(\sharp X_s+\langle\D W(X_s),X_s\rangle\bigr)ds
\]
is a continuous local $(\F_t)$-martingale. Its quadratic variation
is given by $[M_{sq}]_t=4\int_0^t\|X_s\|_2^2ds$. Stopping $M_{sq}$
at the first exit time from $B_n$ gives a square-integrable martingale
for every $n\geq1$.
\end{enumerate}
\end{prp}

\begin{proof}
For $U\in\FC_0$ the right-hand side of~\eqref{f_L_OU} is bounded by
$C(1+\sharp g+\|\D W(g)\|_2)$ and hence belongs to $\LO$ by
Lemma~\ref{lemma_sharp_square_integrable} and~\eqref{f_estim_assumpt_for_W}.
Since $\FC_b$ is dense in $\Dom^W$ in the form norm, it follows
from~\eqref{f_int_by_parts_for_Xi_OU} that $U$ belongs to the domain
of $L^W$. By~\cite[Theorem~3.4(i) and Remark~3.2]{MR1335494}, for
$\e^W$-q.e. $g$ the process
\[
 U(X_t)-U(X_0)-\int_0^t L^WU(X_s)ds
\]
is a continuous martingale under $P_g$ with quadratic variation
$\int_0^t\|\D U(X_s)\|_2^2ds$.

We apply this assertion to $\zeta_n(g)\langle g,f\rangle$ and
$\zeta_n(g)\|g\|_2^2$. Both functions belong to $\FC_0$, since we
may smoothly truncate the linear coordinate outside its range on
the support of $\zeta_n$. We stop the corresponding martingales at
the first exit time $\tau_n$ from $B_n$. On $B_n$ the derivatives are
$\pr_g f$ and $2g$, respectively. Since $L_0\|g\|_2^2=2\sharp g$
and $\pr_g g=g$, formula~\eqref{f_L_OU} gives the two drifts in
the statement. By continuity and conservativeness the exit times
tend to infinity. Thus $M_f$ and $M_{sq}$ are continuous local
martingales with the stated quadratic variations. Since
$[M_{sq}]_{t\wedge\tau_n}\leq4n^2t$ and $[M_f]_t\leq t\|f\|_2^2$,
the stopped process $M_{sq}(\cdot\wedge\tau_n)$ and $M_f$ are
square-integrable martingales. The assertion on the exceptional
set follows by taking a countable union.
\end{proof}

\begin{lem}\label{remark_norm_belongs_to_Dom}
If
\begin{equation}\label{f_norm_generator_integrability}
 \int\bigl(\|g\|_2^4+(\sharp g)^2+\|g\|_2^2\|\D W(g)\|_2^2\bigr)
 \,\Xi^W(dg)<\infty,
\end{equation}
then $U(g)=\|g\|_2^2$ belongs to the domain of $L^W$,
$\D U(g)=2g$ and $L^WU(g)=\sharp g+\langle\D W(g),g\rangle$ a.e.
\end{lem}

\begin{proof}
For $F_n(r)=r\chi(r/n)$, we have $F_n(U)\in\FC_0$ and
\[
 L^WF_n(U)=F_n'(U)\bigl(\sharp g+\langle\D W(g),g\rangle\bigr)
             +2UF_n''(U).
\]
The functions $F_n'(r)$ and $rF_n''(r)$ are uniformly bounded and
converge to $1$ and $0$, respectively. Hence, by
\eqref{f_norm_generator_integrability} and dominated convergence,
$F_n(U)\to U$ and $L^WF_n(U)\to\sharp g+\langle\D W(g),g\rangle$
in $\LO$. Moreover, $\D F_n(U)=2F_n'(U)g\to2g$ in $L_2(\Xi^W;L_2)$.
The assertion follows from the closedness of $L^W$ and $\D$.
\end{proof}

For the weight of Lemma~\ref{remark_W_is_norm} we call $X$ the
\emph{colloidal Ornstein--Uhlenbeck process} with pair interaction
$\mathsf J$. We set
\begin{equation}\label{f_ou_compensated_process}
 M_t=X_t-\frac12\int_0^t
       \bigl(\xi-\pr_{X_s}(\xi-h)-2aX_s-2F_{X_s}\bigr)ds.
\end{equation}
The integrand is measurable by Subsection~\ref{subsection_cluster_averaging}
and Lemma~\ref{lemma_pair_energy_gradient}. Since $\|F_g\|_2\leq L\|g\|_2$ and $X$ is continuous in $L_2$,
the Bochner integral in~\eqref{f_ou_compensated_process} is well
defined. We have $\langle M_t,f\rangle=M_f(t)$.

\begin{prp}\label{proposition_ou_hilbert_martingale}
There exists an $\e^{OU}$-exceptional set $N$ such that for each
$g\in\Li(\xi)\setminus N$ the following assertions hold.
\begin{enumerate}[(i)]
\item For $T<\infty$,
$\E_g\sup_{t\leq T}\|X_t\|_2^2+\E_g\int_0^T\sharp X_s\,ds<\infty$.
\item Under $P_g$, $M$ is a continuous square-integrable $L_2$-valued
martingale with operator quadratic variation
$\langle\!\langle M\rangle\!\rangle_t=\int_0^t\pr_{X_s}ds$.
Thus~\eqref{f_quadratic_variation_of_M_f} holds for
$M_f=\langle M,f\rangle$ for every $f\in L_2$.
\item The process
\begin{equation}\label{f_ou_norm_square_martingale}
 \|X_t\|_2^2-\int_0^t
 \bigl(\sharp X_s+\langle h,X_s\rangle-2a\|X_s\|_2^2
             -2\langle F_{X_s},X_s\rangle\bigr)ds
\end{equation}
is a square-integrable martingale under $P_g$.
\end{enumerate}
\end{prp}

\begin{proof}
The resolvent bound and Lemma~\ref{lemma_sharp_square_integrable} give
\begin{equation}\label{f_ou_expected_trace}
 \E_g\int_0^T\sharp X_s\,ds\leq e^TR_1(\sharp)(g)<\infty.
\end{equation}
Let $(e_k)$ be an orthonormal basis of $L_2$. We choose the exceptional
set in Proposition~\ref{proposition_mart_prob_for_M}(i) common to all
finite rational linear combinations of the $e_k$. Then by Parseval's
identity,~\eqref{f_quadratic_variation_of_M_f} and~\eqref{f_HS_pr_is_sharp},
\[
 \E_g\|M_t\|_2^2=\|g\|_2^2+
 \E_g\int_0^t\sum_k\|\pr_{X_s}e_k\|_2^2ds
 =\|g\|_2^2+\E_g\int_0^t\sharp X_s\,ds.
\]
Thus $M_t$ is square integrable. Taking scalar products with $e_k$,
$k\geq1$, we get $\E_g[M_t\mid\F_s]=M_s$ for $s\leq t$.
By polarization, the joint quadratic variation of $\langle M,f\rangle$
and $\langle M,h_0\rangle$ equals
$\int_0^t\langle\pr_{X_s} f,h_0\rangle ds$ first for $f,h_0$ in the
rational span and then for all $f,h_0\in L_2$ by approximation.
This proves (ii).

Next, by~\eqref{f_ou_compensated_process} and Gronwall's inequality,
we have
\[
 \sup_{t\leq T}\|X_t\|_2
 \leq e^{(a+L)T}\left(\sup_{t\leq T}\|M_t\|_2+
       \tfrac T2(\|\xi\|_2+\|\xi-h\|_2)\right).
\]
Hence (i) follows from Doob's inequality and~\eqref{f_ou_expected_trace}.

It remains to prove (iii). By Proposition~\ref{proposition_quadratic_equilibrium}
and the linear bound on $\|\D W\|_2$, we can apply
Lemma~\ref{remark_norm_belongs_to_Dom} to $U(g)=\|g\|_2^2$. We get
\begin{equation}\label{f_ou_norm_square_generator}
 \D U(g)=2g,\qquad
 L^{OU}U(g)=\sharp g+\langle h,g\rangle-2a\|g\|_2^2-2\langle F_g,g\rangle.
\end{equation}
Consequently, the process in~\eqref{f_ou_norm_square_martingale}
coincides with $M_{sq}$. By Proposition~\ref{proposition_mart_prob_for_M}(ii)
and (i) we have
$\E_g\bigl([M_{sq}]_t\bigr)=4\E_g\int_0^t\|X_s\|_2^2ds<\infty$.
This proves (iii).
\end{proof}

\begin{cor}
For $\e^{OU}$-q.e. $g$, on a possibly enlarged space, there is a
cylindrical Wiener process $B$ in $L_2$ such that
\begin{equation}\label{f_ou_hilbert_sde}
 X_t=g+\frac12\int_0^t
       \bigl(\xi-\pr_{X_s}(\xi-h)-2aX_s-2F_{X_s}\bigr)ds
       +\int_0^t\pr_{X_s}\,dB_s.
\end{equation}
In particular, $X$ solves~\eqref{f_intro_dynamics} weakly.
\end{cor}

\begin{proof}
By~\eqref{f_HS_pr_is_sharp} and~\eqref{f_ou_expected_trace},
$\E_g\int_0^T\|\pr_{X_s}\|_{\mathrm{HS}}^2ds<\infty$.
We set the integrand in the stochastic integral equal to zero
on $\{\sharp X_s=\infty\}$, a $ds\otimes P_g$-null set.
Since $\pr_{X_s}^2=\pr_{X_s}=\pr_{X_s}^*$, the assertion follows
from the martingale representation theorem~\cite[Theorem~2.7]{Gawarecki:2011}
applied to $M-g$.
\end{proof}

For general $W$ satisfying Assumption~\ref{assumption_weighted_form}
we write $P_{\Xi^W}=\int P_g\,\Xi^W(dg)$.

\begin{thm}
The process $X$ is stationary and ergodic under $P_{\Xi^W}$.
In particular, each integrable random variable measurable with
respect to the completion of $\sigma(X_t,t\geq0)$ and invariant
a.s. under each time shift is a.s. constant. Moreover, for every
$\Phi\in L_1(\Xi^W)$,
\[
 \lim_{t\to\infty}\frac1t\int_0^t\Phi(X_s)ds=\int\Phi\,d\Xi^W
\]
$P_{\Xi^W}$-a.s. and $P_g$-a.s. for $\e^W$-q.e. $g$.
\end{thm}

\begin{proof}
The assertion follows from Proposition~\ref{proposition_irredusibility}
and~\cite[Theorems~4.7.2 and~4.7.3]{Fukushima:2011}.
\end{proof}

To state the short-time asymptotics of the transition probabilities,
for measurable $A,B\subseteq\Li(\xi)$ we set
\[
 \dm(A,B)=\essinf_{g\in A,\,f\in B}\|g-f\|_2,\qquad
 \|g-A\|_2=\essinf_{f\in A}\|g-f\|_2
\]
where the essential infima are taken with respect to
$\Xi^W\otimes\Xi^W$ and $\Xi^W$, respectively.

\begin{thm}\label{theorem_varadhan_formula}
The following assertions hold.
\begin{enumerate}[(i)]
\item If $A,B$ are measurable of positive $\Xi^W$-measure and at
least one is open, then
\[
 \lim_{t\downarrow0}t\ln P_{\Xi^W}\{X_0\in A,X_t\in B\}
 =-\tfrac12\dm(A,B)^2.
\]
\item Let $A$ be nonempty and open and let $\Theta$ be a
probability measure equivalent to $\Xi^W$. Set
$u_t=-t\ln P_{\cdot}\{X_t\in A\}$ and
$u=\frac12\|\cdot-A\|_2^2$. As $t\downarrow0$,
$u_t\I_{\{u_t<\infty\}}\to u\I_{\{u<\infty\}}$ in $\Theta$-probability
and $F(u_t)\to F(u)$ in $L_2(\Theta)$ for every bounded $F$ on
$[0,\infty]$ continuous on $[0,\infty)$.
\end{enumerate}
\end{thm}

\begin{proof}
Let $A$ be nonempty and open and let $M>0$. By the cutoff argument
in the proof of~\cite[Theorem~7.7]{KR2024}, the function
$d_M=\|\cdot-A\|_2\wedge M$ belongs to $\Dom_{loc}$ and
$\|\D d_M\|_2\leq1$ a.e. Hence $d_M\in\Dom^W$ by Lemma~\ref{lemma_dom_OU}.

Conversely, let $U\in\Dom^W$ satisfy $\|\D U\|_2\leq1$, $U\leq M$
and $U=0$ on $A$ a.e. Its $1$-Lipschitz modification given by
Corollary~\ref{corollary_lipschitz_local} vanishes everywhere on
$A$ since $\Xi^W$ has full support. Thus $U\leq d_M$ a.e.
By~\cite[Proposition~3.11]{Ariyoshi:2005}, this shows that the
intrinsic distance from $A$ is $\|\cdot-A\|_2$. Taking the
essential infimum on $B$ gives $\dm(A,B)$. The same equality
holds if $B$ is open, by symmetry. Both assertions now follow
from~\cite[Theorems~2.7 and~5.2]{Ariyoshi:2005}.
\end{proof}

\subsection{The empirical mass and the number of clusters}
\label{subsection_empirical_mass}

Let us now describe the evolution of the mass distribution. A cluster
of mass $m$ at $x$ contributes $m\alpha(x)$ to the integral of a
test function $\alpha$ with respect to this distribution. Since
its diffusion rate is $1/m$, the corresponding second-order term
is $\alpha''(x)/2$, independently of $m$. Thus in the equation
for the empirical mass we also need the measure which assigns
unit mass to each occupied point.

We consider the empirical mass process $\mu_t=\iota X_t=(X_t)_\#\leb$,
$t\geq0$, with values in $\Pp_2(\theta)=\iota(\Li(\xi))$, where
$\theta=\iota\xi$. For $\rho\in\Pp_2(\theta)$ we set
$g_\rho=\iota^{-1}\rho$, $Q_\rho=P_{g_\rho}$ and
$\langle\rho,\alpha\rangle=\int\alpha\,d\rho$. We denote by
$\Theta^W=\iota_\#\Xi^W$ and $(\widehat\e^W,\widehat\Dom^W)$ the
images of $\Xi^W$ and $(\e^W,\Dom^W)$ under the isometry $\iota$.
For a finitely supported measure $\rho$ we set
$\rho^*=\sum_{x\in\supp\rho}\delta_x$. Otherwise we set $\rho^*=0$,
since the occupation time of such states is zero for quasi-every
initial point.

By~\eqref{f_D_is_tangential} we may choose a Borel version of
$\D W(g)$ in $L_2(g)$ for every $g$, projecting if necessary.
By~\cite[Lemmas~1.27 and~1.14]{Kallenberg:2021} and
$(g_\rho)_\#\leb=\rho$, there is a unique class $b_\rho\in L_2(\rho)$
with
\begin{equation}\label{f_D_mu}
 b_\rho\circ g_\rho=\D W(g_\rho)\quad\text{in }L_2,\qquad
 \|b_\rho\|_{L_2(\rho)}=\|\D W(g_\rho)\|_2.
\end{equation}

\begin{lem}\label{lemma_measurable_empirical_drift}
The classes $b_\rho$ have a jointly Borel representative on
$\Pp_2(\theta)\times\R$. At each atom $x$ of $\rho$,
\[
 b_\rho(x)=\frac{1}{\rho(\{x\})}
      \int_{F_\rho(x-)}^{F_\rho(x)}\D W(g_\rho)(s)ds,\qquad
 F_\rho(x)=\rho((-\infty,x]).
\]
\end{lem}

\begin{proof}
For each Borel set $A\subseteq\R$ we set
$\nu_\rho(A)=\langle\I_A(g_\rho),\D W(g_\rho)\rangle$.
Then $\rho\mapsto\nu_\rho(A)$ is measurable and
$\nu_\rho(A)=\int_A b_\rho\,d\rho$ by~\eqref{f_D_mu}.
Let $I_n(x)$ be the half-open dyadic interval of length $2^{-n}$
containing $x$. The functions
$b_{\rho,n}(x)=\nu_\rho(I_n(x))/\rho(I_n(x))$, with $0/0=0$,
are jointly Borel measurable. For fixed $\rho$ they are the
conditional expectations of $b_\rho$ with respect to the dyadic
$\sigma$-algebras. Hence, by the martingale convergence theorem,
$b_{\rho,n}\to b_\rho$ in $L_2(\rho)$ and $\rho$-a.e. Their limit,
set equal to zero where it does not exist or is infinite, gives the
desired version. At an atom $x$ the limit is
$\nu_\rho(\{x\})/\rho(\{x\})$, which gives the formula since
$\{g_\rho=x\}$ coincides with $(F_\rho(x-),F_\rho(x))$ up to endpoints.
\end{proof}

For the interacting weight we use the pointwise version
$\D W(g)=\pr_g h-2ag-2F_g$ from Lemma~\ref{remark_W_is_norm}.
At an atom $x$ this gives
\[
 \frac{b_\rho(x)}2
 =\frac{1}{2\rho(\{x\})}\int_{F_\rho(x-)}^{F_\rho(x)}h(s)\,ds
   -ax-(\mathsf J'*\rho)(x).
\]
In particular, the contribution of the pair interaction to the drift
of $\langle\mu_t,\alpha\rangle$ is
$-\langle\mu_t,\alpha'(\mathsf J'*\mu_t)\rangle$.
To compute the second-order term, we denote the mass of the
cluster containing $s$ by $m_g(s)=\leb\{r:g(r)=g(s)\}$.

\begin{prp}\label{proposition_dom_for_mu}
Let $\alpha_i\in\Cfb(\R)$, $i\in[m]$, $u\in\Cf(\R^m)$ and
$A(g)=(\langle\iota g,\alpha_i\rangle)_{i=1}^m$. Then $U=u(A)$
belongs to the domain of $L^W$ and, for $\Xi^W$-a.e. $g\in\St$,
\begin{align*}
 \D U(g)&=\sum_i\partial_i u(A)\alpha_i'(g),\\
 2L^WU(g)&=\sum_{i,j}\partial_i\partial_j u(A)
                    \langle\alpha_i'(g),\alpha_j'(g)\rangle\\
 &\quad+\sum_j\partial_j u(A)\left(
 \int_0^1\frac{\alpha_j''(g(s))}{m_g(s)}ds
 +\langle\alpha_j'(g),\D W(g)\rangle\right).
\end{align*}
\end{prp}

\begin{proof}
We first consider $U(g)=\int_0^1\alpha(g(s))ds$ for $\alpha\in\Cfb(\R)$,
defined on the whole space $L_2$. Let $g_n=\Proj_n g$ be the dyadic
averages of $g$ as in the proof of Lemma~\ref{lemma_connection_with_e_Dom}.
Then $U_n(g)=U(g_n)$ belongs to $\FC_b$. Since $g_n\to g$ in $L_2$
and a.e., $U_n(g)\to U(g)$ and
$\D U_n(g)=\pr_g\alpha'(g_n)\to\alpha'(g)$ in $L_2$.
Both $U_n$ and $\|\D U_n\|_2$ are uniformly bounded.

For $v\in L_2$ we have
\[
 D^2U_n(g)[v,v]=\int_0^1\alpha''(g_n(s))|(\Proj_n v)(s)|^2\,ds .
\]
If $g\in\St$, the normalized indicators $v_j$ of its clusters
form an orthonormal basis of $L_2(g)$. Taking the trace in this
basis and using~\eqref{f_L_OU}, we get $L^WU_n=\Sigma_1^n+\Sigma_2^n$,
where
\begin{align*}
 2\Sigma_1^n(g)&=\sum_{j=1}^{\sharp g}\int_0^1
                  \alpha''(g_n(s))|\Proj_n v_j(s)|^2ds,\\
 2\Sigma_2^n(g)&=\langle\alpha'(g_n),\xi-\pr_g\xi+\D W(g)\rangle.
\end{align*}
Since $|\Proj_n v_j|^2\to|v_j|^2$ in $L_1$, $\sum_j|v_j|^2=1/m_g$
and $\alpha''$ is bounded, we have
$2\Sigma_1^n(g)\to\int_0^1\alpha''(g(s))/m_g(s)\,ds$.
The fragmentation drift disappears in the limit, since
$\alpha'(g)\in L_2(g)$ is orthogonal to $\xi-\pr_g\xi$. Thus
$2\Sigma_2^n(g)\to\langle\alpha'(g),\D W(g)\rangle$.
Moreover,
\begin{equation}\label{f_bound_of_Sigma}
 2|\Sigma_1^n|\leq\|\alpha''\|_\infty\sharp g,\qquad
 2|\Sigma_2^n|\leq\|\alpha'\|_\infty(\|\xi\|_2+\|\D W(g)\|_2).
\end{equation}
The right-hand sides belong to $\LO$ by
Lemma~\ref{lemma_sharp_square_integrable} and~\eqref{f_estim_assumpt_for_W}.
Thus $U_n$ and $L^WU_n$ converge in $\LO$ by dominated convergence,
which proves the assertion for $U$ by closedness.

In the general case we apply the chain rule to $u(A_n)$, where
$A_{i,n}(g)=\int_0^1\alpha_i(g_n(s))ds$. We have
\[
 2L^Wu(A_n)=2\sum_i\partial_i u(A_n)L^WA_{i,n}
   +\sum_{i,j}\partial_i\partial_j u(A_n)
                    \langle\D A_{i,n},\D A_{j,n}\rangle.
\]
The derivatives of $u$ are bounded on
$\prod_i[-\|\alpha_i\|_\infty,\|\alpha_i\|_\infty]$, which contains
the ranges of all $A_n$. Hence the preceding bounds allow us to
pass to the limit in $\LO$ in both sums, giving the desired formula.
\end{proof}

\begin{thm}
The process $(\mu_t)_{t\geq0}$ is a strictly $\Theta^W$-tight continuous Hunt
process on $\Pp_2(\theta)$ strictly properly associated with
$(\widehat\e^W,\widehat\Dom^W)$. For every $\alpha\in\Cfb(\R)$ and
$\widehat\e^W$-q.e. $\rho$, under $Q_\rho$,
\[
 M^\mu_\alpha(t)=\langle\mu_t,\alpha\rangle-\tfrac12\int_0^t
 \bigl(\langle\mu_s^*,\alpha''\rangle+
       \langle\mu_s,b_{\mu_s}\alpha'\rangle\bigr)ds
\]
is a continuous square-integrable $(\F_t)$-martingale with
\begin{equation}\label{f_quadratic_variation_empirical}
 [M^\mu_\alpha]_t=\int_0^t\langle\mu_s,(\alpha')^2\rangle ds.
\end{equation}
The exceptional set may depend on $\alpha$.
\end{thm}

\begin{proof}
The first assertion follows from the corresponding properties of
$X$ and the isometry $\iota$. For $g\in\St$, we have
\[
 \int_0^1\frac{\alpha''(g(s))}{m_g(s)}\,ds
 =\sum_{x\in\supp(\iota g)}\alpha''(x)
 =\langle(\iota g)^*,\alpha''\rangle.
\]
Applying Proposition~\ref{proposition_dom_for_mu} to
$U(g)=\langle\iota g,\alpha\rangle$ and using~\eqref{f_D_mu}, we
obtain the drift in the statement. Since
$\|\D U(g)\|_2^2=\langle\iota g,(\alpha')^2\rangle$, the martingale
property and~\eqref{f_quadratic_variation_empirical} follow from
\cite[Theorem~3.4(i) and Remark~3.2]{MR1335494}. The quadratic
variation is bounded by $t\|\alpha'\|_\infty^2$.
\end{proof}

Note that the second-order term involves the counting measure
$\mu_t^*$ on the atoms, whereas the quadratic variation involves
$\mu_t$. Thus, formally, $(\mu_t)_{t\geq0}$ satisfies the equation
\[
 d\mu_t=\tfrac12\Delta\mu_t^*\,dt
 -\tfrac12\divv(b_{\mu_t}\mu_t)\,dt+\divv(\sqrt{\mu_t}\,d\widehat B_t),
\]
where the noise term is understood through the quadratic variation
in~\eqref{f_quadratic_variation_empirical}.

\begin{rem}
The results of Subsection~\ref{section_process} can also be stated
for $(\mu_t)_{t\geq0}$. For instance, let $A,B\subseteq\Pp_2(\theta)$ be measurable
sets of positive $\Theta^W$-measure. If at least one of them is open,
Theorem~\ref{theorem_varadhan_formula}(i) gives
\[
 \lim_{t\downarrow0}t\ln Q_{\Theta^W}\{\mu_0\in A,\mu_t\in B\}
 =-\tfrac12 d_{\mathcal W}(A,B)^2,
\]
where $Q_{\Theta^W}=\int Q_\rho\,\Theta^W(d\rho)$ and
$d_{\mathcal W}(A,B)$ is the essential infimum of the quadratic
Wasserstein distance on $A\times B$ under $\Theta^W\otimes\Theta^W$.
\end{rem}

For the coalescing-fragmentating Wasserstein dynamics with drift
$\xi-\pr_{X_t}\xi$, it was shown in~\cite[Theorem~1.1]{Konarovskyi:2020:TSP}
that if $\sharp\xi=\infty$, then almost surely the number of clusters
is infinite on a dense set of times. We now prove a related assertion
for the process associated with $(\e^W,\Dom^W)$.

\begin{thm}\label{theorem_inf_number_points}
For $\e^W$-q.e. $g$ the following assertions hold.
\begin{enumerate}[(i)]
\item For every $T<\infty$, $\E_g\int_0^T\sharp X_s\,ds<\infty$.
In particular, almost surely the integral is finite for all $T$.
\item If $\xi$ is strictly increasing on $[u_1,u_2]\subset[0,1]$,
$u_1<u_2$, then $P_g$-a.s. there is a dense random $G_\delta$
subset of $[0,\infty)$ on which $\sharp X_t=\infty$.
\end{enumerate}
\end{thm}

\begin{proof}
(i) The estimate~\eqref{f_ou_expected_trace} holds for any $W$
satisfying Assumption~\ref{assumption_weighted_form}, by
Lemma~\ref{lemma_sharp_square_integrable}. Considering integer $T$
gives the second assertion.

(ii) For rational $u<v$ in $(u_1,u_2)$ we set
\[
 f=\I_{[(u+v)/2,v)}-\I_{[u,(u+v)/2)},\qquad
 Z_f=\{t\geq0:\langle X_t,f\rangle=0\}.
\]
By continuity of $X$, $Z_f$ is closed. For $t\in Z_f$ the averages
of $X_t$ over the two halves of $[u,v]$ coincide. Since $X_t$ is
nondecreasing, it is constant a.e. on $[u,v]$. Hence $\pr_{X_t}f=0$.

By Proposition~\ref{proposition_mart_prob_for_M}(i) we can take a
common exceptional set for all such $f$. Let $s<t$ be rational.
On the event $\{[s,t]\subseteq Z_f\}$ we have
\[
 [M_f]_t=[M_f]_s,\qquad
 M_f(t)-M_f(s)=-\tfrac12(t-s)\langle\xi,f\rangle<0,
\]
since $\D W(X_r)\in L_2(X_r)$ and $\xi$ is strictly increasing on
$[u,v]$. This event has probability zero, as a continuous martingale
is a.s. constant on each interval on which its quadratic variation
is constant. Thus a.s. all $Z_f$ are nowhere dense. If $\sharp X_t$
is finite, then $X_t$ is constant on some interval $[u,v]$ as above,
so $t\in\bigcup_f Z_f$. By Baire's theorem the complement is a dense
$G_\delta$ set, which proves (ii).
\end{proof}

\begin{rem}
If $\xi$ is strictly increasing on an interval of positive length,
the conclusion of (ii) holds for any continuous $\Li$-valued
process for which, for every $f\in L_2$,
\[
 \langle X_t,f\rangle-\tfrac12\int_0^t
       \langle\xi+\pr_{X_s}V(X_s),f\rangle ds
\]
is a continuous square-integrable martingale with quadratic variation
\eqref{f_quadratic_variation_of_M_f}, where $V:\Li\to L_2$ is measurable.
\end{rem}

We conclude this subsection with a bound on the first moment of
$\|X_t\|_2$ for the colloidal OU process. For $a>0$ we set
\begin{equation}\label{f_ou_rho_v}
 \rho_a(t)=\frac{1-e^{-at}}a,\qquad v_a(t)=\frac{1-e^{-2at}}{2a}.
\end{equation}

\begin{lem}\label{lemma_estimate_of_moment}
Let $a>0$, $p>2$ and $h\in L_p$. Outside an $\e^{OU}$-exceptional set,
for $g\in\Li(\xi)\cap L_p$ and all $t\geq0$,
\begin{equation}\label{f_estimate_of_EX}
 \E_g\|X_t\|_2\leq C_p\bigl[
 e^{-at}\|g\|_p+\rho_a(t)(\|\xi\|_p+\|h\|_p)+\sqrt{v_a(t)}\bigr],
\end{equation}
where $C_p$ depends only on $p$.
\end{lem}

\begin{proof}
Since $\xi$ is bounded, the assumptions of
Proposition~\ref{proposition_mart_property} in the appendix are
satisfied by Proposition~\ref{proposition_ou_hilbert_martingale}(ii).
Hence the estimate follows from~\eqref{f_ou_precise_moment_bound}.
\end{proof}

Note that $\bigcup_n K_n\subseteq\bigcup_{p>2}L_p$ by~\eqref{f_K_n}.
Thus quasi-every initial configuration belongs to $L_p$ for some $p>2$.

\subsection{The mean position}
\label{subsection_ou_mean_position}

The drift due to fragmentation has zero mean on each cluster.
Moreover, the forces with which two clusters act on each other
cancel after integration over the particle labels. Consequently,
the equation for the mean position can be solved independently
of the motion of the particles relative to one another.

Let $a>0$, $h\in L_2$ and let $X$ be the colloidal OU process.
We denote the mean position by $m_t=\langle X_t,1\rangle$ and
set $\bar h=\langle h,1\rangle$ and $F(g)=\langle g,1\rangle-\bar h/(2a)$.

\begin{prp}\label{proposition_ou_mean_position}
The following assertions hold.
\begin{enumerate}[(i)]
\item For $\e^{OU}$-q.e. $g$, under $P_g$,
\begin{equation}\label{f_ou_mean_equation}
 dm_t=d\beta_t+(\bar h/2-am_t)dt,\qquad m_0=\langle g,1\rangle,
\end{equation}
where $\beta$ is a standard Brownian motion.
\item Under $\Xi^{OU}$, $\langle g,1\rangle$ has law
$\mathcal N(\bar h/(2a),1/(2a))$.
\item The centred mean $F$ belongs to the domain of $L^{OU}$
and $L^{OU}F=-aF$.
\end{enumerate}
\end{prp}

\begin{proof}
Taking the scalar product with $1$ in~\eqref{f_ou_compensated_process},
we use $\pr_g1=1$ and
$\langle F_g,1\rangle=\iint\mathsf J'(x-y)\rho_g(dx)\rho_g(dy)=0$,
since $\mathsf J'$ is odd. By
Proposition~\ref{proposition_ou_hilbert_martingale}(ii),
$\beta_t=\langle M_t-g,1\rangle$ is a continuous martingale with
quadratic variation $t$, and hence a standard Brownian motion.
This proves~\eqref{f_ou_mean_equation}. Solving this equation, we get
\[
 F(X_t)=e^{-at}F(g)+\int_0^t e^{-a(t-s)}d\beta_s.
\]
The stochastic integral has law $\mathcal N(0,v_a(t))$ under
$P_g$ for each such $g$. By stationarity under $P_{\Xi^{OU}}$,
letting $t\to\infty$ yields (ii). Taking expectations under $P_g$,
we obtain $P_tF=e^{-at}F$ in $L_2(\Xi^{OU})$, which implies (iii).
\end{proof}

\section{Variance estimates and approximation of the profile}
\label{section_variance_estimates}

The main step in the proof of Theorem~\ref{theorem_intro_sharp_poincare}
is to estimate the variance for finite-step profiles with a constant
depending only on $a$. We obtain this estimate for $h=0$ using the projection
constructed in Section~\ref{section_projection_geometry}. We then
show how to pass to an arbitrary bounded nondecreasing $\xi$ and
to a constant external field. Throughout the section $a>0$ and
$\mathsf J$ satisfies~\eqref{f_pair_assumptions}.

\Needspace{7\baselineskip}
\subsection{A variance estimate in the tangent directions}
\label{subsubsection_tangent_variance}

Let us explain why the lower bound $2aQ(y)$ in
\eqref{f_projection_curvature} suffices to estimate the variance
of $U\circ\Proj$. This bound vanishes in the directions normal to
the face containing $\Proj y$. However, if we move $y$ in any of
these directions without leaving the projection cell, then $\Proj y$
does not change. Thus the gradient of $U\circ\Proj$ belongs to the
range of $Q(y)$ for almost every $y$.

We use the notation of Section~\ref{section_projection_geometry}
and make all calculations in $\R^d$ in orthonormal coordinates for
$\langle\cdot,\cdot\rangle_p$, with $dy=d\mathrm{vol}_p(y)$.
By $C_b^1(L_2)$ we denote the space of bounded continuously
Fr\'echet differentiable functions on $L_2$ with bounded derivative.

\begin{lem}\label{lem_projected_gradient}
Let $\xi$ be a finite-step profile and $U\in C_b^1(L_2)$. Then
$f=U\circ\Proj$ is bounded and Lipschitz continuous. If $\nabla_p U$
denotes the gradient of $U|_{L_2(\xi)}$, then the weak gradient of
$f$ satisfies, for almost all $y\in\R^d$,
\begin{equation}\label{f_projection_gradient}
 \nabla f(y)=Q(y)\nabla_p U(\Proj y),\quad Q(y)\nabla f(y)=\nabla f(y),\quad
 \|\nabla f(y)\|_{2,p}=\|\D U(\Proj y)\|_2.
\end{equation}
\end{lem}
\begin{proof}
The first assertion follows from the boundedness of $\nabla^{L_2}U$
and the Lipschitz continuity of $\Proj$. On each open cell we have
$D\Proj(y)=Q(y)=Q(y)^*=Q(y)^2$ by Lemma~\ref{lemma_projection_cells}.
Hence the chain rule gives the first two equalities
in~\eqref{f_projection_gradient}. Since $L_2(\Proj y)\subset L_2(\xi)$,
we have
\[
 Q(y)\nabla_p U(\Proj y)
 =\pr_{\Proj y}\pr_\xi\nabla^{L_2}U(\Proj y)
 =\D U(\Proj y)
\]
under the identification of $\R^d$ with $L_2(\xi)$.
\end{proof}

We will use the Brascamp--Lieb inequality for bounded Lipschitz
continuous functions.

\begin{lem}\label{lem_brascamp_lipschitz}
Let $\Psi$ be smooth on $\R^d$ with $D^2\Psi\geq\lambda I$ for
some $\lambda>0$, and let $\nu_\Psi$ be the probability measure with
density proportional to $e^{-\Psi}$. For every bounded Lipschitz
continuous function $f$,
\begin{equation}\label{f_projection_classical_brascamp}
 \operatorname{Var}_{\nu_\Psi}(f)\leq
 \int\langle\nabla f,(D^2\Psi)^{-1}\nabla f\rangle_p\,d\nu_\Psi .
\end{equation}
\end{lem}
\begin{proof}
Let $\chi\in\Cfo(\R^d)$ be equal to one near zero and $\rho_\eps$
be a smooth compactly supported mollifier. We apply the classical
inequality~\cite{BrascampLieb1976,CarlenCorderoErausquinLieb:2013,KolesnikovMilman:2016}
to $\chi(y/R)(f*\rho_\eps)(y)$. These functions and their gradients
are uniformly bounded for $R\geq1$. Letting first $R\to\infty$ and
then $\eps\downarrow0$, we obtain~\eqref{f_projection_classical_brascamp}
by the almost everywhere convergence of the gradients and the dominated
convergence theorem, since $(D^2\Psi)^{-1}\leq\lambda^{-1}I$.
\end{proof}

The lower bound in Proposition~\ref{prop_projection_curvature}
vanishes in the directions normal to the face containing $\Proj y$.
To apply Lemma~\ref{lem_brascamp_lipschitz}, we add $\tau\|y\|_{2,p}^2$
to the potential and smooth the resulting function.

\begin{lem}\label{lem_regularized_tangent_brascamp}
Let $V:\R^d\to[0,\infty)$ be convex with $\int e^{-V}dy<\infty$.
Suppose that $D^2V\geq2aQ\,dy$ in the sense of distributions, where
$Q$ is a measurable field of orthogonal projections locally constant
outside a finite union of lower-dimensional polyhedral sets. For
$\tau>0$ set $V_\tau=V+\tau\|\cdot\|_{2,p}^2$ and let $\nu_\tau$
be the probability measure with density proportional to $e^{-V_\tau}$.
Then every bounded Lipschitz continuous function $f$ satisfies
\begin{equation}\label{f_projection_regularized_inverse_limit}
 \operatorname{Var}_{\nu_\tau}(f)\leq
 \int\langle\nabla f,(2aQ+2\tau I)^{-1}\nabla f\rangle_p\,d\nu_\tau .
\end{equation}
If $Q\nabla f=\nabla f$ almost everywhere, then
\begin{equation}\label{f_projection_tau_poincare}
 \operatorname{Var}_{\nu_\tau}(f)\leq
 \frac1{2(a+\tau)}\int\|\nabla f\|_{2,p}^2\,d\nu_\tau .
\end{equation}
\end{lem}
\begin{proof}
We fix $\tau>0$ and set $\Psi=V_\tau*\rho_\eps$, where $\rho_\eps$
is a symmetric mollifier as above. By Jensen's inequality and the
assumption on $D^2V$, respectively, we have
\begin{align}
 \Psi&\geq V_\tau,\qquad e^{-\Psi}\leq e^{-V_\tau},
     \label{f_projection_regularized_domination}\\
 D^2\Psi&\geq A_\eps:=2a(Q*\rho_\eps)+2\tau I\geq2\tau I .
     \label{f_projection_smooth_curvature}
\end{align}
Since $(D^2\Psi)^{-1}\leq A_\eps^{-1}$, Lemma~\ref{lem_brascamp_lipschitz}
yields
\begin{equation}\label{f_projection_regularized_brascamp}
 \operatorname{Var}_{\nu_\Psi}(f)\leq
 \int\langle\nabla f,A_\eps^{-1}\nabla f\rangle_p\,d\nu_\Psi .
\end{equation}
As $\eps\downarrow0$, $\Psi\to V_\tau$ pointwise. Moreover, for almost
every $y$, $Q$ is constant in a neighbourhood of $y$, so that
$(Q*\rho_\eps)(y)=Q(y)$ for all sufficiently small $\eps$.
Using~\eqref{f_projection_regularized_domination} and
$A_\eps^{-1}\leq(2\tau)^{-1}I$, we can pass to the limit
in~\eqref{f_projection_regularized_brascamp}, including the normalizing
constants, by dominated convergence. This proves
\eqref{f_projection_regularized_inverse_limit}. The second assertion
follows from the identity
\[
 (2aQ+2\tau I)^{-1}=\frac{Q}{2(a+\tau)}+\frac{I-Q}{2\tau}.
\]
\end{proof}

\begin{rem}
We use the equality $Q\nabla f=\nabla f$ only after passing to the
limit as $\eps\downarrow0$. In general $Q*\rho_\eps$ need neither
be a projection nor leave $\nabla f$ invariant.
\end{rem}

\begin{cor}\label{cor_tangent_poincare}
Under the assumptions of Lemma~\ref{lem_regularized_tangent_brascamp},
let $\nu$ be the probability measure with density proportional to
$e^{-V}$. For every bounded Lipschitz continuous function $f$ with
$Q\nabla f=\nabla f$ almost everywhere,
\begin{equation}\label{f_tangent_variance_bound}
 \operatorname{Var}_\nu(f)\leq\frac1{2a}\int\|\nabla f\|_{2,p}^2\,d\nu .
\end{equation}
\end{cor}
\begin{proof}
Since $e^{-V_\tau}\leq e^{-V}$ and $f$ and $\nabla f$ are bounded,
the assertion follows by letting $\tau\downarrow0$
in~\eqref{f_projection_tau_poincare}.
\end{proof}

\begin{prp}\label{prop_finite_profile_poincare}
Let $\xi$ be a finite-step profile and $h=0$. Then for every
$U\in C_b^1(L_2)$, in particular for $U\in\FC_0$,
\begin{equation}\label{f_finite_profile_poincare}
 \operatorname{Var}_{\Xi^{OU}}(U)\leq
 \frac1{2a}\int\|\D U\|_2^2\,d\Xi^{OU}.
\end{equation}
\end{prp}
\begin{proof}
Let $V$ and $\nu$ be as in Proposition~\ref{prop_projection_lift}.
By Lemma~\ref{lemma_projection_cells} and
Proposition~\ref{prop_projection_curvature}, $V$ and $Q$ satisfy
the assumptions of Corollary~\ref{cor_tangent_poincare}.
Applying the corollary to $U\circ\Proj$ and using
Lemma~\ref{lem_projected_gradient}, we get
\[
 \operatorname{Var}_{\Xi^{OU}}(U)
 =\operatorname{Var}_\nu(U\circ\Proj)
 \leq\frac1{2a}\int\|\D U(\Proj y)\|_2^2\,\nu(dy).
\]
Since $\Proj_\#\nu=\Xi^{OU}$, this gives~\eqref{f_finite_profile_poincare}.
For a constant profile $\Proj=Q=I$.
\end{proof}

\subsection{Approximation of the fragmentation profile}
\label{subsubsection_profile_approximation}

To pass to the limit in~\eqref{f_finite_profile_poincare} we have
to show that both the variance and the energy converge. Recall
that in~\eqref{f_reference_stratum_integral} the profile enters
only through its Stieltjes measure. We will therefore approximate
$\xi$ by step functions $\xi_N$ in such a way that $d\xi_N$
converges weakly to $d\xi$.

As before, we assume that $h=0$. For a bounded nondecreasing
profile $\zeta$ we write $Z_\zeta=Z_{a,0}^\zeta$ and
$\mu_\zeta=\Lambda_{a,0}^\zeta$ as in
Proposition~\ref{proposition_quadratic_equilibrium}. We compare
integrals with respect to these measures by restricting the same
function on $L_2$ to each of the state spaces $\Li(\zeta)$.

\begin{lem}\label{lemma_poincare_dyadic_stieltjes}
For $N\geq1$ let $\xi_N$ equal the average of $\xi$ on each dyadic
interval $[k2^{-N},(k+1)2^{-N})$, $k=0,\ldots,2^N-1$, and set
$\xi_N(1)=\xi_N(1-)$.
Then $\xi_N$ is nondecreasing, $d\xi_N$ is supported on the interior
dyadic grid and $d\xi_N([0,1])\leq M=\xi(1)-\xi(0)$. Moreover,
\begin{equation}\label{f_poincare_stieltjes_convergence}
 d\xi_N\Longrightarrow d\xi\quad\text{on }[0,1],\qquad
 (d\xi_N)^{\otimes k}\Longrightarrow(d\xi)^{\otimes k}
 \quad\text{for every }k\geq1 .
\end{equation}
\end{lem}
\begin{proof}
The successive averages are nondecreasing and lie between $\xi(0)$
and $\xi(1)$. Moreover, $\xi_N\to\xi$ at every continuity point of
$\xi$, at both endpoints by our convention, and in $L_1$ by dominated
convergence. Hence, for $\psi\in C^1([0,1])$,
\[
 \int\psi\,d\xi_N=[\psi\xi_N]_0^1-\int_0^1\psi'\xi_N\,du
 \longrightarrow\int\psi\,d\xi .
\]
This proves convergence for products of such functions on $[0,1]^k$.
Their linear span is dense in $C([0,1]^k)$ and the total masses are
bounded by $M^k$, which proves~\eqref{f_poincare_stieltjes_convergence}.
\end{proof}

For $U\in C_b^1(L_2)$ we set
\begin{equation}\label{f_poincare_four_integrands}
 F_0=1,\quad F_1=U,\quad F_2=U^2,\quad
 F_3(g)=\|\pr_g\nabla^{L_2}U(g)\|_2^2 .
\end{equation}
Let $C_U=\max_j\sup_{g\in\Li}|F_j(g)|$. The function $F_3$ may be
discontinuous at configurations where clusters coalesce. We next
show that integration over the positions gives a continuous function
of the cut labels.

\begin{lem}\label{lemma_poincare_partition_kernels}
Let $F$ be any of the functions in~\eqref{f_poincare_four_integrands},
$n\geq2$ and $m_i=q_i-q_{i-1}$ for $q\in Q^n$. Then the function
\begin{equation}\label{f_poincare_partition_kernel}
 K_{n,F}(q)=\Big(\prod_i m_i\Big)\int_{E^n}
 F(\chi_n(x,q))e^{-a\sum_i m_ix_i^2-2H(\chi_n(x,q))}\,dx
\end{equation}
extends continuously by zero to $[0,1]^{n-1}$ and satisfies
\begin{equation}\label{f_poincare_partition_kernel_bound}
 |K_{n,F}(q)|\leq C_U(\pi/a)^{n/2}\prod_i\sqrt{m_i}.
\end{equation}
\end{lem}
\begin{proof}
We fix $x_1<\cdots<x_n$. By Lemma~\ref{lemma_cluster_averaging}(ii),
$m_i^{-1/2}\I_{[q_{i-1},q_i)}$, $i\in[n]$, form an orthonormal basis
of $L_2(\chi_n(x,q))$. These functions depend continuously on $q$
in $L_2$. Hence $\pr_{\chi_n(x,q)}$ is continuous in the operator
norm and $F(\chi_n(x,q))$ is continuous in $q$ also for $F=F_3$.
In a neighbourhood of each point of $Q^n$ we have $m_i\geq\delta>0$
for all $i$. Since $H$ is continuous and nonnegative and the boundary
of $E^n$ has Lebesgue measure zero, dominated convergence with the
bound $C_Ue^{-a\delta\sum_i x_i^2}$ gives continuity on $Q^n$.
Moreover,
\[
 |K_{n,F}(q)|\leq C_U\prod_i\left(m_i\int_\R e^{-am_i x^2}dx\right)
 =C_U(\pi/a)^{n/2}\prod_i\sqrt{m_i}.
\]
At least one $m_i$ tends to zero as $q$ tends to any boundary point
of $Q^n$. This proves continuity of the extension.
\end{proof}

\Needspace{7\baselineskip}
\begin{prp}\label{prop_profile_energy_convergence}
Let $\xi$ be bounded and nondecreasing and $\xi_N$ be as in
Lemma~\ref{lemma_poincare_dyadic_stieltjes}. We set $Z_N=Z_{\xi_N}$,
$\mu_N=\mu_{\xi_N}$, $Z=Z_\xi$ and $\mu=\mu_\xi$.
For $U\in C_b^1(L_2)$ the following assertions hold.
\begin{enumerate}[(i)]
\item For each $F$ in~\eqref{f_poincare_four_integrands},
\begin{equation}\label{f_poincare_unnormalized_convergence}
 \int F e^{-a\|g\|_2^2-2H(g)}\,d\Xi^{\xi_N}
 \longrightarrow \int F e^{-a\|g\|_2^2-2H(g)}\,d\Xi^\xi .
\end{equation}
\item The normalizing constants and the first two moments of $U$
satisfy
\[
 Z_N\longrightarrow Z,\qquad
 \mu_N(U)\longrightarrow\mu(U),\qquad
 \mu_N(U^2)\longrightarrow\mu(U^2).
\]
For the projected derivative we have
\[
 \int\|\D U\|_2^2\,d\mu_N\longrightarrow\int\|\D U\|_2^2\,d\mu .
\]
\item For $U\in\FC_0\cup\FC_b$ we have
$\e^{OU}_{\xi_N}(U,U)\to\e^{OU}_\xi(U,U)$ for the corresponding forms.
\end{enumerate}
\end{prp}
\begin{proof}
(i) By~\eqref{f_reference_stratum_integral} the contribution of the
$n$th stratum, $n\geq2$, on the left-hand side is
\[
 \int_{[0,1]^{n-1}}K_{n,F}(q)\,(d\xi_N)^{\otimes(n-1)}(dq).
\]
By Lemmas~\ref{lemma_poincare_dyadic_stieltjes}
and~\ref{lemma_poincare_partition_kernels} it converges to the same
integral with $d\xi$ in place of $d\xi_N$. This also holds if $d\xi$
has atoms, since the extended function vanishes at coinciding cuts.
The $(n-1)!$ strict orderings of the cuts are disjoint and have
equal product measure. Thus, by~\eqref{f_poincare_partition_kernel_bound},
the absolute value of the last integral is bounded by
\[
 C_U(\pi/a)^{n/2}\frac{M^{n-1}}{(n-1)!}.
\]
The term for $n=1$ is $\int_\R F(x\mathbf1)e^{-ax^2}dx$ for every
profile. Since the bounds are summable, we obtain (i).

(ii) Taking $F=1$ gives $Z_N\to Z\geq\sqrt{\pi/a}$. For the other
three choices of $F$ we divide the two integrals in
\eqref{f_poincare_unnormalized_convergence} by $Z_N$ and $Z$,
respectively.

(iii) The inclusion $\FC_b\subset C_b^1(L_2)$ follows from the
definition. For $\FC_0$ it follows from the compact support of
$\varphi$ in~\eqref{f_form_of_U}. By the definition of the form on $\FC_b$
and Lemma~\ref{lemma_connection_with_e_Dom} for $\FC_0$, the integrals
in the last display of (ii) are twice the corresponding energies.
\end{proof}

\subsection{Translation of a constant field}
\label{subsection_constant_field_translation}

Adding a constant external field amounts to shifting all the
particles by the same distance in equilibrium, according to
Lemma~\ref{lemma_reference_translation}. Since this shift
preserves the partition into clusters, it also preserves the
projected derivative in the following sense.

\begin{lem}\label{lem_constant_field_translation}
Let $\xi$ be bounded and nondecreasing. We denote the law, form and
domain for $h=c\mathbf1$ by $\mu_c,\e_c,\Dom_c$, respectively.
For $b=c/(2a)$ and $T_bg=g+b\mathbf1$ we have $\mu_c=(T_b)_\#\mu_0$.
The map $U\mapsto U\circ T_b$ is unitary from $L_2(\mu_c)$ onto
$L_2(\mu_0)$, preserves variance and maps $\Dom_c$ onto $\Dom_0$.
For $U\in\Dom_c$,
\[
 \D(U\circ T_b)=(\D U)\circ T_b\quad\mu_0\text{-a.e.},\qquad
 \e_0(U\circ T_b,U\circ T_b)=\e_c(U,U).
\]
\end{lem}
\begin{proof}
The measure identity implies the equality of variances and $L_2$-norms.
Since $\pr_{T_bg}=\pr_g$, the chain rule gives the derivative
identity on $\FC_b$ and hence the equality of the energies.
The translations $T_b$ and $T_{-b}$ map this core onto itself.
Passing to the closure in the respective form norms proves the lemma.
\end{proof}

\section{Entropy estimates and localization of jump labels}
\label{section_entropy_estimates}

We now turn to the logarithmic Sobolev inequality. If $\xi$ takes
finitely many values, we can condition on the partition of the
particles into clusters and estimate the entropy on each collision
face separately. For a nonconstant Lipschitz continuous $\xi$ we
consider functions which vanish unless $g$ has a jump in a given
set of labels. We will choose these sets of arbitrarily small
measure so that, after normalization in $L_2(\mu)$, the functions
have bounded energy while the entropy of their squares tends to
infinity.

Throughout this section we fix $a>0$, $h\in L_2$ and $\mathsf J$
satisfying~\eqref{f_pair_assumptions}, and set $\mu=\Xi^{OU}$. Recall
that for a probability measure $\nu$ and a nonnegative function
$F\in L_1(\nu)$,
\[
 \operatorname{Ent}_\nu(F)=\nu(F\log F)-\nu(F)\log\nu(F),
 \qquad 0\log0=0.
\]
Let $\nu=\sum_jp_j\nu_j$ be a finite mixture of probability measures
with $p_j>0$ and let $p=(p_j)_j$. Adding and subtracting
$\sum_jp_j\nu_j(F)\log\nu_j(F)$, we get
\[
 \operatorname{Ent}_\nu(F)
 =\sum_j p_j\operatorname{Ent}_{\nu_j}(F)
   +\operatorname{Ent}_p\big((\nu_j(F))_j\big).
\]
We will use this equality twice, first for an arbitrary finite-step
profile and then to obtain a more precise estimate for a profile
with two levels.

\subsection{Entropy on finitely many collision faces}
\label{subsection_finite_face_entropy}

Let $\xi$ be a finite-step profile. By
Proposition~\ref{proposition_collision_face_measures},
$\mu=\sum_{J\in\mathcal J}p_J\nu_J$ and $p_*=\min_Jp_J>0$.
On each face the masses of the clusters are fixed and we only
have to vary their positions. The convexity of the pair potential
then gives the same bound on the conditional entropy for all
faces. It is in estimating the entropy with respect to $(p_J)_J$
that the smallest probability $p_*$ enters.

\begin{lem}\label{lemma_conditional_face_entropy}
For each $J\in\mathcal J$ and $U\in\FC_b$,
\[
 \operatorname{Ent}_{\nu_J}(U^2)\leq a^{-1}\nu_J(\|\D U\|_2^2).
\]
\end{lem}
\begin{proof}
We equip $E_J$ with the metric $G_J=\diag(m_\pi)_{\pi\in\Pi_J}$.
Recall that $\nu_J$ has density $Z_J^{-1}e^{W_J(x)}$ in the coordinates
$x=(x_\pi)_{\pi\in\Pi_J}$. Since $\mathsf J$ is convex,
\[
 -D^2W_J(x)[v,v]=2a\sum_\pi m_\pi v_\pi^2+
 \sum_{\pi,\pi'}m_\pi m_{\pi'}\mathsf J''(x_\pi-x_{\pi'})
                         (v_\pi-v_{\pi'})^2
 \geq 2a|v|_{G_J}^2.
\]
For smooth $\mathsf J$ we can thus apply the Bakry--\'Emery criterion
on the convex set $E_J$~\cite[Theorem~2.1]{KolesnikovMilman:2016}
to $U\circ\chi_J$. This gives the logarithmic Sobolev inequality
with constant $1/a$ for the squared gradient in the metric $G_J$.
For $\mathsf J\in C^2(\R)$ we first convolve $\mathsf J$ with an
even mollifier. Since the convolutions are nonnegative and convex,
the same estimate holds, and we can pass to the limit by the dominated
convergence theorem, using the integrable majorant
$\exp\{\sum_\pi(h_\pi x_\pi-a m_\pi x_\pi^2)\}$ for the densities
before normalization. It remains to note that, by
Lemma~\ref{lemma_cluster_averaging}(ii),
\[
 |\nabla_{G_J}(U\circ\chi_J)(x)|_{G_J}^2
 =\sum_\pi m_\pi^{-1}|\partial_\pi(U\circ\chi_J)(x)|^2
 =\|\D U(\chi_J(x))\|_2^2.\qedhere
\]
\end{proof}

\begin{prp}\label{proposition_finite_mixture_entropy}
For every finite-step profile,
\begin{equation}\label{f_finite_step_defective_lsi}
 \operatorname{Ent}_\mu(U^2)
 \leq\frac2a\e^{OU}(U,U)+\log(1/p_*)\mu(U^2),
 \qquad U\in\Dom^{OU}.
\end{equation}
\end{prp}
\begin{proof}
Let $U\in\FC_b$ and set $s_J=\nu_J(U^2)$. By
Lemma~\ref{lemma_conditional_face_entropy},
$\sum_Jp_J\operatorname{Ent}_{\nu_J}(U^2)\leq 2\e^{OU}(U,U)/a$.
If $\mu(U^2)>0$, then, using $p_Js_J\leq\mu(U^2)$, we get
\[
 \sum_Jp_Js_J\log\frac{s_J}{\mu(U^2)}
 \leq\sum_Jp_Js_J\log(1/p_J)\leq\mu(U^2)\log(1/p_*).
\]
This proves~\eqref{f_finite_step_defective_lsi} on $\FC_b$, the case
$\mu(U^2)=0$ being immediate. For $U\in\Dom^{OU}$ we take $U_n\in\FC_b$
converging to $U$ in the form norm. Then $U_n^2\to U^2$ in $L_1(\mu)$,
and the assertion follows from the lower semicontinuity of the entropy.
\end{proof}

\begin{rem}\label{remark_finite_profile_nonconstant_field}
In Subsection~\ref{subsection_main_finite_step} we will use a
Poincar\'e inequality to remove the last term
in~\eqref{f_finite_step_defective_lsi} and obtain an explicit
logarithmic Sobolev constant. Let us show that the argument of
Proposition~\ref{prop_finite_profile_poincare} gives the required
Poincar\'e inequality also for certain nonconstant fields.

Let $h^\xi=\pr_\xi h$, i.e.,
$h_i^\xi=p_i^{-1}\int_{t_{i-1}}^{t_i}h(u)\,du$. Since
$\langle h,g\rangle=\langle h^\xi,g\rangle$ for $g\in L_2(\xi)$,
the measure $\mu$ depends on $h$ only through $h^\xi$.
Suppose that $r-h^\xi$ is nondecreasing. We replace $V$ by
\[
 V_h(y)=a\|\Proj y\|_{2,p}^2+2H(\Proj y)
         +\langle r-h^\xi,\Proj y\rangle_p-\langle r,y\rangle_p .
\]
For $\Proj y=x$ we have $e^{-V_h(y)}=e^{\langle h^\xi,x\rangle_p}e^{-V(y)}$.
Hence after projection and normalization we obtain $\mu$.
By summation by parts as in the proof of
Proposition~\ref{prop_projection_curvature}, the sum of the last
two terms of $V_h$ is convex. Thus $D^2V_h\geq2aQ\,d\mathrm{vol}_p$.
Since $V_h\geq-\|h^\xi\|_{2,p}^2/(4a)$, adding a constant to $V_h$
allows us to apply Corollary~\ref{cor_tangent_poincare}. As in
Proposition~\ref{prop_finite_profile_poincare}, we get
\eqref{f_finite_profile_poincare} and extend it to $\Dom^{OU}$
by the density of $\FC_b$ in the form norm.
\end{rem}

\subsection{The gap law for a two-level profile}
\label{subsection_two_level_entropy}

Let us return to the two particles of
Example~\ref{exa_projection_two_particles}. In this case the
partition into clusters is determined by whether the distance
between the particles is zero or strictly positive. This allows
us to use the logarithmic Sobolev inequality for a Bernoulli
measure to estimate the second term in the entropy decomposition.

We assume that $\mathsf J=0$, $h=c\mathbf1$, $c\in\R$, and that
$\xi$ takes two values $\xi_-<\xi_+$ with a jump at $q\in(0,1)$.
We set
\begin{equation}\label{f_two_level_parameters}
 \kappa=(\xi_+-\xi_-)\sqrt{q(1-q)},\qquad
 I_a=\frac{\sqrt\pi}{2\sqrt a},\qquad p=\frac{\kappa I_a}{1+\kappa I_a}.
\end{equation}
The constant in the logarithmic Sobolev inequality for the Bernoulli
measure is $K(p)=p\ell(p)$, where
\begin{equation}\label{f_two_level_entropy_coefficient}
 \ell(p)=\frac{(1-p)\log(p/(1-p))}{2p-1}
 \quad(p\ne1/2),\qquad \ell(1/2)=1.
\end{equation}
In the orthonormal coordinates of Example~\ref{exa_projection_two_particles},
\[
 g=m\mathbf1+re,\qquad m=qx_1+(1-q)x_2,\qquad
 r=\sqrt{q(1-q)}(x_2-x_1)\geq0.
\]
Multiplying~\eqref{f_projection_two_particle_reference}
by $e^{cm-a(m^2+r^2)}$ and normalizing, we get
\begin{equation}\label{f_two_level_product_law}
 \mu=\gamma_{a,c}\otimes\nu_{a,\kappa},\qquad
 \gamma_{a,c}=\mathcal N(c/(2a),1/(2a)),\quad
 \nu_{a,\kappa}=(1-p)\delta_0+p\eta_a,
\end{equation}
where $\eta_a(dr)=I_a^{-1}e^{-ar^2}\I_{(0,\infty)}(r)\,dr$.
Thus $p$ is the probability of two clusters. The derivative in the
gap direction contributes to the energy only when $r>0$, since
$\pr_g e=\I_{\{r>0\}}e$. For $U\in\FC_b\cup\FC_0$ and
$f(m,r)=U(m\mathbf1+re)$ we obtain
\begin{equation}\label{f_two_level_product_energy}
 \e^{OU}(U,U)=\tfrac12\int
 (|\partial_m f|^2+\I_{\{r>0\}}|\partial_r f|^2)\,
 d(\gamma_{a,c}\otimes\nu_{a,\kappa}).
\end{equation}

\begin{lem}\label{lemma_two_level_gap_estimates}
Let $\nu=(1-p)\delta_0+p\eta_a$, $0<p<1$, and let $v$ be smooth
and bounded on $[0,\infty)$ with bounded derivative. Then
\begin{align}
 \eta_a(|v-v(0)|^2)&\leq(2a)^{-1}\eta_a(|v'|^2),
 \label{f_two_level_anchored_inequality}\\
 \operatorname{Var}_\nu(v)&\leq\nu(|v-v(0)|^2)
                   \leq p(2a)^{-1}\eta_a(|v'|^2),
 \label{f_two_level_radial_poincare}\\
 \operatorname{Ent}_{\eta_a}(v^2)&\leq a^{-1}\eta_a(|v'|^2),
 \label{f_two_level_half_gaussian_entropy}\\
 \operatorname{Ent}_{(1-p,p)}(s^2,t^2)&\leq K(p)(s-t)^2,
 \qquad s,t\geq0.\label{f_two_level_bernoulli_entropy}
\end{align}
In particular,
$\operatorname{Ent}_\nu(v^2)\leq p(2+\ell(p))\eta_a(|v'|^2)/(2a)$.
\end{lem}
\begin{proof}
The odd extension of $v-v(0)$ has mean zero with respect to
$\gamma_{a,0}$. Applying the Gaussian Poincar\'e inequality to this
extension, we obtain~\eqref{f_two_level_anchored_inequality} and,
since $\nu(|v-v(0)|^2)=p\eta_a(|v-v(0)|^2)$, also
\eqref{f_two_level_radial_poincare}. Similarly, the Gaussian logarithmic
Sobolev inequality applied to the even extension of $v$ gives
\eqref{f_two_level_half_gaussian_entropy}.
Inequality~\eqref{f_two_level_bernoulli_entropy} is due to Diaconis
and Saloff-Coste~\cite[Theorem~A.2]{DiaconisSaloffCoste1996}.
See also~\cite[Section~3]{Schlichting:2019}.

We now take $s=|v(0)|$ and $t=\eta_a(v^2)^{1/2}$. Since
$|s-t|\leq\|v-v(0)\|_{L_2(\eta_a)}$, we get
\[
 \operatorname{Ent}_\nu(v^2)
 =p\operatorname{Ent}_{\eta_a}(v^2)+\operatorname{Ent}_{(1-p,p)}(s^2,t^2)
 \leq p\operatorname{Ent}_{\eta_a}(v^2)+K(p)\eta_a(|v-v(0)|^2).
\]
The last assertion follows from~\eqref{f_two_level_anchored_inequality}
and~\eqref{f_two_level_half_gaussian_entropy}.
\end{proof}

\begin{prp}\label{proposition_two_level_entropy_estimates}
Under the assumptions of this subsection,
\[
 \operatorname{Ent}_\mu(U^2)\leq\frac{2+\ell(p)}a\e^{OU}(U,U),
 \qquad U\in\Dom^{OU}.
\]
The gap $R(g)=\langle g,e\rangle$ belongs to $\Dom^{OU}$,
$\e^{OU}(R,R)=p/2$, $\mu(R^2)=p/(2a)$ and
\[
 \operatorname{Ent}_\mu(R^2)=\frac p{2a}
 \left(\log\frac1p+2-\gamma_{\mathrm E}-\log2\right),
\]
where $\gamma_{\mathrm E}$ is Euler's constant.
\end{prp}
\begin{proof}
Let $\gamma=\gamma_{a,c}$, $\nu=\nu_{a,\kappa}$ and $U\in\FC_b$.
Using~\eqref{f_two_level_product_law} and the convexity of
$\operatorname{Ent}_\gamma$, we get
\[
 \operatorname{Ent}_\mu(U^2)
 =\gamma\big(\operatorname{Ent}_\nu(f^2)\big)
    +\operatorname{Ent}_\gamma\big(\nu(f^2)\big)
 \leq\gamma\big(\operatorname{Ent}_\nu(f^2)\big)
    +\nu\big(\operatorname{Ent}_\gamma(f^2)\big).
\]
By Lemma~\ref{lemma_two_level_gap_estimates} and the Gaussian
logarithmic Sobolev inequality,
\[
 \operatorname{Ent}_\mu(U^2)
 \leq\int\left(\frac{|\partial_m f|^2}a+
 \frac{2+\ell(p)}{2a}\I_{\{r>0\}}|\partial_r f|^2\right)
 d(\gamma\otimes\nu).
\]
Since $\ell(p)>0$, the first assertion now follows
from~\eqref{f_two_level_product_energy} by approximation as in the
proof of Proposition~\ref{proposition_finite_mixture_entropy}.

Approximating $R$ by smooth truncations with uniformly bounded
derivatives and using the dominated convergence theorem, we obtain
$R\in\Dom^{OU}$ and $\D R=\I_{\{r>0\}}e$. Hence $\e^{OU}(R,R)=p/2$.
For $s>0$, making the change of variables $x=ar^2$, we get
\[
 \mu(R^{2s})=p a^{-s}\frac{\Gamma(s+1/2)}{\sqrt\pi}.
\]
At $s=1$ the left-hand side is $\mu(R^2)$ and its derivative is
$\mu(R^2\log R^2)$. The entropy formula follows from
$\Gamma'(3/2)/\Gamma(3/2)=2-\gamma_{\mathrm E}-2\log2$.
\end{proof}

\subsection{Localization of jump labels}
\label{subsection_jump_label_localization}

When we vary the positions of the clusters keeping their masses
fixed, the labels at which $g$ jumps do not change. Thus we can
single out the jumps with labels in a set $A$ without having to
differentiate $\I_A$ when computing the energy. In order to take
into account the disappearance of a jump when two clusters merge,
we give each jump a weight which vanishes for small jump sizes.

Let $\xi$ be a nonconstant nondecreasing Lipschitz continuous
function. Then $d\xi=w\,du$ with $w=\xi'\geq0$, $L_\xi=\|w\|_\infty<\infty$
and $\int_0^1 w\,du>0$. For $\mu$-a.e. $g$ we have $g=\chi_n(x,q)$,
where $n=\sharp g$, $x_1<\cdots<x_n$ and $m_i=q_i-q_{i-1}$.
Let $\delta\in(0,1/2)$ and $J_\delta=[\delta,1-\delta]$. For a measurable
set $A\subseteq J_\delta$ we denote by $N_A(g)=\sum_{j<n}\I_A(q_j)$
the number of jumps of $g$ with labels in $A$.

To prove Theorem~\ref{theorem_intro_no_defective_lsi} we will construct
functions vanishing on $\{N_A=0\}$. In order to estimate their energy
we will need the following bounds on the masses of the clusters
on either side of a jump.

\begin{lem}\label{lemma_localized_partition_bounds}
For $n\geq1$ and measurable $f\geq0$ on $Q^n$,
\begin{equation}\label{f_partition_domination_no_LSI}
 \int_{\{\sharp g=n\}} f(q)\,d\mu
 \leq c_n\int_{Q^n}f(q)\prod_{i=1}^n m_i^{1/2}\,dq,\qquad
 c_n=\frac{e^{\|h\|_2^2/(2a)}}Z L_\xi^{n-1}(2\pi/a)^{n/2},
\end{equation}
where $Z$ normalizes $\mu$ and $Q^1$ carries unit mass.
All moments of $\sharp g$ are finite and
\begin{equation}\label{f_inverse_mass_integrability_no_LSI}
 \int\sum_{i=1}^{\sharp g}\frac1{m_i}\,d\mu
 \leq\sum_{n\geq1} c_n
 \frac{n\Gamma(1/2)\Gamma(3/2)^{n-1}}{\Gamma(3n/2-1)}<\infty.
\end{equation}
For fixed $\delta$, there are finite constants $K_0,K_1,K_2$
independent of $A\subseteq J_\delta$ such that
\begin{align}
 \mu(N_A)&\leq K_0|A|,\label{f_partition_count_no_LSI}\\
 \mu((\sharp g)N_A)&\leq K_1|A|,\label{f_partition_count_square_no_LSI}\\
 \int\sum_{j<\sharp g}\I_A(q_j)
 \left(\frac1{m_j}+\frac1{m_{j+1}}\right)d\mu
 &\leq K_2|A|.\label{f_partition_energy_no_LSI}
\end{align}
\end{lem}
\begin{proof}
Young's inequality and $H\geq0$ give
\[
 \langle h,g\rangle-a\|g\|_2^2-2H(g)
 \leq \|h\|_2^2/(2a)-(a/2)\sum_i m_ix_i^2 .
\]
In~\eqref{f_reference_stratum_integral} we bound $w$ by $L_\xi$ and
extend the integration in $x$ to $\R^n$. The Gaussian integral
contributes a factor $(2\pi/a)^{n/2}\prod_i m_i^{-1/2}$, proving
\eqref{f_partition_domination_no_LSI}.

To estimate the integrals on the right-hand side of
\eqref{f_partition_domination_no_LSI} we use the equality
\[
 \int_{Q^n}\prod_i m_i^{\alpha_i-1}\,dq
 =\frac{\prod_i\Gamma(\alpha_i)}{\Gamma(\sum_i\alpha_i)},\qquad \alpha_i>0.
\]
Taking all $\alpha_i=3/2$ gives the moment bound for $\sharp g$ by
Stirling's formula. For the summand $1/m_i$ we replace $\alpha_i$
by $1/2$. Summing over $i$ and $n$ gives~\eqref{f_inverse_mass_integrability_no_LSI}.

To prove~\eqref{f_partition_count_no_LSI} and
\eqref{f_partition_count_square_no_LSI} we take all $\alpha_i=3/2$.
For~\eqref{f_partition_energy_no_LSI} we replace $\alpha_j$ or
$\alpha_{j+1}$ by $1/2$ according to which inverse mass occurs.
In each case we fix $q_j=u$ and set $\alpha_-=\sum_{i\leq j}\alpha_i$ and
$\alpha_+=\sum_{i>j}\alpha_i$. Integrating over the remaining cuts
in $(0,u)$ and $(u,1)$, we get
\[
 \frac{\prod_i\Gamma(\alpha_i)}{\Gamma(\alpha_-)\Gamma(\alpha_+)}
 u^{\alpha_--1}(1-u)^{\alpha_+-1}
 \leq\frac{\delta^{-1}\prod_i\Gamma(\alpha_i)}
              {\Gamma((\alpha_-+\alpha_+)/2)^2},\qquad u\in J_\delta,
\]
by log-convexity of $\Gamma$ and $\alpha_\pm\geq1/2$. Integrating
over $A$ gives the factor $|A|$. The resulting bounds multiplied
by $c_n$ are summable over $j,n$, even with the extra factor $n$,
by Stirling's formula.
\end{proof}

We fix a nonnegative function $\phi\in\Cfo(\R)$ which is not
identically zero and has support in $(0,\infty)$. For $g=\chi_n(x,q)$
with $n=\sharp g$ we set
\begin{equation}\label{f_jump_test_no_LSI}
 U_A(g)=\sum_{j<n}\I_A(q_j)\phi(x_{j+1}-x_j),\qquad
 b_j=\I_A(q_j)\phi'(x_{j+1}-x_j),\quad b_0=b_n=0,
\end{equation}
and put $U_A=0$ outside $\St$. The jump labels need not depend
continuously on $g$ in $L_2$. We therefore approximate $U_A$ using
the differences $g(u+\eps)-g(u-\eps)$.

\begin{lem}\label{lemma_jump_test_closed_domain}
For each measurable $A\subseteq J_\delta$, $U_A\in\Dom^{OU}$ and
for $\mu$-almost every $g$,
\[
 \D U_A(g)=\sum_{i=1}^n\frac{b_{i-1}-b_i}{m_i}\I_{[q_{i-1},q_i)}.
\]
In particular,
\begin{equation}\label{f_jump_energy_formula_no_LSI}
 \|\D U_A(g)\|_2^2
 =\sum_i\frac{(b_{i-1}-b_i)^2}{m_i}
 \leq 2\|\phi'\|_\infty^2\sum_{j<n}\I_A(q_j)
            \left(\frac1{m_j}+\frac1{m_{j+1}}\right).
\end{equation}
\end{lem}
\begin{proof}
We approximate the jumps by increments over $(u-\eps,u+\eps]$.
For $\eps$ small enough to separate the jumps of $g$, this amounts
to replacing $\I_A(q_j)$ by the average of $\I_A$ over
$(q_j-\eps,q_j+\eps)$.

For $0<\eps<\delta/2$ we define $S_\eps:L_2\to L_2(A)$ by
$(S_\eps g)(u)=g(u+\eps)-g(u-\eps)$ and set
\[
 U_\eps(g)=\frac1{2\eps}\int_A\phi((S_\eps g)(u))\,du .
\]
Since $\|S_\eps\|\leq2$ and $\phi''$ is bounded, it follows from
Taylor's formula that $U_\eps$ has bounded continuous derivative
$\nabla^{L_2}U_\eps(g)=(2\eps)^{-1}S_\eps^*\phi'(S_\eps g)$.

Let $\Proj_k$ be the orthogonal projection onto functions constant
on the dyadic intervals of length $2^{-k}$. Then
$U_\eps\circ\Proj_k\in\FC_b$, since the integral reduces to a finite
sum of smooth functions of the dyadic averages of $g$. For each
$g\in L_2$ we have $\Proj_kg\to g$ and
\[
 \nabla^{L_2}(U_\eps\circ\Proj_k)(g)
 =\Proj_k\nabla^{L_2}U_\eps(\Proj_kg)
 \longrightarrow\nabla^{L_2}U_\eps(g)\quad\text{in }L_2.
\]
For fixed $\eps$ the functions and their gradients are bounded
uniformly in $k$. Hence, by the dominated convergence theorem and
the closedness of the form, $U_\eps\in\Dom^{OU}$ and
$\D U_\eps(g)=\pr_g\nabla^{L_2}U_\eps(g)$ for $\mu$-a.e. $g$.

Let $g=\chi_n(x,q)$ with $\sharp g=n$. Since $\phi(0)=0$, the
integrand vanishes outside the $\eps$-neighbourhoods of the cuts.
Thus $|U_\eps(g)|\leq(n-1)\|\phi\|_\infty$. Moreover,
\[
 \partial_{x_i}U_\eps(\chi_n(x,q))
 =\frac1{2\eps}\int_A\phi'(S_\eps g)\,
                       S_\eps\I_{[q_{i-1},q_i)}\,du .
\]
The last factor vanishes outside the $\eps$-neighbourhoods of
$q_{i-1}$ and $q_i$, so $|\partial_{x_i}U_\eps|\leq2\|\phi'\|_\infty$.
Consequently, by Lemma~\ref{lemma_cluster_averaging}(ii),
\[
 \|\D U_\eps(g)\|_2^2
 =\sum_i m_i^{-1}|\partial_{x_i}U_\eps|^2
 \leq4\|\phi'\|_\infty^2\sum_i m_i^{-1}.
\]

If $2\eps<\min_i m_i$, each interval $(u-\eps,u+\eps)$ contains
at most one cut. Hence
\[
 U_\eps(g)=\sum_{j<n}\phi(x_{j+1}-x_j)
             \frac1{2\eps}\int_{q_j-\eps}^{q_j+\eps}\I_A(u)\,du.
\]
By~\eqref{f_partition_domination_no_LSI}, for $\mu$-a.e. $g$
all $q_j$ are Lebesgue points of $\I_A$. Thus $U_\eps\to U_A$ and,
differentiating the last sum in $x_i$, we get
$\partial_{x_i}U_\eps\to b_{i-1}-b_i$ as $\eps\downarrow0$.
The estimates above and Lemma~\ref{lemma_localized_partition_bounds}
allow us to apply the dominated convergence theorem to the functions
in $L_2(\mu)$ and their projected derivatives in $L_2(\mu;L_2)$.
This proves the first assertion by closedness of the form.
Estimate~\eqref{f_jump_energy_formula_no_LSI} follows from
$(b_{i-1}-b_i)^2\leq2(b_{i-1}^2+b_i^2)$.
\end{proof}

\begin{prp}\label{proposition_localized_jump_cost}
For the preceding functions $U_A$ we have the following bounds.
\begin{enumerate}[(i)]
\item For every measurable $A\subseteq J_\delta$,
\begin{equation}\label{f_jump_cost_no_LSI}
 \e^{OU}(U_A,U_A)\leq\|\phi'\|_\infty^2K_2|A|,\ \
 \mu(U_A^2)\leq\|\phi\|_\infty^2K_1|A|,\ \
 \mu(U_A\neq0)\leq K_0|A|.
\end{equation}
\item If $w\geq w_*>0$ almost everywhere on $E\subseteq J_\delta$
with $|E|>0$, there is $c>0$, depending on the fixed cutoff $\phi$
and uniform over measurable $A\subseteq E$, such that
\begin{equation}\label{f_jump_mass_lower_no_LSI}
 \mu(U_A^2)\geq c|A|.
\end{equation}
Such $\delta,w_*,E$ exist for every profile in this subsection.
\end{enumerate}
\end{prp}
\begin{proof}
Part~(i) follows from~\eqref{f_jump_energy_formula_no_LSI},
$|U_A|\leq\|\phi\|_\infty N_A$, $N_A^2\leq(\sharp g)N_A$ and
\eqref{f_partition_count_no_LSI}--\eqref{f_partition_energy_no_LSI}.

To prove~(ii) we choose $0<r_1<r_2$ such that $\phi\geq c_\phi>0$
on $[r_1,r_2]$. We estimate $\mu(U_A^2)$ from below by integrating
over configurations with two clusters, $q_1\in A$, $0\leq x_1\leq1$
and $r_1\leq x_2-x_1\leq r_2$. On this set $\|g\|_2\leq1+r_2$ and
$2H(g)=2q_1(1-q_1)\mathsf J(x_2-x_1)\leq\mathsf J(r_2)/2$.
Hence, by~\eqref{f_reference_stratum_integral},
\[
 \mu(U_A^2)\geq
 \frac{c_\phi^2\delta(1-\delta)w_*(r_2-r_1)}{Z}
 e^{-\|h\|_2(1+r_2)-a(1+r_2)^2-\mathsf J(r_2)/2}|A|.
\]
Since $\int_0^1w\,du>0$, the set $E=J_\delta\cap\{w\geq w_*\}$
has positive measure for sufficiently small $\delta,w_*>0$.
\end{proof}

\section{Proofs of the main functional inequalities}
\label{section_functional_inequalities}

We now prove the results stated in the introduction. For $h=0$ the
constant in the Poincar\'e inequality~\eqref{f_finite_profile_poincare}
is the same for all finite-step profiles. We can therefore use the
approximation of Subsection~\ref{subsubsection_profile_approximation}
to obtain the inequality for an arbitrary bounded nondecreasing
$\xi$. On the other hand, the entropy estimate~\eqref{f_finite_step_defective_lsi}
depends on the smallest probability of a collision face. We will see
that the dependence on $\xi$ cannot be removed even for two levels.

\subsection{Lower bounds on the constants}

We first ask how small the constants in the two inequalities can
be. Since the motion of the centre of mass depends neither on
$\xi$ nor on the pair potential, functions of the mean position
give lower bounds which hold for all profiles and also for a
nonconstant external field.

\begin{prp}\label{proposition_ou_inequality_normalization}
Let $\xi$ be bounded and nondecreasing, $a>0$, $h\in L_2$ and assume
\eqref{f_pair_assumptions}. For the form~\eqref{f_intro_energy},
any Poincar\'e constant satisfies $C_{\mathrm P}\geq1/a$ and any
logarithmic Sobolev constant satisfies $C_{\mathrm{LS}}\geq2/a$.
\end{prp}
\begin{proof}
By Proposition~\ref{proposition_ou_mean_position} the centred mean
has variance $1/(2a)$ and energy $1/2$. Taking this function in the
Poincar\'e inequality, we get $C_{\mathrm P}\geq1/a$. The second
assertion follows by linearization of the
logarithmic Sobolev inequality at $1$, which yields the Poincar\'e
inequality
with constant $C_{\mathrm{LS}}/2$~\cite[equation~(8)]{ChafaiMalrieu2010}.
\end{proof}

\subsection{The sharp Poincar\'e inequality}
\label{sssec_poincare_completion}

Let us show that the lower bound $1/a$ is attained for constant
$h$. Since the state spaces $\Li(\xi_N)$ vary with the approximating
profiles $\xi_N$, we first consider the restrictions of a fixed
function $U\in\FC_0$ to these spaces.

\begin{proof}[Proof of Theorem~\ref{theorem_intro_sharp_poincare}]
We first assume that $h=0$. Let $\xi_N$ be the dyadic averages of
$\xi$ and $\mu_N$ the corresponding equilibrium measures. Applying
Proposition~\ref{prop_finite_profile_poincare} to $\xi_N$ and using
Proposition~\ref{prop_profile_energy_convergence}, we get for $U\in\FC_0$
\begin{equation}\label{f_sharp_poincare}
 \operatorname{Var}_{\mu}(U)
 =\lim_{N\to\infty}\operatorname{Var}_{\mu_N}(U)
 \leq\frac1a\lim_{N\to\infty}\e^{OU}_{\xi_N}(U,U)
 =\frac1a\e^{OU}(U,U).
\end{equation}
Since $\FC_0$ is dense in $\Dom^{OU}$ in the form norm by
Lemma~\ref{lemma_connection_with_e_Dom}(ii), the inequality holds for
all $U\in\Dom^{OU}$. The case $h=c\mathbf1$ now follows from
Lemma~\ref{lem_constant_field_translation}. The optimality of the
constant follows from Proposition~\ref{proposition_ou_inequality_normalization}.
By the spectral theorem we obtain~\eqref{f_intro_relaxation}, with
equality for the centred mean by Proposition~\ref{proposition_ou_mean_position}(iii).
\end{proof}

\subsection{The centre of mass and the relative positions}
\label{subsection_relative_positions}

Since equality in the Poincar\'e inequality is attained for the
mean position, we cannot improve the constant by increasing the
strength of the interaction. It is therefore natural to ask how
fast the system approaches equilibrium if we observe only the
positions of the particles relative to their centre of mass.

Let $\xi$, $a$, $h=c\mathbf1$ and $\mathsf J$ be as in
Theorem~\ref{theorem_sharp_poincare}. We assume in addition that
$\mathsf J''\geq\lambda>0$.
We write $Cg=g-m(g)\mathbf1$. Since the pair energy depends only on
$Cg$, we can allow the quadratic potential to act with different
strengths on $m(g)$ and $Cg$. For $\theta\geq0$ and $m=m(g)$ we set
\begin{equation}\label{f_relative_weight}
 W(g)=cm-am^2-\theta\|Cg\|_2^2-2H(g),\qquad b=\theta+\lambda .
\end{equation}
For $\theta=a$ we recover~\eqref{f_intro_invariant}, whereas for
$\theta=0$ the quadratic potential acts only on the centre of mass.
Let $H_0$ be the energy of the pair potential
$\mathsf J_0(s)=\mathsf J(s)-\lambda s^2/2$, which still
satisfies~\eqref{f_pair_assumptions}.
Since $\iint_{(0,1)^2}|g(u)-g(v)|^2\,du\,dv=2\|Cg\|_2^2$,
\begin{equation}\label{f_relative_pair_decomposition}
 2H(g)=\lambda\|Cg\|_2^2+2H_0(Cg).
\end{equation}
To apply Theorem~\ref{theorem_sharp_poincare} with strength
$b=\theta+\lambda$, we change the distribution of the mean
position keeping the law of the relative positions fixed.

\begin{lem}\label{lemma_mean_relative_product}
The weight~\eqref{f_relative_weight} satisfies
Assumption~\ref{assumption_weighted_form}. Under $\mu=\Xi^W$,
$m$ and $Cg$ are independent, with $m$ of law
$\gamma_{a,c}=\mathcal N(c/(2a),1/(2a))$. The law of $Cg$ coincides
with its law under
\begin{equation}\label{f_relative_auxiliary_law}
 \widehat\mu(dg)=\widehat Z^{-1}e^{-b\|g\|_2^2-2H_0(g)}\,\Xi^\xi(dg).
\end{equation}
\end{lem}
\begin{proof}
With $d=\min\{a,b\}>0$,~\eqref{f_relative_pair_decomposition} gives
\[
 -|c|\|g\|_2-(a+\theta+L)\|g\|_2^2
 \leq W(g)\leq c^2/(2d)-(d/2)\|g\|_2^2 .
\]
The difference from the weight of Lemma~\ref{remark_W_is_norm} is
$(a-\theta)(\|g\|_2^2-m^2)$, which belongs to $\FC_0$ after radial
cutoff and smooth truncation of $m$ outside the cutoff ball.
Thus $W\in\Dom_{loc}$ with
$\D W=(c-2am)\mathbf1-2\theta Cg-2F_g$ of at most linear growth.
Lemma~\ref{lemma_prop_of_Xi_OU} gives~\eqref{f_estim_assumpt_for_W}.

For fixed cuts in~\eqref{f_reference_stratum_integral} we replace
$x_1,\ldots,x_n$ by $m$ and the differences $x_{i+1}-x_i$.
The Jacobian equals one since $m$ is $x_1$ plus a linear combination
of the differences. Both the order constraint and $z=Cg$ depend
only on the differences. Integrating over the cuts and summing over
$n$, we get
\[
 (m,C)_\#\Xi^\xi=dm\otimes\Xi^\xi_0,\qquad
 \Xi^\xi_0(A)=\Xi^\xi\{0\leq m<1,\ Cg\in A\}.
\]
The density of $\mu$ in these coordinates is proportional to
\[
 e^{cm-am^2}\,e^{-b\|z\|_2^2-2H_0(z)} .
\]
For $\widehat\mu$ the first factor equals $e^{-bm^2}$ and the
second one is unchanged. This proves the lemma.
\end{proof}

We denote by $\gamma_{\mathrm{rel}}$ the infimum of
$\e^W(U,U)/\operatorname{Var}_\mu(U)$ over all $U\in\Dom^W$ of
positive variance which depend only on $Cg$. We use the convention
$\inf\varnothing=+\infty$, which applies to constant $\xi$.

\begin{thm}\label{theorem_relative_poincare}
For~\eqref{f_relative_weight}, $\gamma_{\mathrm{rel}}\geq b$ and
\begin{equation}\label{f_relative_poincare}
 \operatorname{Var}_\mu(U)\leq
 \frac1{2a}\int|\langle\D U,\mathbf1\rangle|^2\,d\mu+
 \frac1{2b}\int\|C\D U\|_2^2\,d\mu,\qquad U\in\Dom^W .
\end{equation}
The spectral gap of $-L^W$ equals $\min\{a,\gamma_{\mathrm{rel}}\}$.
\end{thm}
\begin{proof}
Let $\nu$ be the common law of the relative positions.
For $U\in\FC_b$ and $r\in\R$ we set $U_r(g)=U(r\mathbf1+Cg)$.
Since $\pr_{r\mathbf1+Cg}=\pr_g$ and $\pr_g$ commutes with $C$,
\[
 \D U_r(g)=C\D U(r\mathbf1+Cg),\qquad
 \partial_r U_r(g)=\langle\D U(r\mathbf1+Cg),\mathbf1\rangle .
\]
We apply Theorem~\ref{theorem_sharp_poincare} to $U_r\in\FC_b$ under
$\widehat\mu$ with strength $b$, zero field and pair potential
$\mathsf J_0$. Since $U_r$ and $\D U_r$ depend only on $Cg$, we get
\begin{equation}\label{f_relative_slice_variance}
 \operatorname{Var}_\nu(U(r\mathbf1+\cdot))\leq
 \frac1{2b}\int\|C\D U(r\mathbf1+z)\|_2^2\,\nu(dz).
\end{equation}
Let $A(r)=\int U(r\mathbf1+z)\,\nu(dz)$. By independence,
\[
 \operatorname{Var}_\mu(U)
 =\int \operatorname{Var}_\nu(U(r\mathbf1+\cdot))\,\gamma_{a,c}(dr)
   +\operatorname{Var}_{\gamma_{a,c}}(A).
\]
We estimate the first term using~\eqref{f_relative_slice_variance}.
For the second, differentiating under the integral and applying
the Gaussian Poincar\'e inequality and Jensen's inequality, we get
\[
 \operatorname{Var}_{\gamma_{a,c}}(A)
 \leq\frac1{2a}\int|A'|^2\,d\gamma_{a,c}
 \leq\frac1{2a}\int|\langle\D U,\mathbf1\rangle|^2\,d\mu .
\]
Adding the two estimates proves~\eqref{f_relative_poincare}.
Since conditional expectation is a contraction in $L_2(\mu)$ and
$\FC_b$ is a core, the estimates for the two terms extend separately
to $\Dom^W$. If $U$ depends only on $Cg$, then $A$ is constant by
independence. Thus the estimate for the first term gives
$\operatorname{Var}_\mu(U)\leq\e^W(U,U)/b$, i.e.,
$\gamma_{\mathrm{rel}}\geq b$.

For $U\in\FC_b$ we now use the definition of $\gamma_{\mathrm{rel}}$
for $U_r$ under $\mu$. This gives~\eqref{f_relative_slice_variance}
with $\gamma_{\mathrm{rel}}$ in place of $b$, where $1/\infty=0$.
Repeating the argument above and using
$\|\D U\|_2^2=|\langle\D U,\mathbf1\rangle|^2+\|C\D U\|_2^2$, we
obtain the lower bound $\min\{a,\gamma_{\mathrm{rel}}\}$ for the gap.
The reverse inequality follows by taking functions of $Cg$ and the
function $m$. Indeed, by smooth truncation $m\in\Dom^W$ and
$\D m=\mathbf1$, so $\e^W(m,m)=1/2$ and
$\operatorname{Var}_\mu(m)=1/(2a)$.
\end{proof}

For a quadratic pair potential the bound $\gamma_{\mathrm{rel}}\geq b$
is sharp if the first cluster can have arbitrarily small mass.
For a fixed two-level profile the inequality is strict.

\begin{prp}\label{proposition_relative_gap_sharpness}
Let $\mathsf J(s)=\lambda s^2/2$ with $\lambda>0$.
\begin{enumerate}[(i)]
\item If $d\xi((0,\eps))>0$ for every $\eps\in(0,1)$, then
$\gamma_{\mathrm{rel}}=b$. For $\theta=0$ the full gap is
$\min\{a,\lambda\}$.
\item If $\xi$ has two levels and $p$ is the probability of two
distinct clusters under $\mu$, then
\[
 \frac{2b}{2-p}\leq\gamma_{\mathrm{rel}}\leq\frac{b}{1-2p/\pi}.
\]
Thus $\gamma_{\mathrm{rel}}>b$ and, for fixed $b$,
$\gamma_{\mathrm{rel}}\to b$ as $p\downarrow0$.
\end{enumerate}
\end{prp}
\begin{proof}
(i) For $\eps\in(0,1)$ we set $f=\I_{(0,\eps/2)}-\I_{(\eps/2,\eps)}$
and $U(g)=\langle g,f\rangle=\langle Cg,f\rangle$. Then $U$ vanishes
on constant configurations. For two clusters with cut $q\in(0,\eps)$
we have $U(g)=(x_1-x_2)\int_0^q f(u)\,du\ne0$. Both sets have
positive measure by~\eqref{f_reference_stratum_integral}, so
$\operatorname{Var}_\mu(U)>0$.
Since $\langle\D W,f\rangle=-2bU$, integration by parts gives
\begin{equation}\label{f_relative_linear_test}
 \e^W(U,U)=b\operatorname{Var}_\mu(U)+
 \frac12\int(U-\mu(U))\langle\xi,\pr_g f\rangle\,d\mu .
\end{equation}
Indeed, we take $U_n=n\psi(U/n)$ and $U_n-\mu(U_n)$
in~\eqref{f_int_by_parts_for_Xi_OU}, with $\psi\in\Cfo(\R)$ equal
to the identity near zero. We have
$\D U_n=\psi'(U/n)\pr_g f$ and
$L_0U_n=n^{-1}\psi''(U/n)\|\pr_g f\|_2^2$.
Since $U,\|\D W\|_2\in L_2(\mu)$, by the dominated convergence
theorem $U_n\to U$ in the form norm, $\D U=\pr_g f$ and we can
pass to the limit in~\eqref{f_int_by_parts_for_Xi_OU}. The term
containing $\langle\xi,f\rangle$ vanishes by centring.

For $g\in\St$ let $I=[s,t)$ be the cluster interval with $s<\eps\leq t$
and $\xi_I$ the average of $\xi$ on $I$. Since $\pr_g f$ has mean zero,
is constant on $I$ and vanishes beyond $t$,
\[
 |\langle\xi,\pr_g f\rangle|
 =\left|\int_0^s(\xi-\xi_I)\pr_g f\,du\right|
 \leq(\xi(1)-\xi(0))\sqrt\eps\,\|\pr_g f\|_2 .
\]
For $r_\eps=\e^W(U,U)/\operatorname{Var}_\mu(U)$, Cauchy--Schwarz
in~\eqref{f_relative_linear_test} now yields
\[
 0\leq\sqrt{\gamma_{\mathrm{rel}}}-\sqrt b
 \leq\frac{r_\eps-b}{\sqrt{r_\eps}}
 \leq(\xi(1)-\xi(0))\sqrt{\eps/2}\longrightarrow0 .
\]

(ii) By Lemma~\ref{lemma_mean_relative_product} and~\eqref{f_two_level_product_law}
the gap coordinate has law $\nu_{b,\kappa}=(1-p)\delta_0+p\eta_b$.
For smooth bounded $v$ with bounded derivative,
\[
 \operatorname{Var}_{\nu_{b,\kappa}}(v)=
 p^2\operatorname{Var}_{\eta_b}(v)+p(1-p)\int|v-v(0)|^2\,d\eta_b .
\]
Let $c_k$, $k\geq0$, be the coefficients of the even extension of $v$
in the orthonormal Hermite basis of $L_2(\gamma_{b,0})$. Then $c_k=0$
for odd $k$. By Gaussian integration by parts, the coefficient of
the weak derivative at degree $k-1$ is $\sqrt{2bk}\,c_k$, $k\geq1$.
Consequently,
\[
 \operatorname{Var}_{\eta_b}(v)=\sum_{k\geq2}c_k^2
 \leq\frac1{4b}\sum_{k\geq1}2bk\,c_k^2
 =\frac1{4b}\int|v'|^2\,d\eta_b .
\]
Using~\eqref{f_two_level_anchored_inequality} for the second
term of the variance, we obtain
\[
 \operatorname{Var}_{\nu_{b,\kappa}}(v)
 \leq\frac{2-p}{2b}\,\frac p2\int|v'|^2\,d\eta_b.
\]
Here the joint law of the mean and the gap is
$\gamma_{a,c}\otimes\nu_{b,\kappa}$. Since $\pr_g e=\I_{\{r>0\}}e$,
the same calculation as in~\eqref{f_two_level_product_energy} gives
$\frac p2\int|v'|^2\,d\eta_b$ for the energy of $v$ as a function
of the gap. Applying the estimate for each
fixed mean and passing to $\Dom^W$ as in the proof of
Theorem~\ref{theorem_relative_poincare}, we get the lower bound.
For the upper bound we take $v(r)=r$, which belongs to the domain
by smooth truncation. Its energy is $p/2$ and its variance equals
$p/(2b)-p^2/(\pi b)$.
\end{proof}

\begin{proof}[\hypertarget{proof_intro_relative_poincare}{Proof} of Corollary~\ref{cor_intro_relative_poincare}]
The assertions follow from Lemma~\ref{lemma_mean_relative_product}
and Theorem~\ref{theorem_relative_poincare} with $\theta=a$ in~(i)
and $\theta=0$ in~(ii). For $\xi(u)=u$,
$d\xi=du$ and Proposition~\ref{proposition_relative_gap_sharpness}(i)
gives sharpness.
\end{proof}

\subsection{Finite-step profiles}
\label{subsection_main_finite_step}

We return to $\mu=\Xi^{OU}$ with $a>0$, $h\in L_2$ and $\mathsf J$
satisfying~\eqref{f_pair_assumptions}. To prove
Theorem~\ref{theorem_intro_finite_step_lsi} we first use the
irreducibility of the form to remove the defect
in~\eqref{f_finite_step_defective_lsi}. For constant $h$ we then
obtain an explicit bound by means of Theorem~\ref{theorem_sharp_poincare}.

\begin{thm}\label{theorem_finite_step_lsi}
For each finite-step profile $\xi$ there is a finite
$C_{\mathrm{LS}}=C_{\mathrm{LS}}(a,h,\xi,\mathsf J)>0$ such that
for all $U\in\Dom^{OU}$,
\[
 \operatorname{Ent}_\mu(U^2)\leq C_{\mathrm{LS}}\e^{OU}(U,U),\qquad
 \operatorname{Var}_\mu(U)\leq\tfrac12 C_{\mathrm{LS}}\e^{OU}(U,U).
\]
\end{thm}
\begin{proof}
The form is symmetric, conservative and irreducible by
Theorem~\ref{theorem_dirichlet_form} and
Proposition~\ref{proposition_irredusibility}. Thus Wang's
criterion~\cite[Corollary~1.3 and the preceding discussion]{Wang:2014:spectralgap}
removes the defect in~\eqref{f_finite_step_defective_lsi}.
Linearization at $1$ gives the variance bound as in
Proposition~\ref{proposition_ou_inequality_normalization}.
\end{proof}

\begin{cor}\label{cor_finite_step_explicit_lsi}
For finite-step $\xi$ and constant $h$, let $p_*=\min_Jp_J$.
Then
\begin{equation}\label{f_finite_step_explicit_lsi}
 \operatorname{Ent}_\mu(U^2)
 \leq\frac{4+\log(1/p_*)}{a}\e^{OU}(U,U),\qquad U\in\Dom^{OU}.
\end{equation}
\end{cor}
\begin{proof}
We set $V=U-\mu(U)$. By Rothaus's inequality~\cite{Rothaus1985}
and~\eqref{f_finite_step_defective_lsi},
\[
 \operatorname{Ent}_\mu(U^2)
 \leq\operatorname{Ent}_\mu(V^2)+2\operatorname{Var}_\mu(U)
 \leq\frac2a\e^{OU}(U,U)+(2+\log(1/p_*))\operatorname{Var}_\mu(U).
\]
Here $\e^{OU}(V,V)=\e^{OU}(U,U)$ since constants have zero energy.
Theorem~\ref{theorem_sharp_poincare} gives the assertion.
\end{proof}

By Lemma~\ref{lem_constant_field_translation}, changing the constant
field translates each face onto itself, preserving $p_*$. If
$r-h^\xi$ is nondecreasing, the same proof with
Remark~\ref{remark_finite_profile_nonconstant_field} gives
\eqref{f_finite_step_explicit_lsi} with the face probabilities for $h$.
The variance constant $1/a$ is again optimal by
Proposition~\ref{proposition_ou_inequality_normalization}.
For constant $\xi$,~\eqref{f_finite_step_explicit_lsi} gives $4/a$
while the optimal Gaussian constant is $2/a$.

\subsection{Two levels}
\label{subsection_main_two_levels}

We return to the case of two particles with $\mathsf J=0$ and
constant $h$. Recall that $p$ is the probability that the particles
occupy different positions in equilibrium. If $p\leq1/2$, then
$p_*=p$ and the upper bound in~\eqref{f_finite_step_explicit_lsi}
grows as $a^{-1}\log(1/p)$ when $p\downarrow0$. We show that
testing the inequality on the distance between the particles gives
a lower bound with the same leading term.

\begin{thm}\label{theorem_two_level_functional_inequalities}
Let $\mathsf J=0$, $h=c\mathbf1$, $c\in\R$, and let $\xi$ have
two levels as in Subsection~\ref{subsection_two_level_entropy}.
With $\kappa,p,\ell$ given by~\eqref{f_two_level_parameters}
and~\eqref{f_two_level_entropy_coefficient}, for $U\in\Dom^{OU}$,
\begin{align}
 \operatorname{Var}_\mu(U)&\leq\frac1a\e^{OU}(U,U),
 \label{f_two_level_poincare}\\
 \operatorname{Ent}_\mu(U^2)&\leq\frac{2+\ell(p)}a\e^{OU}(U,U).
 \label{f_two_level_log_sobolev}
\end{align}
The variance constant is optimal. The optimal logarithmic Sobolev
constant $C_{\mathrm{LS}}^*(a,\kappa)$ satisfies
\begin{equation}\label{f_two_level_lsi_bounds}
 \frac1a\max\left\{2,\log\frac1p+2-\gamma_{\mathrm E}-\log2\right\}
 \leq C_{\mathrm{LS}}^*(a,\kappa)\leq\frac{2+\ell(p)}a.
\end{equation}
In particular, for fixed $a>0$,
\begin{equation}\label{f_two_level_lsi_asymptotic}
 \lim_{\kappa\downarrow0}\frac{aC_{\mathrm{LS}}^*(a,\kappa)}{\log(1/p)}=1.
\end{equation}
\end{thm}
\begin{proof}
Inequality~\eqref{f_two_level_poincare} and the optimality of the
constant follow from Theorem~\ref{theorem_sharp_poincare}.
By Proposition~\ref{proposition_two_level_entropy_estimates} we have
\eqref{f_two_level_log_sobolev} and
\[
 C_{\mathrm{LS}}^*(a,\kappa)\geq
 \frac{\operatorname{Ent}_\mu(R^2)}{\e^{OU}(R,R)}
 =\frac1a\left(\log\frac1p+2-\gamma_{\mathrm E}-\log2\right).
\]
Since also $C_{\mathrm{LS}}^*(a,\kappa)\geq2/a$ by
Proposition~\ref{proposition_ou_inequality_normalization},
we get~\eqref{f_two_level_lsi_bounds}. Dividing by $\log(1/p)/a$
and using $\ell(p)\sim\log(1/p)$ as $p\downarrow0$ proves
\eqref{f_two_level_lsi_asymptotic}.
\end{proof}

\begin{rem}
Even for $h=0$ and only two particles there is no logarithmic
Sobolev constant uniform over profiles. Chafa\"i and Malrieu
\cite[Section~4.5.3]{ChafaiMalrieu2010} gave examples of mixtures of
uniform laws on overlapping intervals for which the logarithmic
Sobolev constant tends to infinity while the spectral gap stays
bounded away from zero. In our case the gap equals $a$ for every
$p$ and the leading coefficient of $\log(1/p)$ is $1/a$. The
bounds in~\eqref{f_two_level_lsi_bounds} leave open the exact
value of $C_{\mathrm{LS}}^*(a,\kappa)$ for fixed $p$.
\end{rem}

\subsection{Failure of the entropy bound for Lipschitz profiles}
\label{subsection_failure_lsi}

In the preceding subsection we varied $\xi$ to make separation
unlikely. We now keep $\xi$ fixed and restrict the jump labels
to a set $A$ of small measure. By
Proposition~\ref{proposition_localized_jump_cost} we can make
$\mu(U_A\ne0)$ arbitrarily small while keeping
$\e^{OU}(U_A,U_A)/\mu(U_A^2)$ bounded.

\begin{proof}[Proof of Theorem~\ref{theorem_intro_no_defective_lsi}]
Let $\xi$ be nonconstant, nondecreasing and Lipschitz continuous.
We fix $\phi$ as in Subsection~\ref{subsection_jump_label_localization}
and $E$ as in Proposition~\ref{proposition_localized_jump_cost}(ii).
For each measurable $A\subseteq E$ with $|A|>0$ the function
$U_A$ belongs to $\Dom^{OU}$ by Lemma~\ref{lemma_jump_test_closed_domain}.
Since $|U_A|\leq\|\phi\|_\infty\sharp g$ and $\sharp g$ has all
moments, $\operatorname{Ent}_\mu(U_A^2)<\infty$. Moreover,
$\mu(U_A^2)>0$ by~\eqref{f_jump_mass_lower_no_LSI}. Applying Jensen's
inequality to $x\mapsto x\log x$ with respect to $\mu$ conditioned
on $\{U_A\ne0\}$, we get
\[
 \frac{\operatorname{Ent}_\mu(U_A^2)}{\mu(U_A^2)}
 \geq\log\frac1{\mu(U_A\ne0)}
 \geq\log\frac1{K_0|A|}.
\]
Thus~\eqref{f_intro_defective_lsi} together with~\eqref{f_jump_cost_no_LSI}
and~\eqref{f_jump_mass_lower_no_LSI} would give
\begin{equation}\label{f_no_defective_LSI}
 \log\frac1{K_0|A|}\leq C\frac{\e^{OU}(U_A,U_A)}{\mu(U_A^2)}+B
 \leq C\frac{\|\phi'\|_\infty^2K_2}{c}+B.
\end{equation}
This is impossible since $E$ has subsets of arbitrarily small
positive measure.
\end{proof}

\begin{rem}
If $h$ is constant, then for every nonconstant nondecreasing Lipschitz
profile $\xi$, by Theorem~\ref{theorem_sharp_poincare} we have
\[
 \operatorname{Var}_\mu(P_tU)\leq e^{-2at}\operatorname{Var}_\mu(U),
 \qquad U\in L_2(\mu),\quad t\geq0.
\]
In particular, for $\xi(u)=u$ and $h=0$ the spectral gap is $a$
although even the defective logarithmic Sobolev inequality fails.
For a general nonconstant external field and a profile taking
infinitely many values, our argument does not determine the spectral gap.
\end{rem}

\section*{Acknowledgments}
M.~Bormann is funded by the Deutsche Forschungsgemeinschaft (DFG,
German Research Foundation) under Germany's Excellence Strategy
--- EXC-2047/2 --- 390685813 and by the Deutsche Forschungsgemeinschaft
--- CRC 1720 --- 539309657.

\appendix

\section{Auxiliary estimates for nondecreasing functions}

To prove the first moment estimate in Lemma~\ref{lemma_estimate_of_moment}
we estimate the mean position and the spread of the particles
separately. This allows us to use only the martingale equations for
linear functions and to avoid estimating the number of clusters
in~\eqref{f_ou_norm_square_generator}.

\subsection{Deterministic estimates for the mean and spread}
\label{subsection_deterministic_mean_spread}

For $g\in\Li$ the function $u\mapsto g(1-u)-g(u)$ is nonnegative
and nonincreasing on $(0,1/2)$. We will estimate the $L_2$-norm of
this function by its integral against $u^{-1/2}$. Since the latter
weight is not square integrable, we first approximate it from below
by functions which can be used in the martingale equations.

\begin{lem}\label{lemma_prop_of_f_delta}
For $\delta\in[0,1)$ let
\begin{equation}\label{f_f_delta}
 f_\delta(u)=u^{-(1-\delta)/2},\qquad 0<u\leq1/2.
\end{equation}
Then $f_\delta\in L_2(0,1/2)$ for $\delta>0$ and
$0<f_\delta\uparrow f_0$ as $\delta\downarrow0$. Moreover,
$f_0\in L_q(0,1/2)$ for $1\leq q<2$ and $\int_0^t f_0\,du=2\sqrt t$
for $0\leq t\leq1/2$.
\end{lem}
\begin{proof}
The assertions follow by integration of powers of $u$.
\end{proof}

\begin{prp}\label{proposition_estim_via_f_0}
For every nonnegative nonincreasing function $b$ on $(0,1/2)$,
\[
 \|b\|_{L_2(0,1/2)}\leq\frac12\int_0^{1/2}b(u)f_0(u)\,du,
\]
where the inequality is understood in the extended sense.
\end{prp}
\begin{proof}
For each $r\geq0$, the set $\{b>r\}$ coincides up to an endpoint
with an interval $(0,\ell(r))$. By Minkowski's integral inequality,
Lemma~\ref{lemma_prop_of_f_delta} and Tonelli's theorem, we get
\[
 \left\|\int_0^\infty\I_{\{b>r\}}\,dr\right\|_{L_2(0,1/2)}
 \leq\int_0^\infty\sqrt{\ell(r)}\,dr
 =\frac12\int_0^{1/2}bf_0\,du .
\]
For unbounded $b$ we first apply the estimate to $b\wedge n$ and
then let $n\to\infty$ by monotone convergence.
\end{proof}

\begin{lem}\label{lemma_estim_of_g}
For $g\in\Li$ and $m=\langle g,\mathbf1\rangle$,
\begin{equation}\label{f_ineq_for_g}
 \|g\|_2^2\leq m^2+\int_0^{1/2}(g(1-u)-g(u))^2\,du .
\end{equation}
In particular $\|g\|_2^2\leq2C^2$ if both terms are at most $C^2$.
\end{lem}
\begin{proof}
Integrating $(g(u)-g(v))(g(1-u)-g(1-v))\leq0$ over $(0,1)^2$ gives
$\int_0^1g(u)g(1-u)\,du\leq m^2$. The assertion follows since
\[
 \int_0^{1/2}(g(1-u)-g(u))^2\,du
 =\|g\|_2^2-\int_0^1 g(u)g(1-u)\,du .
\]
\end{proof}

\subsection{A martingale estimate for the first moment}
\label{subsection_martingale_moment_estimate}

The pair interaction does not affect the mean position and gives
a nonpositive contribution to the estimate of the spread. Hence
the bound below is independent of $\mathsf J$.

We use the functions $\rho_a$ and $v_a$ defined by~\eqref{f_ou_rho_v}
for $a>0$ and set $\rho_0(t)=v_0(t)=t$.

\begin{prp}\label{proposition_mart_property}
Let $p>2$, $h\in L_p$, $\xi,g\in\Li\cap L_p$, $a\geq0$ and
assume~\eqref{f_pair_assumptions}. Let $Z$ be a continuous adapted
process in $\Li$ starting from $g$. Suppose that for every $f\in L_2$
the process
\[
 M_f^Z(t)=\langle Z_t,f\rangle-\frac12\int_0^t
 \langle\xi-\pr_{Z_s}(\xi-h)-2aZ_s-2F_{Z_s},f\rangle\,ds
\]
is a square-integrable martingale with quadratic variation
\begin{equation}\label{f_quadratic_variation_Z}
 [M_f^Z]_t=\int_0^t\|\pr_{Z_s}f\|_2^2\,ds .
\end{equation}
For $1/p+1/q=1$ and $c_p=\frac12(2\int_0^{1/2}u^{-q/2}du)^{1/q}$
we have, for every $t\geq0$,
\begin{equation}\label{f_ou_precise_moment_bound}
 \E\|Z_t\|_2\leq(1+c_p)e^{-at}\|g\|_p+
 \frac{\rho_a(t)}2\big[c_p\|\xi\|_p+(1+c_p)\|h\|_p\big]
 +\sqrt{\frac{2v_a(t)}{\pi}} .
\end{equation}
\end{prp}
\begin{proof}
Since $\pr_{Z_s}\mathbf1=\mathbf1$, the process
$B_t=M_{\mathbf1}^Z(t)-\langle g,\mathbf1\rangle$ is a Brownian
motion by~\eqref{f_quadratic_variation_Z} and L\'evy's characterization.
Using $\langle F_{Z_s},\mathbf1\rangle=0$, we get
\[
 m_t:=\langle Z_t,\mathbf1\rangle
 =e^{-at}\langle g,\mathbf1\rangle+\tfrac12\rho_a(t)\langle h,\mathbf1\rangle
 +\int_0^t e^{-a(t-s)}dB_s.
\]
The last term is Gaussian with mean zero and variance $v_a(t)$. Hence
\begin{equation}\label{f_ou_mean_estimate}
 \E|m_t|\leq e^{-at}\|g\|_p+\tfrac12\rho_a(t)\|h\|_p
 +\sqrt{2v_a(t)/\pi}.
\end{equation}

We next estimate $b_t(u)=Z_t(1-u)-Z_t(u)$, $0<u<1/2$. For
$0<\delta<1$ we set $k_\delta(u)=-f_\delta(u)$ and
$k_\delta(1-u)=f_\delta(u)$ on this interval. Then
$k_\delta\in L_2$, $\|k_\delta\|_q\leq2c_p$ and
\[
 \langle Z_t,k_\delta\rangle=\int_0^{1/2}b_t(u)f_\delta(u)\,du\geq0.
\]
The functions $\pr_{Z_s}\xi$ and $F_{Z_s}$ are nondecreasing by
\cite[Lemma~A.4]{Konarovskyi_CS:2017} and
Lemma~\ref{lemma_pair_energy_gradient}, respectively. Consequently,
their scalar products with $k_\delta$ are nonnegative. By the
definition of $M_{k_\delta}^Z$ and the variation of constants
formula, we obtain
\begin{align*}
 \langle Z_t,k_\delta\rangle
 &\leq e^{-at}\langle g,k_\delta\rangle+
 \int_0^t e^{-a(t-s)}dM_{k_\delta}^Z(s)\\
 &\quad+\frac12\int_0^t e^{-a(t-s)}
             \langle\xi+\pr_{Z_s}h,k_\delta\rangle\,ds .
\end{align*}
By~\eqref{f_quadratic_variation_Z} the stochastic integral has second
moment at most $v_a(t)\|k_\delta\|_2^2$. Taking expectations and using
H\"older's inequality and $\|\pr_{Z_s}h\|_p\leq\|h\|_p$, we get
\[
 \E\int_0^{1/2}b_t f_\delta\,du
 \leq 2c_p\big[e^{-at}\|g\|_p+
 \tfrac12\rho_a(t)(\|\xi\|_p+\|h\|_p)\big].
\]
Here we use $p>2$. Since $q<2$, the norms $\|k_\delta\|_q$
remain bounded as $\delta\downarrow0$, although $\|k_\delta\|_2$
diverges. Thus the same estimate holds for $\delta=0$ by monotone
convergence.
Since $b_t$ is nonnegative and nonincreasing,
Proposition~\ref{proposition_estim_via_f_0} bounds
$\E\|b_t\|_{L_2(0,1/2)}$ by half the right-hand side.
Combining this estimate with~\eqref{f_ou_mean_estimate} and
$\|Z_t\|_2\leq|m_t|+\|b_t\|_{L_2(0,1/2)}$ from~\eqref{f_ineq_for_g}
proves~\eqref{f_ou_precise_moment_bound}.
\end{proof}

\begin{rem}
For $g=\xi=h=0$ the process $Z_t=m_t\mathbf1$, where
$dm_t=dB_t-am_t\,dt$, $m_0=0$ and $B$ is a standard Brownian motion,
satisfies the assumptions of Proposition~\ref{proposition_mart_property}.
In this case $\E\|Z_t\|_2=\sqrt{2v_a(t)/\pi}$, which equals
$\sqrt{2t/\pi}$ for $a=0$ and tends to $1/\sqrt{\pi a}$ as $t\to\infty$
for $a>0$. Thus no constant uniform in $t$ and $a\geq0$ can replace
this term.
\end{rem}

\section*{Use of AI}
Before we began using generative AI in this project, we had already
constructed the original colloidal Ornstein--Uhlenbeck process,
described the associated Dirichlet forms and formulated the
corresponding martingale problem.

An AI assistant suggested that, for finite-step profiles and zero
external field, we represent the equilibrium measure as the image
of a log-concave probability measure under the metric projection
onto the cone of ordered positions (Proposition~\ref{prop_projection_lift}).
This is the key idea in our proof of the sharp spectral gap
(Theorem~\ref{theorem_intro_sharp_poincare}).

We made extensive use of generative AI, in particular OpenAI's Codex,
in preparing this paper. We used it to search the literature and to
draft and revise substantial parts of the manuscript, including proofs.
It also helped us formulate intermediate results, develop alternative
arguments, check calculations and identify gaps in our reasoning.
We used it to condense the longer manuscript and to write the code
for the simulations and figures.
We take full responsibility for the content of the paper.

\setlength{\bibsep}{6pt plus 2pt minus 2pt}

\providecommand{\bysame}{\leavevmode\hbox to3em{\hrulefill}\thinspace}
\providecommand{\MR}{\relax\ifhmode\unskip\space\fi MR }
\providecommand{\MRhref}[2]{%
  \href{http://www.ams.org/mathscinet-getitem?mr=#1}{#2}
}
\providecommand{\href}[2]{#2}


\begin{thebibliography}{10}

\bibitem{MR1335494}
Sergio Albeverio and Michael R\"ockner, \emph{Dirichlet form methods for
  uniqueness of martingale problems and applications}, Stochastic analysis
  ({I}thaca, {NY}, 1993), Proc. Sympos. Pure Math., vol.~57, Amer. Math. Soc.,
  Providence, RI, 1995, pp.~513--528. \MR{1335494}

\bibitem{Ariyoshi:2005}
Teppei Ariyoshi and Masanori Hino, \emph{Small-time asymptotic estimates in
  local {D}irichlet spaces}, Electron. J. Probab. \textbf{10} (2005), no. 37,
  1236--1259 (electronic). \MR{2176031}

\bibitem{Bormann2026}
Marie Bormann, \emph{Functional inequalities for doubly weighted {Brownian}
  motion with sticky-reflecting boundary diffusion}, Potential Analysis
  \textbf{64} (2026), 47, Article 47.

\bibitem{BvRW2026}
Marie Bormann, Max von Renesse, and Feng-Yu Wang, \emph{Functional inequalities
  for {Brownian} motion on manifolds with sticky-reflecting boundary
  diffusion}, Probability Theory and Related Fields \textbf{194} (2026),
  205--244, Published online 25 December 2024.

\bibitem{BrascampLieb1976}
Herm~Jan Brascamp and Elliott~H. Lieb, \emph{On extensions of the
  {Brunn--Minkowski} and {Pr{\'e}kopa--Leindler} theorems, including
  inequalities for log concave functions, and with an application to the
  diffusion equation}, Journal of Functional Analysis \textbf{22} (1976),
  no.~4, 366--389.

\bibitem{Brenier:2013}
Y.~Brenier, W.~Gangbo, G.~Savar\'e, and M.~Westdickenberg, \emph{Sticky
  particle dynamics with interactions}, J. Math. Pures Appl. (9) \textbf{99}
  (2013), no.~5, 577--617. \MR{3039208}

\bibitem{CarlenCorderoErausquinLieb:2013}
Eric~A. Carlen, Dario Cordero-Erausquin, and Elliott~H. Lieb, \emph{Asymmetric
  covariance estimates of {Brascamp--Lieb} type and related inequalities for
  log-concave measures}, Annales de l'Institut Henri Poincar{\'e},
  Probabilit{\'e}s et Statistiques \textbf{49} (2013), no.~1, 1--12.

\bibitem{CarrilloMcCannVillani2006}
Jos{\'e}~A. Carrillo, Robert~J. McCann, and C{\'e}dric Villani,
  \emph{Contractions in the 2-{Wasserstein} length space and thermalization of
  granular media}, Arch. Ration. Mech. Anal. \textbf{179} (2006), no.~2,
  217--263.

\bibitem{ChafaiLehec2020}
Djalil Chafa{\"i} and Joseph Lehec, \emph{On {Poincar{\'e}} and logarithmic
  {Sobolev} inequalities for a class of singular {Gibbs} measures}, Geometric
  Aspects of Functional Analysis, Lecture Notes in Mathematics, vol. 2256,
  Springer, 2020, pp.~219--246.

\bibitem{ChafaiMalrieu2010}
Djalil Chafa{\"i} and Florent Malrieu, \emph{On fine properties of mixtures
  with respect to concentration of measure and {Sobolev} type inequalities},
  Annales de l'Institut Henri Poincar{\'e}, Probabilit{\'e}s et Statistiques
  \textbf{46} (2010), no.~1, 72--96.

\bibitem{MR2849840}
Zhen-Qing Chen and Masatoshi Fukushima, \emph{Symmetric {M}arkov processes,
  time change, and boundary theory}, London Mathematical Society Monographs
  Series, vol.~35, Princeton University Press, Princeton, NJ, 2012.
  \MR{2849840}

\bibitem{DelarueHammersley2025}
Fran{\c c}ois Delarue and William R.~P. Hammersley, \emph{Rearranged stochastic
  heat equation}, Probability Theory and Related Fields \textbf{191} (2025),
  41--102.

\bibitem{DelloSchiavo2022}
Lorenzo Dello~Schiavo, \emph{The {Dirichlet--Ferguson} diffusion on the space
  of probability measures over a closed {Riemannian} manifold}, The Annals of
  Probability \textbf{50} (2022), no.~2, 591--648.

\bibitem{DiaconisSaloffCoste1996}
Persi Diaconis and Laurent Saloff-Coste, \emph{Logarithmic {Sobolev}
  inequalities for finite {Markov} chains}, The Annals of Applied Probability
  \textbf{6} (1996), no.~3, 695--750.

\bibitem{DoringStannat2009}
Maik D{\"o}ring and Wilhelm Stannat, \emph{The logarithmic {Sobolev} inequality
  for the {Wasserstein} diffusion}, Probability Theory and Related Fields
  \textbf{145} (2009), 189--209.

\bibitem{EverinkDongAndersen2023}
Jasper~M. Everink, Yiqiu Dong, and Martin~S. Andersen, \emph{{Bayesian}
  inference with projected densities}, SIAM/ASA Journal on Uncertainty
  Quantification \textbf{11} (2023), no.~3, 1025--1043.

\bibitem{Fukushima:2011}
Masatoshi Fukushima, Yoichi Oshima, and Masayoshi Takeda, \emph{Dirichlet forms
  and symmetric {M}arkov processes}, extended ed., De Gruyter Studies in
  Mathematics, vol.~19, Walter de Gruyter \& Co., Berlin, 2011. \MR{2778606}

\bibitem{Gawarecki:2011}
Leszek Gawarecki and Vidyadhar Mandrekar, \emph{Stochastic differential
  equations in infinite dimensions with applications to stochastic partial
  differential equations}, Probability and its Applications (New York),
  Springer, Heidelberg, 2011. \MR{2560625}

\bibitem{Kallenberg:2021}
Olav Kallenberg, \emph{Foundations of modern probability}, third ed.,
  Probability Theory and Stochastic Modelling, vol.~99, Springer, Cham, 2021.

\bibitem{KolesnikovMilman:2016}
Alexander~V. Kolesnikov and Emanuel Milman, \emph{Riemannian metrics on convex
  sets with applications to {P}oincar\'{e} and log-{S}obolev inequalities},
  Calculus of Variations and Partial Differential Equations \textbf{55} (2016),
  no.~4, Art. 77, 36.

\bibitem{Konarovskyi:2017:EJP}
Vitalii Konarovskyi, \emph{On asymptotic behavior of the modified {A}rratia
  flow}, Electron. J. Probab. \textbf{22} (2017), Paper No. 19, 31.
  \MR{3622889}

\bibitem{Konarovskyi:2020:TSP}
\bysame, \emph{On number of particles in coalescing-fragmentating {W}asserstein
  dynamics}, Theory Stoch. Process. \textbf{25(41)} (2020), no.~2, 74--80.

\bibitem{Konarovskyi_CS:2017}
\bysame, \emph{Coalescing-fragmentating {W}asserstein dynamics: Particle
  approach}, Annales de l'Institut Henri Poincar{\'e}, Probabilit{\'e}s et
  Statistiques \textbf{59} (2023), no.~2, 983--1028.

\bibitem{KMR2026}
Vitalii Konarovskyi, Victor Marx, and Max von Renesse, \emph{Spectral gap
  estimates for {Brownian} motion on domains with sticky-reflecting boundary
  diffusion}, arXiv:2106.00080v2, 2026, Version 2, 27 February 2026; first
  version 2021.

\bibitem{KR2024}
Vitalii Konarovskyi and Max-K. von Renesse, \emph{Reversible
  coalescing-fragmentating {Wasserstein} dynamics on the real line}, Journal of
  Functional Analysis \textbf{286} (2024), no.~8, 110342.

\bibitem{Ma:1992}
Zhi~Ming Ma and Michael R{\"o}ckner, \emph{Introduction to the theory of
  (nonsymmetric) {D}irichlet forms}, Universitext, Springer-Verlag, Berlin,
  1992. \MR{1214375}

\bibitem{Malrieu2003}
Florent Malrieu, \emph{Convergence to equilibrium for granular media equations
  and their {Euler} schemes}, Ann. Appl. Probab. \textbf{13} (2003), no.~2,
  540--560.

\bibitem{McCoyTropp2014}
Michael~B. McCoy and Joel~A. Tropp, \emph{From {Steiner} formulas for cones to
  concentration of intrinsic volumes}, Discrete \& Computational Geometry
  \textbf{51} (2014), no.~4, 926--963.

\bibitem{Miclo2002}
Laurent Miclo, \emph{Sur l'in{\'e}galit{\'e} de {Sobolev} logarithmique des
  op{\'e}rateurs de {Laguerre} {\`a} petit param{\`e}tre}, S{\'e}minaire de
  probabilit{\'e}s \textbf{36} (2002), 222--229.

\bibitem{Moreau1965}
Jean-Jacques Moreau, \emph{Proximit{\'e} et dualit{\'e} dans un espace
  hilbertien}, Bulletin de la Soci{\'e}t{\'e} Math{\'e}matique de France
  \textbf{93} (1965), 273--299.

\bibitem{NatileSavare2009}
Luca Natile and Giuseppe Savar{\'e}, \emph{A {Wasserstein} approach to the
  one-dimensional sticky particle system}, SIAM Journal on Mathematical
  Analysis \textbf{41} (2009), no.~4, 1340--1365.

\bibitem{NieLinetsky2020}
Yutian Nie and Vadim Linetsky, \emph{Sticky reflecting {Ornstein--Uhlenbeck}
  diffusions and the {Vasicek} interest rate model with the sticky zero lower
  bound}, Stochastic Models \textbf{36} (2020), no.~1, 1--19.

\bibitem{RenWang2024}
Panpan Ren and Feng-Yu Wang, \emph{{Ornstein--Uhlenbeck} type processes on
  {Wasserstein} spaces}, Stochastic Processes and their Applications
  \textbf{172} (2024), 104339.

\bibitem{RocknerWang2006}
Michael R{\"o}ckner and Feng-Yu Wang, \emph{Functional inequalities for
  particle systems on {Polish} spaces}, Potential Analysis \textbf{24} (2006),
  no.~3, 223--243.

\bibitem{Rothaus1985}
O.~S. Rothaus, \emph{Analytic inequalities, isoperimetric inequalities and
  logarithmic {Sobolev} inequalities}, Journal of Functional Analysis
  \textbf{64} (1985), no.~2, 296--313.

\bibitem{Schlichting:2019}
Andr{\'e} Schlichting, \emph{{Poincar{\'e}} and log--{Sobolev} inequalities for
  mixtures}, Entropy \textbf{21} (2019), no.~1, 89.

\bibitem{Stannat2000}
Wilhelm Stannat, \emph{On the validity of the log-{Sobolev} inequality for
  symmetric {Fleming--Viot} operators}, The Annals of Probability \textbf{28}
  (2000), no.~2, 667--684.

\bibitem{SuzukiGinibre2026}
Kohei Suzuki, \emph{Spectral gap for unlabelled {Ginibre} interacting
  {Brownian} motion}, arXiv:2608.17437, 2026.

\bibitem{RenesseSturm2009}
Max-K. von Renesse and Karl-Theodor Sturm, \emph{Entropic measure and
  {Wasserstein} diffusion}, The Annals of Probability \textbf{37} (2009),
  1114--1191.

\bibitem{Wang:2014:spectralgap}
Feng-Yu Wang, \emph{Criteria of spectral gap for {M}arkov operators}, Journal
  of Functional Analysis \textbf{266} (2014), no.~4, 2137--2152.

\bibitem{WangSticky2026}
\bysame, \emph{Super and weak {Poincar{\'e}} inequalities for sticky-reflected
  diffusion processes}, Advanced Nonlinear Studies (2026), Published online 14
  July 2026.

\end{thebibliography}
\end{document}